\documentclass[a4paper,11pt,reqno]{amsart}
\usepackage[margin=2.5cm]{geometry}

\usepackage{amsmath,amssymb,amsthm}
\usepackage{mathrsfs}
\usepackage{indentfirst,color}
\usepackage[colorlinks,citecolor=red,linkcolor=blue,urlcolor=cyan]{hyperref}
\usepackage{graphicx}
\usepackage{bm}

\theoremstyle{plain}
\newtheorem{theorem}{Theorem}[section]

\newtheorem{proposition}[theorem]{Proposition}
\newtheorem{lemma}[theorem]{Lemma}

\theoremstyle{definition}

\newtheorem*{definition*}{Definition}
\newtheorem*{remark*}{Remark}

\newcommand{\CC}{{\mathbb{C}}}

\newcommand{\RR}{{\mathbb{R}}}

\makeatletter
\newsavebox{\@brx}
\newcommand{\llangle}[1][]{\savebox{\@brx}{\(\m@th{#1\langle}\)}
    \mathopen{\copy\@brx\kern-0.5\wd\@brx\usebox{\@brx}}}
\newcommand{\rrangle}[1][]{\savebox{\@brx}{\(\m@th{#1\rangle}\)}
    \mathclose{\copy\@brx\kern-0.5\wd\@brx\usebox{\@brx}}}
\makeatother

\newcommand{\one}{{\textbf{1}}}
\newcommand{\Id}{{\operatorname{Id}}}

\newcommand{\supp}{\operatorname{supp}}
\newcommand{\PSH}{\operatorname{PSH}}

\newcommand{\loc}{\textup{loc}}
\newcommand{\sm}{\textup{sm}}

\newcommand{\codim}{\textup{codim}}

\newcommand{\reg}{\textup{reg}}

\newcommand{\divisor}{\operatorname{div}}

\renewcommand{\bar}[1]{\overline{#1}}

\renewcommand{\Re}{\operatorname{Re}}

\numberwithin{equation}{section}

\begin{document}

\title[Extension of twisted pluricanonical sections]{Extension of twisted pluricanonical sections on smooth K\"ahler families}

\author[Chenghao Qing]{Chenghao Qing}
\address{Chenghao Qing: Yau Mathematical Sciences Center, Tsinghua University, Beijing 100084, China.}
\email{qingchenghao@amss.ac.cn}

\author[Xiangyu Zhou]{Xiangyu Zhou}
\address{Xiangyu Zhou: Institute of Mathematics, Academy of Mathematics and Systems Science, Chinese Academy of Sciences, Beijing 100190, China.}
\email{xyzhou@math.ac.cn}

\author[Langfeng Zhu]{Langfeng Zhu}
\address{Langfeng Zhu: School of Mathematics and Statistics, Wuhan University, Wuhan 430072, China}
\email{zhulangfeng@amss.ac.cn}

\thanks{The first author was supported by the China Postdoctoral Science Foundation (No. 2025M773087).
The second author was supported by National Key R\&D Program of China (No. 2021YFA1003100) and by the National Natural Science Foundation of China (No. 12288201).
The third author was supported by the National Natural Science Foundation of China (No. 12371080).}

\begin{abstract}
In this paper, we prove an extension theorem of pluricanonical sections twisted by holomorphic line bundles equipped with semi-positive singular Hermitian metrics on smooth K\"ahler families, which gives an affirmative answer to a conjecture of Demailly.
\end{abstract}


\maketitle

\section{Introduction}

\subsection{Extension of twisted pluricanonical sections}

Let $p:\mathcal{X}\rightarrow\Delta$ is a proper holomorphic submersion from a complex manifold onto the unit disc in complex plane and put $X_t:=p^{-1}(t)$. An important problem in the study of deformations of compact complex manifolds is whether the plurigenera $\dim H^0(X_t,mK_{X_t})$ are independent of $t$ for a fixed positive integer $m$. In order to prove the invariance of plurigenera, by upper semi-continuity, it suffices to prove that for each fiber, all the pluricanonical sections on it can be extended to its neighborhood in $\mathcal{X}$.

For smooth projective families, Siu \cite{Siu98} proved the invariance of plurigenera in general type case by using analytic methods (see \cite{Skoda72,OT87,Nad90}). Kawamata \cite{Kaw99} subsequently gave an algebraic proof. In \cite{Siu00}, Siu proved the general projective family case. In \cite{Pau07}, P\u{a}un simplified Siu's proof by using a one-tower argument. In \cite{Tak07}, Takayama proved the result for algebraic families with canonical singularities.

For smooth K\"ahler families, Levine \cite{L83,L85} established the invariance of plurigenera under additional assumptions on pluricanonical divisors. In \cite{CP20}, Cao-P\u{a}un developed an analytic approach and generalized Levine's results. Subsequently, P\u{a}un \cite{PC} and Deng-Ning-Wang-Zhou \cite{DNWZ26} established invariance in the nef case by using $L^2$ extension, K\"ahler-Einstein metrics and uniform estimates for Monge-Amp\`ere equations. Then by combining the previous methods with K\"ahler MMP, Li-P\u{a}un-Wang-Zhou \cite{LPWZ26} further established invariance for general smooth K\"ahler families. Later, Liu-Wan \cite{LW1} and Hu-Liu \cite{HL1,HL2} proved the log versions.

When multiplier ideal sheaves are involved, it is natural to consider the extension of pluricanonical sections twisted by holomorphic line bundles with semi-positive singular metrics for smooth K\"ahler families, which was formulated by Demailly as a conjecture \cite[Conjecture~4.2]{Dem22}.

In this paper, we give an affirmative answer to this conjecture in full generality by proving the following theorem.

\begin{theorem} \label{MainThm}
    Let $p:\mathcal{X}\rightarrow\mathcal{S}$ be a proper smooth surjective morphism of relative dimension $n$ between reduced complex spaces.
    Put $X_t:=p^{-1}(t)$ for $t\in\mathcal{S}$.
    Let $o\in\mathcal{S}_{\reg}$ and assume that $p^{-1}(B)$ is K\"ahler for some neighborhood $B\subset\mathcal{S}_{\reg}$ of $o$.
    Let $m$ be a positive integer and let $(L_j,h_j)$ $(0\leq j\leq m-1)$ be holomorphic line bundles on $\mathcal{X}$ equipped with singular Hermitian metrics $h_j$ satisfying $i\Theta_{L_j,h_j}\geq0$ $(0\leq j\leq m-1)$ on $\mathcal{X}$ in the sense of currents.
    Assume that $h_j|_{X_o}$ is well defined for $0\leq j\leq m-1$ and that $\mathcal{I}(h_j|_{X_o})=\mathcal{O}_{X_o}$ for $j\geq 1$.
    Let $L:=\sum_{j=0}^{m-1}L_j$.
    Then every section
    \[s\in H^0\big(X_o,\mathcal{O}_{X_o}(mK_{X_o}+L|_{X_o}) \otimes\mathcal{I}(h_0|_{X_o})\big)\]
    extends to a holomorphic section of $mK_{\mathcal{X}/\mathcal S}+L$ on $p^{-1}(\mathcal{U})$ for some neighborhood $\mathcal{U}$ of $o$ in $\mathcal{S}$.
    Furthermore, we can take $\mathcal{U}=\mathcal{S}$ if $\mathcal{S}$ is Stein.
\end{theorem}

\subsection{Reduction to the construction of a singular Hermitian metric}
\label{sec:metric reduction}

We first consider the local extension problem in Theorem~\ref{MainThm} for $\mathcal{S}=\Delta$ and $o=0$.
After shrinking the disc, we can assume that $\mathcal{X}$ is K\"ahler.
Without loss of generality, we can assume that the fibers are connected, the fiber dimension $n\geq1$ and $s\neq0$.
For $b\in(0,1)$, let
$$\Delta_b:=\{t\in\mathbb{C}~|~|t|<b\}\quad\text{and}\quad X(b):=p^{-1}(\Delta_b).$$
We will use the convention $d^c=\frac{i}{4\pi}(\bar\partial-\partial)$ and $dd^c=\frac{i}{2\pi}\partial\bar\partial.$
For a smooth closed real $(1,1)$-form $\theta$ on a complex manifold $X$, let $\theta_u:=\theta+dd^cu$ and denote by $\PSH(X,\theta)$ the set of all quasi-psh functions $u$ on $X$ such that $\theta_u\geq0$.

Let $\omega$ be a K\"ahler form on $\mathcal{X}$ and put $\omega_t:=\omega|_{X_t}$.
By Stokes' theorem, we can assume that $\int_{X_t}\omega_t^n=1$ for every $t\in\Delta$.
Let $h_K$ be the metric on $K_{\mathcal{X}/\Delta}\simeq K_{\mathcal{X}}$
induced by $\omega_t$.
For fixed smooth Hermitian metrics $h_j^\sm$ on $L_j$, we can write $h_j=h_j^\sm e^{-\psi_j}$.
Denote by $\varphi_j$ and $\varphi_{j,\sm}$ the local weights of $h_j$ and $h_j^\sm$ respectively.
Then we have $\varphi_j=\varphi_{j,\sm}+\psi_j$.
Let
\[h_\sm :=\prod_{j=0}^{m-1}h_j^\sm,\qquad v:=\frac1m\sum_{j=0}^{m-1}
\psi_j,\qquad v_0:=v|_{X_0},\]      
\[\lambda_j :=\frac{i}{2\pi}\Theta_{L_j,h_j^\sm},\qquad \lambda:=\frac1m\sum_{j=0}^{m-1}\lambda_j,\qquad \theta:=\frac{i}{2\pi}\Theta_{K_{\mathcal{X}},h_K}+\lambda.\]
Let $\chi:=\frac1m\log|s|^2_{h_K^m h_\sm}$ on $X_0$.
We can assume that $\chi\leq0$ on $X_0$ and $v\leq0$ on a neighborhood of $X_0$ in $\mathcal{X}$.
Then
\begin{equation}\label{eq:integrability}
    \lambda+dd^cv\,=\,\frac1m\sum_{j=0}^{m-1}\frac{i}{2\pi}\Theta_{L_j,h_j}\geq0 \quad\text{and}\quad \theta|_{X_0}+dd^c\chi\,=\,\frac1m[\divisor(s)].
\end{equation}

By the assumptions on the singular metrics, the strong openness theorem (Theorem~\ref{thm:strong openness}) implies that there exist $p_1>1$ and $\tau_0>0$ such that for every $\tau\in[0,\tau_0)$,
\begin{equation}\label{eq:integrability 2}
    \begin{aligned}
        F_{0,\tau}&:=\,|s|^2_{h_K^m h_\sm}
        e^{-(1+\tau)\psi_0|_{X_0}}
        \in L^{p_1}(X_0,\,\omega_0^n),\\
        F_{j,\tau}&:=\,e^{-(1+\tau)\psi_j|_{X_0}}
        \in L^{p_1}(X_0,\,\omega_0^n) \qquad (1\leq j<m),
    \end{aligned}
\end{equation}
which will be used later in the proof.

H\"older's inequality implies that
\begin{equation}\label{eq:mixed-integrability}
    e^{\chi-v_0}=\left(\prod_{j=0}^{m-1}F_{j,0}\right)^{1/m}\in L^1(X_0,\,\omega_0^n).
\end{equation}

In order to extend $s$, it suffices to prove that there exist $0<b<1$, $C>0$ and a function $U$ such that
\begin{equation}\label{eq:target}
    U\in\PSH\big(X(b),\theta\big)\quad\text{ and }\quad U|_{X_0}\geq\chi-C.
\end{equation}
Indeed, we can equip $(m-1)K_{\mathcal{X}}+L$ on $X(b)$ with the singular metric $h_K^{m-1}h_\sm e^{-(m-1)U-v}$. Then \eqref{eq:integrability} implies that its curvature current is
\[(m-1)(\theta+dd^cU)+\lambda+dd^cv \geq 0.\]
Furthermore, \eqref{eq:mixed-integrability} and \eqref{eq:target} imply that
\[|s|^2_{h_K^m h_\sm}e^{-(m-1)U|_{X_0}-v_0}
\leq e^{(m-1)C}e^{\chi-v_0}\in L^1(X_0,\,\omega_0^n).\]
Then we obtain the desired extension of $s$ by using the $L^2$ extension theorem on weakly pseudoconvex K\"ahler manifolds
\cite[Theorem~1.1]{ZZ18} (see also \cite[Theorem~1.3]{ZZ20}).

To prove \eqref{eq:target}, we can first relax $\theta+dd^cU\geq 0$ to $\theta+dd^cU\geq -\delta\omega$ for $\delta>0$. The main difficulty is to obtain the desired lower bound on $X_0$ in the limit as $\delta$ tends to $0$. First, we will recall some preliminary results in Section~\ref{Section:Preliminary}. Next, we will study variations of analytic discs in orbifolds in Section~\ref{Section:Variations of analytic discs}, following \cite{LSWZ26,OAI26}.
Then, in Section~\ref{Section:Extension with a small loss of positivity}, we will combine the index estimate in Proposition~\ref{disc:index} with $L^2$ extensions to prove that for fixed $b_1\in(0,1)$ and $\delta\in(0,1]$, there exists
\[w_\delta\in\PSH\big(X(b_1),\theta+\frac{\delta}{2}\omega\big) \quad\text{ satisfying }\quad w_\delta|_{X_0}\geq\zeta_\delta-C_\delta,\]
where $\zeta_\delta\rightarrow\chi$ in $L^1(X_0,\,\omega_0^n)$ as $\delta$ tends to $0$ (Proposition~\ref{prop:loss}). After that,
by combining the comparison of the fiberwise Monge-Amp\`ere masses in Section~\ref{Section:Comparison of the Monge-Ampere masses} with the estimate in Section~\ref{Section:A uniform estimate for the extension}, we can obtain in Section~\ref{Section:Proof of Theorem 1.1} a family of functions $U_\delta$ on a fixed neighborhood of $X_0$ satisfying
\[\theta+\delta\omega+dd^cU_\delta\geq0,\qquad U_\delta\leq C\qquad \text{and}\qquad U_\delta|_{X_0}\geq\zeta_\delta-C,\]
where $C$ is independent of $\delta$.
\eqref{eq:target} follows by letting $\delta$ tends to $0$.
Finally, by using the $L^{2/m}$ extension theorem \cite[Theorem~1.4]{ZZ20}, we can get the extension for general $\mathcal{S}$.

\bigskip

\bigskip

\section{Preliminaries} \label{Section:Preliminary}

In this section, we recall some results which will be used in the proof of Theorem~\ref{MainThm}.

Let $D=\sum_id_iD_i$ be an $\mathbb{R}$-divisor on a complex manifold $X$ and the local defining equations of $D_i$ is $\{f_i=0\}$.
Write $\lfloor D\rfloor=\sum_i\lfloor d_i\rfloor D_i$ where $\lfloor d_i\rfloor=\max\{z\in\mathbb{Z}~|~z\le d_i\}$ and let
$$\phi_D:=\sum_id_i\log|f_i|^2,\quad h_D:=e^{-\phi_D}\quad\text{and}\quad [D]:=\sum_i d_i[D_i]=dd^c\phi_D,$$
where $[D_i]$ is the current of integration.
Let $s_{D_i}$ be the canonical section of $\mathcal{O}_X(D_i)$ and fix a smooth Hermitian metric $h_{D_i}^\sm$ on $\mathcal{O}_X(D_i)$.
Define
$$u_D:=\sum_id_i\log|s_{D_i}|_{h_{D_i}^\sm}^2 \quad\text{and}\quad h_D^\sm:=\prod_i(h_{D_i}^\sm)^{d_i}.$$
Then $dd^cu_D=[D]-\frac{i}{2\pi}\Theta_{D,h_D^\sm}$.

\subsection{Multiplier ideal sheaves and uniform integrability}
For a locally integrable function $u$, the multiplier ideal sheaf is defined by
$$\mathcal{I}(u)_x=\{f\in\mathcal{O}_{X,x}~|\,~|f|^2e^{-u}\in L^1_\loc \text{ near } x\}.$$
By \cite{Nad90}, this sheaf is coherent when $u$ is quasi-psh.
Let $L$ be a holomorphic line bundle over $X$.
A singular Hermitian metric $h$ on $L$ is a Hermitian metric which can be expressed locally as $e^{-\phi_U}$ on $U$ satisfying $\phi_U$ is locally integrable, where $U\subset X$ is a small coordinate chart such that $L$ has a holomorphic trivialization on it.
It has a well-defined curvature current $i\Theta_{L,h}:=i\partial\bar\partial\phi_U$ on $X$ and a well-defined multiplier ideal sheaf $\mathcal{I}(h)$.
For an effective integral divisor $D$, if $u$ is quasi-psh, we have
$$\mathcal{I}(u+\phi_D)=\mathcal{O}_X(-D)\otimes\mathcal{I}(u).$$

An important property of multiplier ideal sheaves is Guan-Zhou's strong openness theorem.
\begin{theorem}[{\cite[Theorem 1.1]{GZ15}}] \label{thm:strong openness}
    Let $u\not\equiv-\infty$ be a quasi-psh function on a ball. Then after shrinking the radius of the ball,
$$\mathcal{I}(u)=\mathcal{I}((1+\varepsilon)u)$$
on the smaller ball for some $\varepsilon>0$.
\end{theorem}
We recall the uniform Skoda integrability theorem.
\begin{lemma}[{\cite[Theorem~8.11]{GZ17}}] \label{lemma:skoda integrability}
    Let $(X,\omega)$ be a connected compact K\"ahler manifold of dimension $n$.
    For $A>0$, put
    $$\mathcal{F}_A:=\{u\in\PSH(X,A\omega)~|~\sup_Xu=0\}.$$
    Then there exists a constant $\sigma>0$ such that
    $$\sup_{u\in\mathcal{F}_A}\int_X e^{-\sigma u}\omega^n<+\infty.$$
    In particular, for $p>0$, $r>1$ and $0\leq f\in L^r(X,\omega^n)$, by H\"older's inequality, there is a constant $C=C(\omega,A,p,r)>0$ such that
    $$\sup_{u\in\mathcal{F}_A}\int_X|u|^pf\omega^n\leq C\|f\|_{L^r(X,\omega^n)},$$
\end{lemma}

The following lemma will be used in Section~\ref{Section:Extension with a small loss of positivity} to extend sections from the strict transform of $X_0$ on a modification of $X(a)$, whose central fiber may be non-reduced.

\begin{lemma}\label{lem:lift}
    Let $X$ be a holomorphically convex K\"ahler manifold and $L$ be a holomorphic line bundle on $X$ with a singular Hermitian metric $h$ such that $i\Theta_{L,h}\geq0$.
    Let $f$ be a holomorphic function on $X$ such that $\divisor(f)=S+D$, where $S$ is a smooth hypersurface and $D$ is an effective divisor having no common component with $S$.
    Assume that $h|_S$ is well defined.
    Then every
    $$s\in H^0(S,(\mathcal{O}_X(K_X-D)\otimes L)|_S\otimes\mathcal{I}(h|_S))$$
    extends to a section of
    $\mathcal{O}_X(K_X-D)\otimes L\otimes\mathcal{I}(h)$ on $X$.
\end{lemma}
\begin{proof}
    Put $\mathcal{F}:=\mathcal{O}_X(K_X)\otimes L\otimes\mathcal{I}(h)$.
    By \cite[Theorem~3.5 and Remark~1.2(2)]{Li21}, there exists an ideal sheaf $\operatorname{Adj}_S(h)\subset\mathcal{I}(h)$ fitting into the exact sequence
    $$0\longrightarrow\mathcal{I}(h)\otimes\mathcal{O}_X(-S)\longrightarrow\operatorname{Adj}_S(h)\longrightarrow\iota_*\mathcal{I}(h|_S)\longrightarrow0,$$
    where $\iota:S\hookrightarrow X$ is the inclusion.
    Put $\mathcal{G}:=\mathcal{O}_X(K_X-D)\otimes L\otimes\operatorname{Adj}_S(h)$.
    Since $\divisor(f)=S+D$, applying \cite[Theorem~1.1]{CDM17} (see also \cite{ZZ22}) with $\psi=\log|f|^2$, we see that the composition
    $$H^1(X,\mathcal{F}(-S-D))\longrightarrow H^1(X,\mathcal{G})\longrightarrow H^1(X,\mathcal{F})$$
    is injective.
    Hence the first homomorphism is injective.
    Tensoring the above exact sequence with $\mathcal{O}_X(K_X-D)\otimes L$ and considering the associated long exact sequence, we obtain the desired assertion since $\mathcal{G}\subset\mathcal{F}(-D)$.
\end{proof}

\subsection{Analytic singularities and regularization}

A quasi-psh function $u$ on a complex manifold $X$ is said to have analytic singularities if locally
$$u=c\log\Big(\sum_j|f_j|^2\Big)+O(1),$$
where $c>0$ and the $f_j$ are holomorphic functions.
If $Y\subset X$ is a complex submanifold and $u|_Y$ is well-defined, then $u|_Y$ also has analytic singularities.

Suppose that the $\mathfrak{a}=(f_j)_j$, the ideal generated by $f_j$.
Let $\pi:\widetilde{X}\rightarrow X$ be a log resolution of $\mathfrak{a}$ and write
$\mathfrak{a}\cdot\mathcal{O}_{\widetilde{X}}=\mathcal{O}_{\widetilde{X}}(-D)$.
Then $u\circ\pi=cu_D+O(1)$.
If $u\in\PSH(X,\theta)$ and $u\circ\pi=cu_D+\widetilde{u}_\sm$ with $\widetilde{u}_\sm$ smooth, then
$$\pi^*\theta_u=c[D]+\beta,\quad\text{and}\quad \beta=\pi^*\theta-\frac{i}{2\pi}c\Theta_{D,h_D^\sm}+dd^c\widetilde{u}_\sm\geq0.$$
Indeed, $\beta$ is smooth on $\widetilde{X}$ and semi-positive on $\widetilde{X}\setminus\supp D$, and hence is semi-positive everywhere.

We will use the following regularization theorem.

\begin{lemma}[\cite{Dem92,DP04}]\label{lemma:Demailly's regularization}
    Let $(X,\omega)$ be a K\"ahler manifold, $\Omega\Subset X$ an open subset and $\theta$ a smooth closed real $(1,1)$-form on $X$. 
    Let $u\in\PSH(X,\theta)$.
    For every $\varepsilon>0$, there exist a neighborhood $U$ of $\overline{\Omega}$, a positive integer $k$ and $u_\varepsilon\in\PSH(U,\theta+\varepsilon\omega)$ such that
    $u\leq u_\varepsilon+O(1)$ on $U$.
    Moreover, $u_\varepsilon$ has analytic singularities and is smooth outside $\{u_\varepsilon=-\infty\}$. 
    On any log resolution $\pi:\widetilde{U}\rightarrow U$ of $\mathcal{I}(ku)|_U$ with
    $\mathcal{I}(ku)\cdot\mathcal{O}_{\widetilde{U}}=\mathcal{O}_{\widetilde{U}}(-D)$, we have
    $$u_\varepsilon\circ\pi=\frac{1}{k} u_D+\widetilde{u}_\sm$$
    for some $\widetilde{u}_\sm\in C^\infty(\widetilde{U})$.
\end{lemma}

\subsection{Non-pluripolar products and envelopes}

We recall a few properties of the non-pluripolar product of closed positive $(1,1)$-currents introduced in \cite{BEGZ10}.
Let $(X,\omega)$ be a connected compact K\"ahler manifold of dimension $n$ and $\theta$ a smooth closed real $(1,1)$-form on $X$.
For quasi-psh functions $u$ and $v$, write $u\preccurlyeq v$ if $u\leq v+C$ for some constant $C$.
\begin{proposition}[{\cite[Section 1]{BEGZ10}}] \label{prop:non-pluripolar products}
    Let $T_1,\ldots,T_r$ be closed positive $(1,1)$-currents on $X$, $r\le n$.
    The non-pluripolar product is locally given by
    $$\langle T_1\wedge\cdots\wedge T_r\rangle =\lim_{k\to+\infty}\one_{\bigcap_j\{u_j>-k\}} \bigwedge_{j=1}^r dd^c\max\{u_j,-k\},$$
    where $T_j=dd^cu_j$ locally.
    Then the following hold.
    \begin{itemize}
        \item[(1)] $\langle T_1\wedge\cdots\wedge T_r \rangle$ is a closed positive $(r,r)$-current.
        \item[(2)] $(T_1,\ldots,T_r)\rightarrow\langle T_1\wedge\cdots\wedge T_r \rangle$ is symmetric, multilinear and does not put mass on pluripolar sets.
        \item[(3)] If $\pi:\widetilde{X}\rightarrow X$ is a modification between compact K\"ahler manifolds, then
        $$\pi_*\langle\pi^*T_1\wedge\cdots\wedge \pi^*T_r \rangle=\langle T_1\wedge\cdots\wedge T_r \rangle.$$
    \end{itemize}
\end{proposition}
Consequently, if $\pi^*\theta_u=c[D]+\beta$ with $c>0$, $D$ an effective divisor and $\beta$ a smooth semi-positive $(1,1)$-form, then
$$\langle\theta_u^r\rangle=\pi_*\beta^r \quad\text{and}\quad \int_X\langle\theta_u^n\rangle=\int_{\widetilde{X}}\beta^n.$$

For a smooth real function $h$ on $X$, define the $\theta$-psh envelope of $h$ by
$$P_\theta(h):=\big(\sup\{w\in\PSH(X,\theta)~|~w\leq h\}\big)^*,$$
where $*$ denotes the upper semi-continuous regularization. 
The definition of $P_\theta(h)$ also applies when $X$ is not compact.
For $u\in\PSH(X,\theta)$, define
$$P_\theta[u]:=\big(\sup\{w\in\PSH(X,\theta)~|~ w\leq0,\ w\preccurlyeq u\}\big)^*.$$

For a closed positive $(1,1)$-current $T$, let $T_{\mathrm{ac}}$ be its absolutely continuous part.
By monotonicity of the mass \cite[Theorem~1.2]{WN19} (see also \cite[Theorem~1.16]{BEGZ10}, \cite[Theorem 1.1]{DDL18}), \cite[Section~3B]{DDL18},  \cite[Corollary~3.4(ii)]{DT21}, \cite[Proposition 5.4]{DDL25}, \cite{Dem93}, we have the following result.
\begin{lemma}\label{lemma:mass comparison}
    Let $u,v\in\PSH(X,\theta)$.
    Then the following hold.
    \begin{itemize}
        \item[(1)] If $u\preccurlyeq v$, then
        $\int_X\langle\theta_u^n\rangle\leq\int_X\langle\theta_v^n\rangle$.
        \item[(2)] If $\{\theta\}$ is big and $u\leq0$, then
        $$\int_X\langle\theta_{P_\theta[u]}^n\rangle=\int_X\langle\theta_u^n\rangle
        \quad\text{and}\quad
        \langle\theta_{P_\theta[u]}^n\rangle=\one_{\{P_\theta[u]=0\}}\theta^n.$$
        Moreover, $\theta\geq0$ on $\{P_\theta[u]=0\}$.
        \item[(3)] If $\{\theta\}$ is big and $u$ has analytic singularities, then
        $$P_\theta[u]=u+O(1).$$
        In particular, $P_\theta[P_\theta[u]]=P_\theta[u]$.
        \item[(4)] $\langle\theta_u^n\rangle\geq((\theta_u)_{\mathrm{ac}})^n$.
    \end{itemize}
\end{lemma}
In the setting of Section~\ref{sec:metric reduction}, for a smooth closed real $(1,1)$-form $\theta$ on $X(a)$, put
\begin{equation} \label{eq:mass}
    M_t(\theta,u):=\int_{X_t}\langle(\theta_t+dd^c(u|_{X_t}))^n\rangle\quad\text{and}\quad
    V_{\theta,a}=\big(\sup\{w\in\PSH(X(a),\theta)~|~ w\leq0\}\big)^*,
\end{equation}
where $\theta_t:=\theta|_{X_t}$ and $u\in\PSH(X(a),\theta)$ satisfying $u|_{X_t}\not\equiv-\infty$.
Then we have $V_{\theta,a}=P_{\theta|_{X(a)}}(0)$.
If $0<a'<a$ and $u\in\PSH(X(a),\theta)$, then
$$u\leq V_{\theta,a'}+\sup_{X(a')}u \quad\text{on }X(a').$$
In particular, if $u|_{X_0}\not\equiv-\infty$, then
$u|_{X_0}\preccurlyeq V_{\theta,a'}|_{X_0}$.
By the basic slicing formula (see \cite[(1.22)]{Dem12}) and Fubini's theorem, we know that for almost every $t\in\Delta_a$,
$$(\theta_u)_{\mathrm{ac}}|_{X_t}\leq(\theta_t+dd^c(u|_{X_t}))_{\mathrm{ac}}.$$
Hence by Lemma~\ref{lemma:mass comparison}~(4), we have
\begin{equation}\label{ineq:mass ac}
    \int_{X_t}\big((\theta_u)_{\mathrm{ac}}|_{X_t}\big)^n\leq M_t(\theta,u).
\end{equation}

\subsection{Analytic discs and disc functionals} \label{Section:Analytic discs and disc functionals}

In this subsection we recall some results of Li-Sun-Wang-Zhou \cite{LSWZ26} on disc functionals.

Let $(X,\omega)$ be a connected complex manifold of dimension $n$.
Put $\Delta_r(b)=\{z\in\CC~|~|z-b|<r\}$, $\Delta_r=\Delta_r(0)$ and $d\lambda_z=\frac{i}{2}dz\wedge d\bar{z}$.
Denote by $ds$ the arc length measure on $\partial\Delta$.
A holomorphic disc $f:\Delta\rightarrow X$ is said to be closed if it extends holomorphically to a neighborhood of $\overline{\Delta}$.
For $x\in X$, define
$$\mathcal{A}(X,x)=\{f:\overline\Delta\rightarrow X \text{ holomorphic}~|~f(0)=x\}.$$
For a smooth closed real $(1,1)$-form $\rho$ on $X$, write
$$Q_\rho(f)=\int_\Delta\log\frac{1}{|z|^2}f^*\rho.$$
By applying the disc formula of Li-Sun-Wang-Zhou, we have the following result.
\begin{theorem}[{\cite[Theorem~1.2]{LSWZ26}}] \label{thm:disc functional}
    Let $\rho$ be a smooth closed real $(1,1)$-form on $X$.
    Then the function
    $$X\ni x\longmapsto\inf_{f\in\mathcal{A}(X,x)}Q_\rho(f)$$
    is either $\rho$-psh or identically $-\infty$ on $X$.
\end{theorem}

We shall use the following consequence in
Sections~\ref{Section:Extension with a small loss of positivity} and~\ref{Section:A uniform estimate for the extension} (see also \cite[Theorem~1.1]{Mag12}).

\begin{lemma} \label{lemma:poletsky}
    Let $\theta$ be a smooth closed real $(1,1)$-form and $\varphi$ a smooth real function on $X$. Then for every $x\in X$,
    $$P_\theta(\varphi)(x)=\inf_{f\in\mathcal{A}(X,x)}
    \left\{Q_\theta(f)+\int_{\partial\Delta}\varphi\circ f\frac{ds}{2\pi}\right\}.$$
    If there is no $u\in\PSH(X,\theta)$ with $u\leq\varphi$, then the right hand side is identically $-\infty$.
\end{lemma}
\begin{proof}
    Denote the right hand side by $P(x)$.
    By Green's formula, we have
    $$P(x)=\varphi(x)+\inf_{f\in\mathcal{A}(X,x)}Q_{\theta+dd^c\varphi}(f).$$
    By Theorem~\ref{thm:disc functional}, $P$ is either $\theta$-psh or identically $-\infty$.
    Taking constant discs, we have $P\leq\varphi$ and hence $P\leq P_\theta(\varphi)$.

    Conversely, let $u\in\PSH(X,\theta)$ with $u\leq\varphi$.
    For $x\in X$ with $u(x)>-\infty$ and $f\in\mathcal{A}(X,x)$, take a smooth potential $\psi$ of $f^*\theta$ on a neighborhood of $\overline\Delta$.
    Since $u\circ f+\psi$ is subharmonic, by the submean inequality and Green's formula, we have
    \begin{align*}
        u(x)\leq\int_{\partial\Delta}(u\circ f+\psi)\frac{ds}{2\pi}-\psi(0)\leq\int_{\partial\Delta}\varphi\circ f\frac{ds}{2\pi}+Q_\theta(f).
    \end{align*}
    Thus $u\leq P$ and hence $P_\theta(\varphi)\leq P$ by the upper semi-continuity of $P$.
\end{proof}

In the rest of this subsection, let $\omega$ be a K\"ahler form on $X$.
For a smooth closed real $(1,1)$-form $\rho$ on $X$, write
$$\rho=\frac{i}{2}\sum_{j,k=1}^nh^\rho_{j\bar{k}}dx_j\wedge d\bar{x}_k,$$
where $h^\rho$ is the Hermitian form associated to $\rho$.
For $z,\zeta\in\Delta$, put $G(z,\zeta)=\log\left|\frac{z-\zeta}{1-z\bar\zeta}\right|^2.$
For a holomorphic disc $f:\Delta\rightarrow X$, define functionals
\begin{align*}
    A(f)=\int_\Delta f^*\omega,\qquad W(f)=\int_\Delta(1-|z|^2)f^*\omega,\qquad
    \Psi(f)=\int_{\Delta^2}G(z,\zeta)f^*\omega(z)f^*\omega(\zeta).
\end{align*}
In particular, $f^*\omega=|f'|_{h^\omega}^2d\lambda_z$ and $\Psi(f)\leq0$.

\begin{lemma}[{cf.~\cite[Lemmas~3.2 and~3.3]{LSWZ26}}] \label{lemma:disc scaling}
    Let $f:\Delta\to X$ be a holomorphic disc satisfying $A(f)<+\infty$. 
    Let $\rho$ be a smooth closed real $(1,1)$-form on $X$ such that $-C_\rho\omega\leq\rho\leq C_\rho\omega$ for some $C_\rho>0$.
    For $0<r<1$, set
    $$f_r(z)=f(rz)\quad\text{and}\quad\kappa_r=\sup_{z\in\Delta}\frac{\min\{\log(1/|z|),\log(1/r)\}}{1-|z|^2}.$$
    Then $\kappa_r<+\infty$ and one has
    $$A(f_r)\leq\frac{W(f)}{1-r^2},\qquad 0\leq W(f)-W(f_r)\leq(1-r^2)A(f)$$
    and
    $$|Q_\rho(f)-Q_\rho(f_r)|\leq 2C_\rho\min\{A(f)\log(\frac{1}{r}),\kappa_rW(f)\}.$$
    Moreover, as $r\uparrow1$, one has
    $$A(f_r)\uparrow A(f),\quad W(f_r)\uparrow W(f),\quad Q_\rho(f_r)\to Q_\rho(f),\quad \Psi(f_r)\downarrow\Psi(f).$$
\end{lemma}

Let $\varphi$ be a smooth real function on $X$ with $dd^c\varphi$ bounded with respect to $\omega$ and $f$ a holomorphic disc with $A(f)<+\infty$.
By Green's formula and Lemma~\ref{lemma:disc scaling}, we have
$$M_\varphi(f):=\varphi(f(0))+Q_{dd^c\varphi}(f)=\lim_{r\rightarrow1}\int_{\partial\Delta}\varphi(f(rz))\frac{ds}{2\pi}(z).$$

We recall the variation formulas for these functionals.
Let $p>2$.
We say that a holomorphic disc $f:\Delta\rightarrow X$ is of class $W^{1,p}$
if $f$ extends continuously to $\overline{\Delta}$ with values in $X$ and
$$\int_\Delta|f'|_{h^\omega}^p d\lambda_z<+\infty.$$
Denote by $f\in W^{1,p}(\Delta,X)$ if $f$ is of class $W^{1,p}$.
Let $F:\Delta_\varepsilon\times\Delta\rightarrow X$ be holomorphic such that the map
$$\Delta_\varepsilon\ni\tau\longmapsto f_\tau:=F(\tau,\cdot)\in W^{1,p}(\Delta,X)$$
is of class $C^2$ (see \cite[Definition~4.2]{LSWZ26}).
Put $\xi=\partial_\tau F|_{\tau=0}$ and $S_\rho=h^\rho(\xi,\xi)$.
For a disc functional $J$, write
$$\partial_\xi J=\partial_\tau J(f_\tau)|_{\tau=0} \quad\text{and}\quad \mathcal{H}_\xi J=\partial_\tau\partial_{\bar\tau}J(f_\tau)|_{\tau=0}.$$
Let $\mathcal{P}(S)$ be the harmonic extension of $S|_{\partial\Delta}$ to $\Delta$.

\begin{lemma}\label{lemma: disc variations}
    The functions $A(f_\tau)$, $W(f_\tau)$, $Q_\rho(f_\tau)$, $M_\varphi(f_\tau)$ and $\Psi(f_\tau)$ are of class $C^2$ in $\tau$.
    If $\xi(0)=0$, then
    \begin{equation} \label{eq:disk order 1}
        \partial_\xi Q_\rho=\int_\Delta\frac{h^\rho(\xi,f_0')}{z}d\lambda_z \quad\text{and}\quad
        \partial_\xi W=\int_\Delta\bar{z}h^\omega(\xi,f_0')d\lambda_z.
    \end{equation}
    For arbitrary $\xi(0)$, we have
    \begin{equation}\label{eq:disk order 2}
        \begin{aligned}
            \mathcal{H}_\xi A&=\pi\int_\Delta dd^c S_\omega,\qquad \mathcal{H}_\xi W=\frac12\int_{\partial\Delta}S_\omega\,ds-\int_\Delta S_\omega d\lambda_z,   \\
            \mathcal{H}_\xi Q_\rho&=\frac12\int_{\partial\Delta}S_\rho\,ds-\pi S_\rho(0), \qquad  \mathcal{H}_\xi M_\varphi=\frac12\int_{\partial\Delta}S_{dd^c\varphi}\,ds,   \\
            \mathcal{H}_\xi\Psi&\geq-2\pi\int_\Delta\mathcal{P}(S_\omega)f_0^*\omega.
        \end{aligned}
    \end{equation}
\end{lemma}
\begin{proof}
    Since $p>2$, by the Sobolev embedding, for $|\tau|$ sufficiently small, the images $f_\tau(\overline\Delta)$ are contained in a fixed relatively compact open subset of $X$.
    Thus the arguments in \cite[Lemma~4.7 and Proposition~4.4]{LSWZ26} apply here and give the desired $C^2$ regularity.

    Write $f_\tau^*\rho=m_\rho(\tau,z)d\lambda_z$.
    By \cite[Lemma~4.1, (4.2)]{LSWZ26}, we have
    $$\partial_\tau m_\rho|_{\tau=0}=\partial_z h^\rho(\xi,f_0') \quad\text{and}\quad \partial_\tau\partial_{\bar\tau}m_\rho|_{\tau=0} =\partial_z\partial_{\bar z}S_\rho.$$
    If $\xi(0)=0$, by integration by parts as in the proof of \cite[Lemma~4.8]{LSWZ26}, we obtain \eqref{eq:disk order 1}.

    Since
    $$dd^cS_\rho=\frac{1}{\pi}\partial_z\partial_{\bar z}S_\rho d\lambda_z \quad\text{and}\quad \partial_\tau\partial_{\bar\tau}\varphi(f_\tau(0))|_{\tau=0}=\pi S_{dd^c\varphi}(0),$$
    the four equalities in \eqref{eq:disk order 2} follow from Green's formula.

    The last inequality in \eqref{eq:disk order 2} follows from the estimate after (4.9) in the proof of \cite[Proposition~4.4, p.~18]{LSWZ26}, before taking the supremum of $S_\omega$ on $\partial\Delta$.
    Indeed, the approximation argument in Case~2 therein applies to this estimate as well, since according to the maximum principle, uniform convergence of the boundary values implies uniform convergence of their harmonic extensions.
\end{proof}

We recall the following result on the existence of boundary-unitary holomorphic frames.

\begin{lemma}[{\cite[Theorem~5.5]{LSWZ26}}] \label{lemma:disc unitary}
    Let $\widehat{h}$ be a smooth Hermitian metric on $TX$ and $f\in W^{1,p}(\Delta,X)$ a holomorphic disc with $p>2$.
    Then there exists a holomorphic frame $e=(e_1,\ldots,e_n)$ of $f^*TX$ of class $W^{1,p}$ such that
    $$G_e,G_e^{-1}\in W^{1,p}(\Delta) \quad\text{and}\quad G_e|_{\partial\Delta}=I_n,$$
    where $G_e=(\widehat{h}(e_k,e_j))_{1\leq j,k\leq n}$ is the Gram matrix of $e$ with respect to $\widehat{h}$.
    Such a frame is called boundary-unitary.
\end{lemma}

Following \cite[Section~6]{LSWZ26}, we consider the following two kinds of diagonal matrices
$$\Phi(z)=zI_n\quad\text{or}\quad \Phi(z)=\operatorname{diag}\left(z\frac{z-b}{1-\bar{b}z},z,\ldots,z\right),\qquad b\in\Delta.$$
Put
$$d_\Phi=\deg(\det\Phi)\quad\text{and}\quad D_\Phi=\sum_{\substack{a\in\Delta\\\det\Phi(a)=0}}(1-|a|^2),$$
where the zeros are counted with multiplicities.
Then $(d_\Phi,D_\Phi)=(n,n)$ or $(n+1,n+1-|b|^2)$, respectively.
In particular, $D_\Phi\leq d_\Phi\leq n+1$.

We recall the following result of Li-Sun-Wang-Zhou.
Since $f(\overline\Delta)$ is compact, the argument in \cite[Proposition~6.1]{LSWZ26} applies to our setting as well.
\begin{proposition}[{\cite[Proposition~6.1]{LSWZ26}}] \label{prop:disc sumprop}
    Let $f\in W^{1,p}(\Delta,X)$ be a holomorphic disc with $p>2$ and $e=(e_1,\ldots,e_n)$ a holomorphic frame of $f^*TX$ given by Lemma~\ref{lemma:disc unitary} with $\widehat{h}=h^\omega$.
    Put
    $$(\xi_1,\ldots,\xi_n)=e\Phi,\qquad I_A(f)=\int_\Delta f^*\operatorname{Ric}(\omega) \quad\text{and}\quad I_W(f)=\int_\Delta(1-|z|^2)f^*\operatorname{Ric}(\omega).$$
    Then
    \begin{equation}\label{eq:disc sum}
        \sum_{j=1}^n\mathcal{H}_{\xi_j}A(f)=\pi d_\Phi-\frac{1}{2}I_A(f) \quad\text{and}\quad \sum_{j=1}^n\mathcal{H}_{\xi_j}W(f)\leq\pi D_\Phi-\frac{1}{2}I_W(f).
    \end{equation}
\end{proposition}

\bigskip

\bigskip

\section{Variations of analytic discs}
\label{Section:Variations of analytic discs}

In this section, we study variations of analytic discs with centers on a smooth hypersurface, following \cite[Sections~3--6]{LSWZ26} and \cite{OAI26}.
The main result of this section is Proposition~\ref{disc:index}, which will be used in Section~\ref{Section:Extension with a small loss of positivity}.

\subsection{Minimizers of disc functionals}

Let $(X,\omega)$ be an $n$-dimensional complete K\"ahler manifold and $\varpi:X\rightarrow\Delta_R$ a proper holomorphic map.
Let $H\subset\varpi^{-1}(0)$ be a smooth compact hypersurface.
Assume that there exist $\delta,C>0$ such that each $x\in X$ admits a local coordinate ball of radius $\delta$ centered at $x$ with coordinates $(z_1,\ldots,z_n)$ on which
$$C^{-1}\left(\frac{\sqrt{-1}}{2}\sum_{j=1}^n dz_j\wedge d\bar z_j\right)\leq\omega\leq C\left(\frac{\sqrt{-1}}{2}\sum_{j=1}^n dz_j\wedge d\bar z_j\right).$$
Define
\begin{align*}
    \mathcal A_H&=\bigcup_{x\in H}\mathcal A(X,x),\\
    \mathcal B_H&=\{f:\Delta\to X\text{ holomorphic}~|~
    f(0)\in H,\ A(f)<+\infty,\ \Psi(f)>-\infty\}.
\end{align*}
Let $\alpha$ be a smooth closed real $(1,1)$-form on $X$ and $\varphi$ a smooth real function on $X$ such that $\alpha$ and $dd^c\varphi$ are bounded with respect to $\omega$.
Let $u:H\rightarrow[-\infty,+\infty)$ be an upper semi-continuous function with $u\not\equiv-\infty$.
For $c\geq0$ and $f\in\mathcal{B}_H$, put
$$q_0(f)=u(f(0))-Q_\alpha(f) \quad\text{and}\quad q(f)=q_0(f)+M_\varphi(f)-cW(f).$$
In view of Section~\ref{Section:A uniform estimate for the extension}, we also put
$$a(f)=(\varpi\circ f)'(0)\quad\text{and}\quad
q_1(f)=q(f)+|a(f)|^2.$$

\begin{lemma}\label{lemma sec 3:disc min}
    With the above notation, the following assertions hold.
    \begin{itemize}
        \item[(1)] For $t,\beta>0$, the functional
        $$J_{t,\beta}:=A+te^{-q}-\beta\Psi$$
        attains its minimum on $\mathcal{B}_H$.
        \item[(2)] If $\sup_{\mathcal{A}_H}q_1<+\infty$, then $\varepsilon A-\beta\Psi-q_1$ attains its minimum on $\mathcal{B}_H$ for every $\varepsilon,\beta>0$.
        Moreover, if $f_\varepsilon$ is a minimizer for $\beta=\varepsilon^2$, then
        $$\lim_{\varepsilon\rightarrow0}q_1(f_\varepsilon)=\sup_{\mathcal{A}_H}q_1\quad\text{and}\quad\lim_{\varepsilon\rightarrow0}(\varepsilon A-\varepsilon^2\Psi)(f_\varepsilon)=0.$$
    \end{itemize}
    In both cases, every minimizer $f$ belongs to $W^{1,p}(\Delta,X)$ for $2<p<4$ and $f'$ has radial $L^2$ limits in local coordinates.
\end{lemma}
\begin{proof}
    For $f\in\mathcal{B}_H$ and $0<r<1$, we have $f_r\in\mathcal{A}_H$, $f_r(0)=f(0)$ and $a(f_r)=ra(f)$.
    By Lemma~\ref{lemma:disc scaling}, as $r\uparrow1$, we have
    $$q(f_r)\rightarrow q(f),\qquad q_1(f_r)\rightarrow q_1(f) \quad\text{and}\quad \Psi(f_r)\downarrow\Psi(f).$$
    In particular, $\sup_{\mathcal{B}_H}q_1=\sup_{\mathcal{A}_H}q_1$.
    If $u(f(0))=-\infty$, the functionals in (1) and (2) take the value $+\infty$.
    By considering a constant disc centered at a point where $u>-\infty$, we see that both infima are less than $+\infty$.
    On the other hand, since $A\geq0$ and $\Psi\leq0$, we have
    $$J_{t,\beta}\geq\min\{1,\beta\}(A-\Psi) \quad\text{and}\quad \varepsilon A-\beta\Psi-q_1
    \geq\min\{\varepsilon,\beta\}(A-\Psi)
    -\sup_{\mathcal{A}_H}q_1.$$
    Hence the infimum is finite and any minimizing sequence $\{f_j\}$ satisfies
    $$\sup_j\big(A(f_j)-\Psi(f_j)\big)<+\infty.$$

    We follow the proofs of \cite[Propositions~3.9 and~3.10]{LSWZ26}.
    By the uniform bounds on the coordinate balls, the argument in \cite[Lemma~2.2]{LSWZ26} shows that there are constants $e_0,C>0$ such that for every holomorphic disc $f$ and $\Delta_s(b)\subset\Delta$ satisfying
    $\int_{\Delta_s(b)}f^*\omega<e_0$, we have
    \begin{equation}\label{ineq:disc small}
        s^2|f'(b)|_{h^\omega}^2\leq C\int_{\Delta_s(b)}f^*\omega.
    \end{equation}
    Fix $0<r<1$. For $b\in\Delta_r$ and $0<s<(1-r)/2$, since $G(z,\zeta)=\log\left|\frac{z-\zeta}{1-z\bar\zeta}\right|^2$, we have
    $$-\Psi(f_j)\geq
    \left(2\log\frac1s-C_r\right)
    \left(\int_{\Delta_s(b)}f_j^*\omega\right)^2.$$
    It follows that
    $$\lim_{s\rightarrow0}\sup_{j\geq1,\,b\in\Delta_r}\int_{\Delta_s(b)}f_j^*\omega=0.$$
    Then by \eqref{ineq:disc small}, $|f_j'|_{h^\omega}^2$ are locally uniformly bounded.
    By Schwarz's lemma, $|\varpi\circ f_j(z)|\leq R|z|$.
    Since $\varpi$ is proper, after passing to a subsequence, we may assume that $f_j$ converge locally uniformly to a holomorphic disc $f$ with $f(0)\in H$.
    By Cauchy's integral formula, we also have
    $$f_j\longrightarrow f\quad\text{in }C^\infty_\loc(\Delta,X).$$

    By Fatou's lemma,
    $$A(f)\leq\varliminf_{j\rightarrow+\infty}A(f_j) \quad\text{and}\quad -\Psi(f)\leq\varliminf_{j\rightarrow+\infty}(-\Psi(f_j)).$$
    In particular, $f\in\mathcal{B}_H$.

By Lemma~\ref{lemma:disc scaling}, the uniform area bound
and the local smooth convergence, we get
$$W(f_j)\to W(f)\quad\text{and}\quad Q_\rho(f_j)\to Q_\rho(f)
\quad\text{for}\quad\rho=\alpha,~dd^c\varphi.$$

Since $a(f_j)\rightarrow a(f)$ and $u$ is upper semi-continuous,
    $$\varlimsup_{j\rightarrow+\infty}q(f_j)\leq q(f) \quad\text{and}\quad \varlimsup_{j\rightarrow+\infty}q_1(f_j)\leq q_1(f).$$
    Hence $f$ is a minimizer.

    Let $f$ be any given minimizer.
    Then $u(f(0))>-\infty$.
    By Lemma~\ref{lemma:disc scaling} and $|a(f)|\leq R$, for $1/2<r<1$, we have
    $$|q(f)-q(f_r)|+|q_1(f)-q_1(f_r)|\leq C(1-r)(1+A(f)).$$
    Comparing $f$ with $f_r$, by $\Psi(f_r)\geq\Psi(f)$, we obtain
    \begin{align*}
        A(f)-A(f_r)&\leq te^{-q(f)}\left(e^{q(f)-q(f_r)}-1\right)&&\text{in (1)},\\
        \varepsilon(A(f)-A(f_r))&\leq q_1(f)-q_1(f_r)&&\text{in (2)}.
    \end{align*}
    In each case, we have
    $$\int_{\Delta\setminus\Delta_r}f^*\omega=A(f)-A(f_r)\leq C_f(1-r).$$
    Applying \eqref{ineq:disc small} with $b=z$ and $s=(1-|z|)/2$, we obtain $|f'(z)|_{h^\omega}\leq C_f(1-|z|)^{-1/2}$ near $\partial\Delta$.
    Since $\omega$ is complete, by integrating along the radii, we know that $f(r\,\cdot)$ converges uniformly on $\partial\Delta$ as $r$ tends to $1$.
    Thus $f$ extends continuously to $\overline\Delta$.
    Note that we have
    $$\int_{\{2^{-k-1}<1-|z|\leq2^{-k}\}}|f'|_{h^\omega}^p d\lambda_z\leq C_{f,p}2^{k(p-2)/2}\int_{\{2^{-k-1}<1-|z|\leq2^{-k}\}}f^*\omega\leq C'_{f,p}2^{-k(2-p/2)}.$$
    Summing over $k$, we obtain $f\in W^{1,p}(\Delta,X)$ for $2<p<4$.

    By \cite[Lemma~5.2]{LSWZ26}, there is a fiber-preserving biholomorphism $(z,x)\mapsto(z,T(z,x))$ from a neighborhood of the graph of $f$ over $\overline\Delta$ onto an open subset of $\CC\times\CC^n$.
    Write its inverse as $(z,v)\mapsto(z,K(z,v))$.
    Put $v(z)=T(z,f(z))$.
    Since $|v'|^2\leq C_f(1+|f'|_{h^\omega}^2)$, we have
    $$\int_{\Delta\setminus\Delta_r}|v'|^2d\lambda_z\leq C_f(1-r).$$
    Since $|v'|^2$ is subharmonic, by the monotonicity of its circular means, we have
    $$\frac{1-r^2}{2}\int_{\partial\Delta}|v'(rz)|^2ds(z)\leq\int_{\Delta\setminus\Delta_r}|v'|^2d\lambda_z\leq C_f(1-r).$$
    Hence each component of $v'$ belongs to the Hardy space $H^2(\Delta)$.
    It follows that $v'(r\,\cdot)$ converges in $L^2(\partial\Delta)$ as $r$ tending to $1$.
    Since $f(z)=K(z,v(z))$, the same holds for $f'$ in local coordinates.
    Letting $r\rightarrow1$ in
    $$\frac{\partial}{\partial\theta}f(re^{i\theta})=ire^{i\theta}f'(re^{i\theta}),$$
    we obtain $f|_{\partial\Delta}\in W^{1,2}(\partial\Delta,X)$ and
    $$\frac{\partial}{\partial\theta}f(e^{i\theta})=ie^{i\theta}f'(e^{i\theta})$$
    in the sense of distributions.

    Finally, in (2), for every $g\in\mathcal{A}_H$ with $q_1(g)>-\infty$, we have
    \begin{align*}
        0\leq(\varepsilon A-\varepsilon^2\Psi)(f_\varepsilon)
        +\sup_{\mathcal{A}_H}q_1-q_1(f_\varepsilon)\leq(\varepsilon A-\varepsilon^2\Psi)(g)+\sup_{\mathcal{A}_H}q_1-q_1(g).
    \end{align*}
    Letting $\varepsilon\rightarrow0$ and then taking the infimum over $g$, we obtain the two limits in (2).
\end{proof}

For a minimizer $f$ as in Lemma~\ref{lemma sec 3:disc min}, set
$$B(f)=\frac{1}{2\pi}\int_{\partial\Delta}|f'|_{h^\omega}^2\,ds \quad\text{and}\quad D_r=\left.\frac{d}{d\log r^2}\right|_{r=1^-}.$$
By the Cauchy-Schwarz inequality, the length of $f|_{\partial\Delta}$ is at most $2\pi\sqrt{B(f)}$. Since
$$A(f_r)=\int_{\Delta_r}f^*\omega,\qquad Q_\alpha(f_r)=\int_{\Delta_r}\log\frac{r^2}{|z|^2}f^*\alpha \quad\text{and}\quad M_\varphi(f_r)=\int_{\partial\Delta}\varphi(f(rz))\frac{ds(z)}{2\pi},$$
the radial $L^2$ convergence in Lemma~\ref{lemma sec 3:disc min} implies that
\begin{equation}\label{eq:disc rad}
    D_r A(f_r)=\pi B(f),\quad D_r Q_\alpha(f_r)=\int_\Delta f^*\alpha, \quad\text{and}\quad D_r M_\varphi(f_r)=\frac{1}{4\pi}\int_{\partial\Delta}\partial_\nu(\varphi\circ f)\,ds,
\end{equation}
where $\partial_\nu(\varphi\circ f)$ denotes the radial $L^2$ boundary value of $\frac{\partial}{\partial r}\varphi(f(rz))$ as $r\rightarrow1$.

\subsection{Holomorphic variations}

Fix $2<p<4$. We first give a version of \cite[Lemma~5.3]{LSWZ26} in which the center of the disc is allowed to vary on $H$.

\begin{lemma}\label{lemma sec 3:disc frame}
    Let $f\in W^{1,p}(\Delta,X)$ be a holomorphic disc with $f(0)\in H$.
    Let $\xi_1,\ldots,\xi_l$ be holomorphic sections of $f^*TX$ of class $W^{1,p}$ such that $\xi_j(0)\in T_{f(0)}H$ for $1\leq j\leq l$.
    Then there exists a holomorphic map $F:\Delta_\delta^l\times\Delta\rightarrow X$ for some $\delta>0$ such that $\tau\mapsto f_\tau:=F(\tau,\cdot)$ is of class $C^2$ with values in $W^{1,p}(\Delta,X)$ and
    $$f_0=f,\qquad f_\tau(0)\in H \quad\text{and}\quad \partial_{\tau_j}f_\tau|_{\tau=0}=\xi_j,\quad 1\leq j\leq l.$$
    If $\xi_j(0)=0$ for every $j$, we may take $f_\tau(0)=f(0)$.
\end{lemma}
\begin{proof}
    Take graph coordinates $T,K$ as in the proof of Lemma~\ref{lemma sec 3:disc min}.
    Put
    $$v(z)=T(z,f(z))\quad\text{and}\quad
    b_j(z)=d_xT(z,f(z))\xi_j(z),\qquad 1\leq j\leq l.$$
    Since $H$ is smooth, there is a holomorphic map $\gamma:\Delta_\delta^l\rightarrow H$ such that
    $$\gamma(0)=f(0)\quad\text{and}\quad
    \partial_{\tau_j}\gamma(0)=\xi_j(0),\qquad 1\leq j\leq l.$$
    Set
    $$F(\tau,z)=K\left(z,v(z)-v(0)+T(0,\gamma(\tau))+\sum_{j=1}^l\tau_j(b_j(z)-b_j(0))\right).$$
    Since $p>2$, by \cite[Remark~5.4]{LSWZ26}, we have
    $$v,b_1,\ldots,b_l\in W^{1,p}(\Delta,\CC^n)\cap C^0(\overline\Delta,\CC^n).$$
    By the compactness of the graph of $f$ over $\overline\Delta$, $f_\tau$ is well defined after shrinking $\delta$.
    By construction, we have
    $$f_0=f,\qquad f_\tau(0)=\gamma(\tau)\quad\text{and}\quad \partial_{\tau_j}f_\tau|_{\tau=0}=\xi_j.$$
    Then by the continuity of the multiplication $W^{1,p}(\Delta)\times W^{1,p}(\Delta)\longrightarrow W^{1,p}(\Delta)$,
    $\tau\mapsto f_\tau$ is of class $C^2$ with values in $W^{1,p}(\Delta,X)$ (see the proof of \cite[Lemma~5.3]{LSWZ26}).
    Finally, if $\xi_j(0)=0$ for every $j$, we may take $\gamma(\tau)\equiv f(0)$ and hence $f_\tau(0)=f(0)$.
\end{proof}

In Section~\ref{Section:A uniform estimate for the extension},
we need an estimate for the second variation of $A$ when the frame is unitary on $\partial\Delta$ with respect to an auxiliary metric.

\begin{lemma}\label{lemma sec 3:disc var}
    Let $\widehat{h}$ be a smooth Hermitian metric on $TX$ such that $C^{-1}h^\omega\leq\widehat{h}\leq Ch^\omega$ for some constant $C\geq1$.
    Assume that its Chern curvature and $dd^c\operatorname{tr}_{\widehat{h}}h^\omega$ are bounded with respect to $\omega$.
    Let $f\in W^{1,p}(\Delta,X)$ be a holomorphic disc with $f(0)\in H$.
    Take a frame $e=(e_1,\ldots,e_n)$ given by Lemma~\ref{lemma:disc unitary} with respect to $\widehat{h}$ such that
    $$\operatorname{Span}_{\CC}\{e_1(0),\ldots,e_{n-1}(0)\}=T_{f(0)}H.$$
    Put $(\xi_1,\ldots,\xi_n)=(e_1,\ldots,e_{n-1},ze_n)$.
    Then there is a constant $C_{\widehat{h}}>0$ independent of $f$ such that
    \begin{equation}\label{ineq:disc trace}
        \sum_{j=1}^n\mathcal{H}_{\xi_j}A\leq C_{\widehat{h}}(1+A(f)).
    \end{equation}
\end{lemma}

\begin{proof}
    Consider
    $$G_e=(\widehat{h}(e_k,e_j))_{j,k},\qquad G=(h^\omega(e_k,e_j))_{j,k}\quad\text{and}\quad S_\omega=\sum_{j=1}^n h^\omega(\xi_j,\xi_j).$$
    Let $V\in W^{2,p/2}(\Delta)\cap C^0(\overline\Delta)$ satisfy $dd^cV=f^*\omega$ on $\Delta$ and $V|_{\partial\Delta}=0$.
    Then $V\leq0$.
    For every $v\in\mathbb{C}^n$ with $|v|=1$, by applying the curvature bound to the section with constant coefficients $v^*$ in the dual frame, we obtain
    $$dd^c\log(v^*G_e^{-1}v)\geq-Cf^*\omega.$$
    Since $G_e|_{\partial\Delta}=I_n$, the maximum principle implies that
    $$\log(v^*G_e^{-1}v)+CV\leq0 \quad\text{and hence}\quad G_e\geq e^{CV}I_n.$$
    For $F:=(\operatorname{tr}_{\widehat{h}}h^\omega)\circ f=\operatorname{tr}(G_e^{-1}G)\leq nC$, we have
    $$S_\omega\geq |z|^2\operatorname{tr}G\geq |z|^2e^{CV}F
    \geq F-C'(1-|z|^2-V)
    \quad\text{and}\quad S_\omega|_{\partial\Delta}=F|_{\partial\Delta}.$$
    Thus $\widetilde{f}:=S_\omega-F+C'(1-|z|^2-V)\geq0$ and $\widetilde{f}|_{\partial\Delta}=0$.
    Since $f$ and the $\xi_j$ are holomorphic and of class $W^{1,p}$, the coefficients of $dd^cS_\omega$ involve only bounded functions and products of at most two first derivatives in local coordinates.
    Hence $dd^c\widetilde{f}$ has an $L^{p/2}$ density.
    Since $\widetilde{f}|_{\partial\Delta}=0$, by Green's formula, we have
    $$-\int_{\partial\Delta}\widetilde{f}(rz)\frac{ds(z)}{2\pi}=\int_r^1\frac{2}{s}\left(\int_{\Delta_s}dd^c\widetilde{f}\right)ds.$$
    Dividing both sides by $\log(1/r^2)$ and letting $r$ tend to $1$, we obtain
    $$\int_\Delta dd^c\widetilde{f}=-\lim_{r\rightarrow1}\frac{1}{\log(1/r^2)}\int_{\partial\Delta}\widetilde{f}(rz)\frac{ds(z)}{2\pi}\leq0.$$
    Since $-Cf^*\omega\leq dd^cF\leq Cf^*\omega$ and $\int_\Delta dd^c(1-|z|^2)=-1$, by \eqref{eq:disk order 2}, we obtain
    $$\sum_{j=1}^n\mathcal{H}_{\xi_j}A=\pi\int_\Delta dd^cS_\omega\leq\pi\int_\Delta dd^cF+\pi C'(1+A(f))\leq C_{\widehat{h}}(1+A(f)).$$
\end{proof}

We next establish a variational inequality for $J_{t,\beta}$.
Since $u$ may be singular, we apply the submean inequality to the
variation of the center after adding a local potential of $\alpha|_H$.

\begin{lemma}\label{lemma sec 3:disc constraint}
    Assume that $u\in\PSH(H,\alpha|_H)$ and $f$ is a minimizer of $J_{t,\beta}$ on $\mathcal{B}_H$.
    Put $\mu=te^{-q(f)}$.
    Then for every holomorphic section $\xi$ of $f^*TX$ of class $W^{1,p}$ satisfying
    $$\xi(0)\in T_{f(0)}H\quad\text{and}\quad
    \partial_\xi(A-\beta\Psi)=0,$$
    we have
    \begin{equation}\label{eq:disc test}
        0\leq\mathcal{H}_\xi A-\beta\mathcal{H}_\xi\Psi+\mu\left(\frac12\int_{\partial\Delta}
        S_{\alpha-dd^c\varphi}\,ds+c\mathcal{H}_\xi W\right).
    \end{equation}
\end{lemma}
\begin{proof}
    Let $f_\tau$ be the family given by Lemma~\ref{lemma sec 3:disc frame} with $\partial_\tau f_\tau|_{\tau=0}=\xi$.
    By Lemma~\ref{lemma: disc variations}, $f_\tau\in\mathcal B_H$ and the function $\widetilde{f}(\tau):=J_{t,\beta}(f)-(A-\beta\Psi)(f_\tau)$ is of class $C^2$.
    Since $\widetilde{f}(0)=\mu>0$, we have $\widetilde{f}(\tau)>0$ for $|\tau|$ small.
    Since $f$ is a minimizer, we obtain
    $$u(f_\tau(0))\leq(Q_\alpha-M_\varphi+cW)(f_\tau)+\log t-\log \widetilde{f}(\tau).$$
    Let $\psi$ be a smooth local potential of $\alpha$ near $f(0)$.
    Since $u\in\PSH(H,\alpha|_H)$ and $\tau\mapsto f_\tau(0)$ is holomorphic with values in $H$, the function $\tau\mapsto(u+\psi)(f_\tau(0))$ is subharmonic.
    Consider
    $$g(\tau)=(Q_\alpha-M_\varphi+cW)(f_\tau)+\log t-\log \widetilde{f}(\tau)+\psi(f_\tau(0)).$$
    Then $g$ is of class $C^2$ and
    $(u+\psi)(f_\tau(0))\leq g(\tau)$.
    By the submean inequality, for $r>0$ sufficiently small, we have
    \begin{align*}
        g(0)=(u+\psi)(f(0))\leq\int_{\partial\Delta}(u+\psi)(f_{rz}(0))\frac{ds(z)}{2\pi}
        &\leq\int_{\partial\Delta}g(rz)\frac{ds(z)}{2\pi}   \\
        &=g(0)+r^2\partial_\tau\partial_{\bar\tau}g(0)+o(r^2).
    \end{align*}
    This implies that $\partial_\tau\partial_{\bar\tau}g(0)\geq0$.
    Note that $\partial_\tau \widetilde{f}(0)=-\partial_\xi(A-\beta\Psi)=0$.
    By \eqref{eq:disk order 2}, we have
\[\partial_\tau\partial_{\bar\tau}\psi(f_\tau(0))
|_{\tau=0}+\mathcal{H}_\xi(Q_\alpha-M_\varphi)
=\frac12\int_{\partial\Delta}S_{\alpha-dd^c\varphi}\,ds,\quad
-\partial_\tau\partial_{\bar\tau}\log \widetilde{f}(\tau)|_{\tau=0}
=\frac{\mathcal{H}_\xi(A-\beta\Psi)}{\mu}.\]
    Therefore, \eqref{eq:disc test} holds.
\end{proof}

\subsection{Concentration and the index estimate} \label{subsection:Concentration and the index estimate}

In this subsection, we extend the results of the previous two subsections to the orbifold setting.
Let $Z$ be an $n$-dimensional K\"ahler manifold and $\varpi:Z\rightarrow\Delta_R$ a proper holomorphic map.
Let $H\subset\varpi^{-1}(0)$ be a smooth compact hypersurface.
Let $D_1,\ldots,D_l$ be prime divisors on $Z$ such that $H+\sum_{i=1}^lD_i$ is a reduced simple normal crossing divisor.
Assume that the family and the divisors extend over a larger disc and that $\varpi$ is a submersion near $|t|=R$.

For positive integers $r_1,\ldots,r_l$, let
$\pi:\mathcal{Z}\rightarrow Z$ be the orbifold obtained by taking the $r_i$-th root along $D_i$ for $1\leq i\leq l$ (see \cite[Section~1.1]{Eys18} and cf.~\cite[Definition~2.2.4 and Example~2.4.1]{Cad07}).
In local coordinates $(U,(x_1,\ldots,x_n))$ in which $D_i\cap U=\{x_i=0\}$ for $1\leq i\leq k$ and $D_i\cap U=\emptyset$ for $k+1\leq i\leq l$, the local covering map is given by
$$(y_1,\ldots,y_n)\longmapsto(y_1^{r_1},\ldots,y_k^{r_k},y_{k+1},\ldots,y_n),$$
with the natural action of $\mu_{r_1}\times\cdots\times\mu_{r_k}$, where $\mu_r$ denotes the group of $r$-th roots of unity.
Then we have
$$K_{\mathcal{Z}}=\pi^*\left(K_Z+\sum_{i=1}^l\left(1-\frac1{r_i}\right)D_i\right).$$
For simplicity, we still denote $\pi^{-1}(H)$ by $H$ and $\varpi\circ\pi:\mathcal{Z}\rightarrow\Delta_R$ by $\varpi$.
A function on $\mathcal{Z}$ is said to be smooth (resp.~plurisubharmonic) if its pullback to each local cover is smooth (resp.~plurisubharmonic).

Let $\omega$ be a complete orbifold K\"ahler form on $\mathcal{Z}$ with bounded curvature.
Assume that there exist constants $\delta,C>0$ such that for every $x\in\mathcal{Z}$, there exist a uniformizing local chart $\pi_x:\widetilde{U}_x\rightarrow U_x$ with $x\in U_x$ and a point $\widetilde{x}\in\pi_x^{-1}(x)$ admitting a coordinate ball of radius $\delta$ centered at $\widetilde{x}$ with coordinates $(z_1,\ldots,z_n)$ on which
$$C^{-1}\left(\frac{\sqrt{-1}}{2}\sum_{j=1}^n dz_j\wedge d\bar z_j\right)\leq\pi_x^*\omega\leq C\left(\frac{\sqrt{-1}}{2}\sum_{j=1}^n dz_j\wedge d\bar z_j\right).$$
In particular, there exists a constant $s_0>0$ independent of $x\in\mathcal{Z}$ such that $B_\omega(x,s_0)\subset U_x$.

A holomorphic disc $f$ in $\mathcal{Z}$ consists of a holomorphic disc $\pi\circ f$ in $Z$ and line bundles $\mathcal{R}_i$ on $\Delta$ with sections $\sigma_i$ and isomorphisms
$$(\mathcal{R}_i,\sigma_i)^{\otimes r_i}\simeq(\pi\circ f)^*(\mathcal{O}_Z(D_i),s_{D_i}),\quad 1\leq i\leq l.$$
For a sequence of holomorphic discs $f_j:\Delta\rightarrow\mathcal{Z}$, we denote the corresponding line bundles and sections by $\mathcal{R}_{i,j}$ and $\sigma_{i,j}$, respectively.
For a form $\rho$ on $Z$, we write $f^*\rho=(\pi\circ f)^*\rho$.
In this subsection, $\mathcal{A}_H$ and $\mathcal{B}_H$ denote the corresponding families of discs in $\mathcal{Z}$ centered on $H$.
For $f\in\mathcal{A}_H$, we assume that the projection and the root data can extend holomorphically to a neighborhood of $\overline\Delta$.

We now explain why Lemmas~\ref{lemma sec 3:disc min}--\ref{lemma sec 3:disc constraint} still apply in this setting.

Let $f:\Delta\rightarrow\mathcal{Z}$ be a holomorphic disc.
If $(\pi\circ f)(\Delta_s(b))\subset U_x$, then, since $\Delta_s(b)$ is simply connected, we may choose local frames of $\mathcal{R}_i$ such that
$$\sigma_i^{r_i}=x_i\circ\pi\circ f,\qquad 1\leq i\leq k.$$
Thus $f$ admits a holomorphic lift $\widetilde{f}:\Delta_s(b)\rightarrow\widetilde{U}_x$ with
$$\pi_x\circ\widetilde{f}=\pi\circ f \quad\text{and}\quad f^*\omega=\widetilde{f}^*(\pi_x^*\omega).$$
By the uniform coordinate bounds on the local covers, the argument in \cite[Lemma~2.2]{LSWZ26} gives \eqref{ineq:disc small}.
Let $\{f_j\}$ be a minimizing sequence as in the proof of Lemma~\ref{lemma sec 3:disc min}.
By the properness of $\varpi$ and the local uniform bounds on $|f_j'|_{h^\omega}$, after passing to a subsequence, we have
$$\pi\circ f_j\longrightarrow F\quad\text{in }C^\infty_\loc(\Delta,Z).$$
Take a countable covering of $\Delta$ by relatively compact discs whose closures are mapped by $F$ into uniformizing charts.
In suitable local frames, the sections $\sigma_{i,j}$ and the transition functions $g_{i,j}$ of $\mathcal{R}_{i,j}$ satisfy
$$\sigma_{i,j}^{r_i}=d_i\circ\pi\circ f_j \quad\text{and}\quad g_{i,j}^{r_i}=g_i\circ\pi\circ f_j,$$
where $d_i$ and $g_i$ are the local defining functions of $D_i$ and the transition functions of $\mathcal{O}_Z(D_i)$, respectively.
By Montel's theorem and a diagonal argument, we may assume that $\sigma_{i,j}$ and $g_{i,j}$ converge locally uniformly.
Since the transition relations and the cocycle conditions are preserved under locally uniform convergence, we obtain a holomorphic disc $f:\Delta\rightarrow\mathcal{Z}$ with $\pi\circ f=F$.
The boundary estimates follow as in the proof of Lemma~\ref{lemma sec 3:disc min} on the local covers.

Let $f:\Delta\rightarrow\mathcal{Z}$ be a holomorphic disc continuous up to $\partial\Delta$.
By \cite[Theorem~5.1]{LSWZ26}, the graph of $\pi\circ f$ over $\overline{\Delta}$ admits a Stein neighborhood $\Omega\subset\CC\times Z$.
Since the graph is compact and contractible, the line bundles $\operatorname{pr}_2^*\mathcal{O}_Z(D_i)$ are topologically trivial on a sufficiently small neighborhood of the graph.
Thus, by taking $\Omega$ sufficiently small, they are holomorphically trivial on $\Omega$ by the Oka-Grauert principle.

Under these trivializations, let $d_i^\Omega\in\mathcal{O}(\Omega)$ be the holomorphic function corresponding to $\operatorname{pr}_2^*s_{D_i}$ and put
$$\widetilde{\Omega}=\left\{(z,x,w)\in\Omega\times\CC^l~\big|~w_i^{r_i}=d_i^\Omega(z,x),\quad 1\leq i\leq l\right\}.$$
Since $\sum_{i=1}^lD_i$ has simple normal crossings, $\widetilde{\Omega}$ is a complex manifold and the projection $\widetilde\Omega\rightarrow\operatorname{pr}_1(\Omega)$ is a holomorphic submersion.
Since $\Delta$ is simply connected, by the above isomorphisms, the graph of $f$ lifts to a holomorphic section $\widetilde{f}$ of this submersion over $\Delta$.
The section extends continuously to $\overline{\Delta}$, since each root extends continuously at its zeros and admits a local continuous branch elsewhere.
Moreover,
$$\widetilde f^*T_{\widetilde{\Omega}/\operatorname{pr}_1(\Omega)}\simeq f^*T\mathcal{Z}.$$
By applying \cite[Theorem~5.1]{LSWZ26} to $\widetilde f$ as in the proof of \cite[Lemma~5.2]{LSWZ26}, we obtain the graph coordinates used in Lemmas~\ref{lemma sec 3:disc min} and \ref{lemma sec 3:disc frame}.
Since the pullbacks of the metrics and forms agree on overlaps, Lemmas~\ref{lemma: disc variations} and \ref{lemma:disc unitary} and Proposition~\ref{prop:disc sumprop} also apply.

Let $\alpha$ be a smooth closed real $(1,1)$-form on $\mathcal{Z}$ with $|\alpha|_\omega$ bounded and take $u\in\PSH(H,\alpha|_H)$ with $u\not\equiv-\infty$.
Recall that $q_0(f)=u(f(0))-Q_\alpha(f)$.
Put
\begin{equation}\label{eq:disc level}
    L=\lim_{b\rightarrow+\infty}\inf\{A(f)~|~
    f\in\mathcal{A}_H,\ q_0(f)>b\},
\end{equation}
where $\inf\emptyset=+\infty$.
For $A(f)<e_0$, by applying \eqref{ineq:disc small} on balls of radius $1/4$ centered in $\Delta_{1/2}$, we obtain $\sup_{\Delta_{1/2}}|f'|_{h^\omega}^2\leq CA(f)$.
Since $\log(1/|z|^2)$ is integrable on $\Delta$ and bounded on $\Delta\setminus\Delta_{1/2}$, we have $|Q_\alpha(f)|\leq C'A(f)$.
As $u$ is bounded from above on $H$, it follows that $L>0$.

Let $h_{K_{\mathcal{Z}}}$ be the metric on $K_{\mathcal{Z}}$ induced by $\omega$.
For a class $\widehat{\Gamma}\in H_2(Z,\mathbb{Z})$, we define
$$K_{\mathcal{Z}}\cdot\widehat\Gamma:=\left(K_Z+\sum_{i=1}^l\left(1-\frac1{r_i}\right)D_i\right)\cdot\widehat{\Gamma}.$$

\begin{proposition}\label{disc:index}
    With the above notation, the following assertions hold.
    \begin{itemize}
        \item[(1)] Assume that
        $\alpha=\frac{i}{2\pi}\Theta_{K_{\mathcal{Z}},h_{K_{\mathcal{Z}}}}+\lambda+d_0\omega,$ where $\lambda$ is a smooth semi-positive $(1,1)$-form on $\mathcal{Z}$ and $d_0>0$.
        If $\sup_{\mathcal{A}_H}(q_0-\tau Q_\omega)=+\infty$ for some $\tau>0$, then $L<+\infty$.

        \item[(2)] Assume that $L<+\infty$.
        In the definition of $J_{t,\beta}$, we take $c=0$ so that $q(f)=q_0(f)+M_\varphi(f)$.
        There exists a constant $D>0$ such that for every $\varphi\in C^\infty_c(\mathcal{Z},\RR)$, there exist a sequence $\beta_j\rightarrow0$ of positive numbers and a sequence of holomorphic discs $f_j\in\mathcal{B}_H$ satisfying
        $$J_{e^j,\beta_j}(f_j)=\min_{\mathcal{B}_H}J_{e^j,\beta_j}$$ with the following properties.
        As $j\rightarrow+\infty$, we have
        \begin{align*}
            q_0(f_j)\rightarrow+\infty,\quad
            f_j^*\omega\rightharpoonup L\delta_0
            \quad\text{on }\overline{\Delta},
            B(f_j)\rightarrow0\quad\text{and}\quad
            \varlimsup_{j\rightarrow+\infty}
            \int_\Delta f_j^*\alpha\leq0.
        \end{align*}

        After passing to a subsequence, there exist a point $y\in\varpi^{-1}(0)\subset Z$ and a class $\widehat\Gamma\in H_2(Z,\mathbb{Z})$ such that
        $$\pi\circ f_j\longrightarrow y\quad\text{uniformly on }\{z\in\overline\Delta~|~r\leq|z|\leq1\}$$
        for every $0<r<1$.
        Moreover, $\pi\circ f_j$ admit continuous extensions $\widehat{F}_j:\mathbb{P}^1\rightarrow Z$ satisfying
        $$\widehat{F}_j(\infty)=y\quad\text{and}\quad(\widehat{F}_j)_*[\mathbb{P}^1]=\widehat\Gamma.$$
        For every smooth closed real $(1,1)$-form $\rho$ on $Z$, we have
        \begin{align*}
            \lim_{j\rightarrow+\infty}
            \int_\Delta(\pi\circ f_j)^*\rho =\{\rho\}\cdot\widehat{\Gamma}, \quad\text{and}\quad
            \lim_{j\rightarrow+\infty}\int_\Delta f_j^*\left(\frac{i}{2\pi}\Theta_{K_{\mathcal{Z}},h_{K_{\mathcal{Z}}}}\right)=K_{\mathcal{Z}}\cdot\widehat{\Gamma}.
        \end{align*}

        Let $\pi_y:\widetilde{U}_y\rightarrow U_y$ be a local uniformizing chart centered at $y$ as above, with $\pi_y^{-1}(y)=\{\widetilde{y}\}$.
        For all sufficiently large $j$, let $\widetilde{f}_j$ be a lift of $f_j$ to $\widetilde{U}_y$ on the universal cover of $\{z\in\Delta~|~1/2<|z|<1\}$ compatible with its root data.
        Then the monodromy element of the root data
        $$g=(e^{2\pi i a_i})_{i:y\in D_i}\in\prod_{i:y\in D_i}\mu_{r_i},\qquad 0\leq a_i<1,$$
        is independent of $j$ and satisfies
        $$\widetilde f_j(r,\theta+2\pi)=g\cdot\widetilde f_j(r,\theta), \qquad 1/2<r<1,\quad\theta\in\mathbb{R}.$$
        Put $a_i=0$ if $y\notin D_i$.
        Then
        \begin{equation}\label{eq:disc age}
            D_i\cdot\widehat\Gamma\equiv-r_i a_i
            \pmod{r_i},\qquad 1\leq i\leq l.
        \end{equation}
        Put $\operatorname{age}(g)=\sum_{i=1}^l a_i$.
        Let $a$ be the number of eigenvalues greater than $D$, counted with multiplicities, of the restriction of $h^{dd^c\varphi}_{\widetilde{y}}$ to the fixed subspace of $dg_{\widetilde{y}}$ in $T_{\widetilde{y}}\widetilde{U}_y$ with respect to $h^\omega_{\widetilde{y}}$.
        Then
        \begin{equation}\label{eq:index}
            J:=-K_{\mathcal{Z}}\cdot\widehat\Gamma
            +\operatorname{age}(g)\in\mathbb{Z}
            \quad\text{and}\quad J+a\leq2.
        \end{equation}
    \end{itemize}
\end{proposition}
\begin{proof}
    We first prove (1).
    Fix $0<c<\tau$ and $0<2n\beta<d_0$.
    Take $\varphi=0$ and let $f_{t,\beta}$ be a minimizer of $J_{t,\beta}$ given by Lemma~\ref{lemma sec 3:disc min}~(1).
    Since $W\leq Q_\omega$ and $c<\tau$, we have
    $$q=q_0-cW\geq q_0-\tau Q_\omega.$$
    Hence $\sup_{\mathcal{A}_H}q=+\infty$.
    For every $g\in\mathcal{A}_H$, we have
    $$e^{-q(f_{t,\beta})}\leq\frac{J_{t,\beta}(f_{t,\beta})}{t}\leq e^{-q(g)}+\frac{A(g)-\beta\Psi(g)}{t}.$$
    Letting $t\rightarrow+\infty$ and then taking the infimum over $g\in\mathcal{A}_H$, we obtain $q(f_{t,\beta})\rightarrow+\infty$.

    For every $0<r<1$, since
    $$A((f_{t,\beta})_r)\leq A(f_{t,\beta}) \quad\text{and}\quad \Psi((f_{t,\beta})_r)\geq\Psi(f_{t,\beta}),$$
    the minimality of $f_{t,\beta}$ implies that $q((f_{t,\beta})_r)\leq q(f_{t,\beta})$.
    Hence
    $$Q_\alpha(f_{t,\beta})-Q_\alpha((f_{t,\beta})_r)\leq-c\big(W(f_{t,\beta})-W((f_{t,\beta})_r)\big)\leq0.$$
    Since $\int_0^1\min\{\log(1/y),\log(1/x)\}\,dx=1-y$ for $0<y\leq1$, by \eqref{eq:disc rad} and Fubini's theorem, we obtain
    \begin{align*}
        \int_\Delta f_{t,\beta}^*\alpha
        &=\lim_{r\rightarrow1}
        \frac{Q_\alpha(f_{t,\beta})-Q_\alpha((f_{t,\beta})_r)}
        {\log(1/r^2)}\leq0,\\
        \int_\Delta(1-|z|^2)f_{t,\beta}^*\alpha
        &=\int_0^1\big(Q_\alpha(f_{t,\beta})
        -Q_\alpha((f_{t,\beta})_{\sqrt{x}})\big)\,dx\leq0.
    \end{align*}
    Since $\alpha=-\frac{1}{2\pi}\operatorname{Ric}(\omega)+\lambda+d_0\omega$ and $\lambda\geq0$, in the notation of Proposition~\ref{prop:disc sumprop}, we have
    $$I_A(f_{t,\beta})\geq2\pi d_0A(f_{t,\beta}) \quad\text{and}\quad I_W(f_{t,\beta})\geq2\pi d_0W(f_{t,\beta}).$$

    Put $\mu=te^{-q(f_{t,\beta})}$.
    For holomorphic variations fixing the center of $f_{t,\beta}$, the minimality of $f_{t,\beta}$ implies that
    $$\partial_\xi(A-\beta\Psi)=\mu\partial_\xi q=-\mu\partial_\xi(Q_\alpha+cW).$$
    By \eqref{eq:disk order 1}, $\partial_\xi q$ is given by \cite[(4.11)]{LSWZ26} with $\sigma=-4\pi\alpha$.
    As in the proof of \cite[Lemma~6.2]{LSWZ26}, we may choose $e$ and $\Phi$ as in Proposition~\ref{prop:disc sumprop} such that the sections $(\xi_1,\ldots,\xi_n)=e\Phi$ satisfy
    $$\xi_j(0)=0\quad\text{and}\quad \partial_{\xi_j}q=\partial_{\xi_j}(A-\beta\Psi)=0\quad\text{for }1\leq j\leq n.$$
    Since $h^\omega(\xi_j,\xi_k)=\delta_{jk}$ on $\partial\Delta$, summing \eqref{eq:disc test} over $j$ and using \eqref{eq:disk order 2} and \eqref{eq:disc sum}, we obtain
    \begin{align*}
        0&\leq d_\Phi-\frac{I_A(f_{t,\beta})}{2\pi}+2n\beta A(f_{t,\beta})+\mu(C+cD_\Phi-\frac{cI_W(f_{t,\beta})}{2\pi})        \\
        &\leq n+1-(d_0-2n\beta)A(f_{t,\beta})+\mu\big(C+c(n+1)-cd_0W(f_{t,\beta})\big),
    \end{align*}
    where $C=\sup_{\mathcal{Z}}|\operatorname{tr}_\omega\alpha|$.
    Since $W(f_{t,\beta})\leq A(f_{t,\beta})$, it follows that
    $$W(f_{t,\beta})\leq\max\left\{\frac{n+1}{d_0-2n\beta},\frac{C+c(n+1)}{cd_0}\right\}.$$

    By Lemma~\ref{lemma:disc scaling}, we have
    \begin{align*}
        A((f_{t,\beta})_{1/2})\leq\frac{4}{3}W(f_{t,\beta}),  \quad\text{and}\quad
        |Q_\alpha(f_{t,\beta})-Q_\alpha((f_{t,\beta})_{1/2})|\leq C'W(f_{t,\beta})
    \end{align*}
    for some constant $C'>0$ independent of $t$.
    Consequently,
    $$q_0((f_{t,\beta})_{1/2})\geq q(f_{t,\beta})-C'W(f_{t,\beta})\longrightarrow+\infty\quad\text{as }t\rightarrow+\infty.$$
    Since $(f_{t,\beta})_{1/2}\in\mathcal{A}_H$ and $A((f_{t,\beta})_{1/2})$ is uniformly bounded, we obtain $L<+\infty$.

    We now prove (2). Assume that $L<+\infty$.

    \medskip
    \textbf{Step 1. Concentration of the area.}

    Fix $\varphi\in C^\infty_c(\mathcal{Z},\RR)$ and take $c=0$, so that $q=q_0+M_\varphi$.
    Since $|M_\varphi|\leq\sup_{\mathcal{Z}}|\varphi|$, replacing $q_0$ by $q$ in \eqref{eq:disc level} does not change $L$.
    Hence we may choose $g_j\in\mathcal{A}_H$ and $0<\beta_j\leq1/j$ such that
    $$q(g_j)>2j,\qquad A(g_j)\leq L+\frac{1}{j} \quad\text{and}\quad -\beta_j\Psi(g_j)\leq\frac{1}{j}.$$
    Let $f_j$ be a minimizer of $J_{e^j,\beta_j}$ given by Lemma~\ref{lemma sec 3:disc min}~(1) and set $\mu_j=e^{j-q(f_j)}$.
    We have
    $$A(f_j)-\beta_j\Psi(f_j)+\mu_j\leq J_{e^j,\beta_j}(g_j)\leq L+\frac2j+e^{-j}.$$
    Since $\Psi(f_j)\leq0$ and $M_\varphi$ is bounded, we obtain $q_0(f_j)\rightarrow+\infty$.
    For every fixed $0<r<1$, by Lemma~\ref{lemma:disc scaling},
    $$q_0((f_j)_r)\geq q_0(f_j)-2C_\alpha A(f_j)\log(1/r)\longrightarrow+\infty.$$
    Since $(f_j)_r\in\mathcal{A}_H$, by \eqref{eq:disc level}, we obtain
    $$L\leq\varliminf_{j\rightarrow+\infty}A((f_j)_r)\leq\varlimsup_{j\rightarrow+\infty}A(f_j)\leq L.$$
    Thus $A(f_j)\rightarrow L$, $\mu_j\rightarrow0$ and $\int_{\Delta\setminus\Delta_r}f_j^*\omega=A(f_j)-A((f_j)_r)\longrightarrow0$ for every $0<r<1$.
    Hence $f_j^*\omega\rightharpoonup L\delta_0$ on $\overline\Delta$.

    For $z,\zeta\in\Delta_r$ with $z\ne\zeta$ and  $G(z,\zeta)=\log\left|\frac{z-\zeta}{1-z\bar\zeta}\right|^2$ defined in Section~\ref{Section:Preliminary}, we have
    $$\frac{d}{d\log r^2}(-G(z/r,\zeta/r))=\Re\frac{r^2+z\bar{\zeta}}{r^2-z\bar{\zeta}}>0.$$
    For $3/4<r<1$, the right hand side is at least $1/2$ on $\Delta_{1/4}^2$ for $z\neq\zeta$.
    Note that $G\leq0$.
    After a change of variables in $\Psi((f_j)_r)$, integrating the above inequality, we obtain
    $$\frac{\Psi((f_j)_r)-\Psi(f_j)}{\log(1/r^2)}\geq\frac12\left(\int_{\Delta_{1/4}}f_j^*\omega\right)^2\geq\frac{L^2}{8}$$
    for $j$ sufficiently large.
    On the other hand, by the minimality of $f_j$, for every $0<r<1$, we have
    \begin{equation}\label{ineq:disc comparison}
        A(f_j)-A((f_j)_r)+\beta_j\big(\Psi((f_j)_r)-\Psi(f_j)\big)\leq\mu_j\left(e^{q(f_j)-q((f_j)_r)}-1\right).
    \end{equation}
    Since $M_\varphi(f_j)=\varphi(f_j(0))+Q_{dd^c\varphi}(f_j)$ and $A(f_j)\rightarrow L$, by Lemma~\ref{lemma:disc scaling}, for $1/2\leq r<1$, we have
    $$|q(f_j)-q((f_j)_r)|\leq 2C_{\alpha-dd^c\varphi}A(f_j)\log(1/r)\leq C_\varphi(1-r).$$
    Since $\Psi((f_j)_r)\geq\Psi(f_j)$, it follows that
    \begin{equation}\label{ineq:disc collar}
        \int_{\Delta\setminus\Delta_r}f_j^*\omega
        \leq\mu_j\big(e^{C_\varphi(1-r)}-1\big)
        \leq C'_\varphi\mu_j(1-r).
    \end{equation}
    Consequently, by \eqref{eq:disc rad}, we have
    $$\pi B(f_j)\leq\frac{C'_\varphi}{2}\mu_j
    \longrightarrow0.$$

    By \eqref{eq:disc rad} and the Cauchy-Schwarz inequality,
    $$|D_rM_\varphi((f_j)_r)|
    \leq C_\varphi\sqrt{B(f_j)}.$$
    Dividing \eqref{ineq:disc comparison} by $\log(1/r^2)$ and letting $r\rightarrow1$, we obtain
    $$\pi B(f_j)+\frac{\beta_j L^2}{8}\leq\mu_j\left(-\int_\Delta f_j^*\alpha+C_\varphi\sqrt{B(f_j)}\right)$$
    for all sufficiently large $j$.
    Since $A(f_j)\rightarrow L>0$ and $C_\varphi\sqrt{B(f_j)}\rightarrow0$, we have
    $$0\leq\frac{\pi B(f_j)+\beta_j L^2/8}{\mu_j}\leq-\int_\Delta f_j^*\alpha+C_\varphi\sqrt{B(f_j)}\leq C_\alpha(L+1)+1$$
    for all sufficiently large $j$.
    Consequently,
    \begin{equation}\label{ineq:disc B}
        B(f_j)+\beta_j\leq C\mu_j\quad\text{and}\quad\varlimsup_{j\rightarrow+\infty}\int_\Delta f_j^*\alpha\leq0,
    \end{equation}
    where $C$ is independent of $\varphi$.

    By \eqref{ineq:disc small} and the concentration of the area at $0$, $|f_j'|_{h^\omega}\rightarrow0$ locally uniformly on $\Delta\setminus\{0\}$.
    Since $\varpi$ is proper and $|\varpi\circ f_j(z)|\leq R|z|$, after passing to a subsequence, $\pi\circ f_j$ converge locally uniformly on $\Delta\setminus\{0\}$ to a point $y\in Z$.
    Since $|\varpi(y)|\leq R|z|$ for every $z\in\Delta\setminus\{0\}$, we have $y\in\varpi^{-1}(0)$.

    For $3/4\leq|z|<1$, since $\Delta_{(1-|z|)/2}(z)\subset\Delta\setminus\Delta_{(3|z|-1)/2}$, by \eqref{ineq:disc small} and \eqref{ineq:disc collar}, we obtain
    $$|f_j'(z)|_{h^\omega}\leq C_\varphi\sqrt{\mu_j}(1-|z|)^{-1/2}$$
    for all sufficiently large $j$.
    Hence
    $$\sup_{\zeta\in\partial\Delta}\int_{3/4}^1|f_j'(r\zeta)|_{h^\omega}\,dr\leq C_\varphi\sqrt{\mu_j}\longrightarrow0.$$
    It follows that $\pi\circ f_j$ converge uniformly to $y$ on $\{z\in\overline\Delta~|~r\leq|z|\leq1\}$ for every $0<r<1$.
    By the maximum principle, $\varpi\circ f_j\rightarrow0$ uniformly on $\overline\Delta$.

    \medskip
    \textbf{Step 2. The homology class and the monodromy.}

    Let $R'\in(0,R)$ be a regular value of $|\varpi|$ and put $K:=\varpi^{-1}(\overline{\Delta}_{R'})\subset Z$.
    By Step~1, for all sufficiently large $j$, we have $(\pi\circ f_j)(\overline{\Delta})\subset\varpi^{-1}(\Delta_{R'})=\mathring{K}$.
    Since $K$ is compact, the pullback by $\pi$ of any fixed smooth Hermitian metric on $Z$ is bounded by $Ch^\omega$ on $\pi^{-1}(K)$.

    Put $r_0=1/2$.
    By Step~1, we may assume that
    $(\pi\circ f_j)(\overline{\Delta}\setminus\Delta_{r_0})\subset U_y$, where $U_y\Subset\mathring{K}$ is a coordinate ball centered at $y$ as in the statement.
    Identifying $U_y$ with a Euclidean ball centered at $0$, we extend $\pi\circ f_j$ continuously to $\widehat{F}_j:\mathbb{P}^1\rightarrow K$ by setting
    $$\widehat{F}_j(r\zeta)=\frac{1}{r}(\pi\circ f_j)(\zeta), \qquad \zeta\in\partial\Delta,\quad r\geq1,$$
    and $\widehat{F}_j(\infty)=y$.

    By Lemma~\ref{lemma sec 3:disc min}, the boundary trace of $\pi\circ f_j$ is of class $W^{1,2}$.
    In the coordinate $1/z$ near $\infty$, the above formula gives $\widehat{F}_j\in W^{1,2}(\mathbb{P}^1,Z)$ and
    $$\operatorname{Area}\big(\widehat F_j|_{\mathbb{P}^1\setminus\overline\Delta}\big)\leq C\int_{\partial\Delta}|f_j'|_{h^\omega}\,ds\leq C'\sqrt{B(f_j)}\longrightarrow0,$$
    where the area is computed with respect to a fixed smooth Hermitian metric on $Z$.

    Since $\widehat{F}_j(\mathbb{P}^1\setminus\Delta_{r_0})\subset U_y$, by convolution in the coordinate $w=1/z$ and a cut-off argument, we may approximate $\widehat{F}_j$ uniformly and in $W^{1,2}$ by smooth maps agreeing with $\widehat{F}_j$ on $\overline{\Delta}_{r_0}$ and mapping $\mathbb{P}^1\setminus\Delta_{r_0}$ into $U_y$.
    By the convexity of $U_y$, these maps are homotopic to $\widehat{F}_j$ in $K$.
    Moreover, their pullbacks of any smooth $2$-form converge in $L^1$ to its pullback by $\widehat F_j$.
    Thus, for every smooth closed real $2$-form $\eta$ on $K$, we have
    \begin{align*}
        \left|\{\eta\}\cdot(\widehat{F}_j)_*[\mathbb{P}^1]-\int_\Delta(\pi\circ f_j)^*\eta\right|=\left|\int_{\mathbb{P}^1\setminus\overline\Delta}\widehat{F}_j^*\eta\right|\leq C_\eta\sqrt{B(f_j)}\longrightarrow0.
    \end{align*}

    Since $A(f_j)\rightarrow L$, the pairings of $(\widehat{F}_j)_*[\mathbb{P}^1]$ with a basis of $H^2(K,\mathbb{Z})$ modulo torsion are bounded integers.
    Since $H_2(K,\mathbb{Z})$ is finitely generated, only finitely many classes $(\widehat{F}_j)_*[\mathbb{P}^1]$ occur.
    After passing to a subsequence, we may assume that $(\widehat{F}_j)_*[\mathbb{P}^1]\in H_2(K,\mathbb{Z})$ is independent of $j$.
    Denote its image in $H_2(Z,\mathbb{Z})$ by $\widehat{\Gamma}$.
    Thus, for every smooth closed real $(1,1)$-form $\rho$ on $Z$, we have
    $$\lim_{j\rightarrow+\infty}\int_\Delta(\pi\circ f_j)^*\rho=\{\rho\}\cdot\widehat{\Gamma}.$$
    Let $E$ be an effective divisor on $Z$ such that
    $y\notin\operatorname{Supp}E$.
    For all sufficiently large $j$, we have
    $$\widehat{F}_j(\mathbb{P}^1\setminus\Delta)\cap\operatorname{Supp}E=\emptyset.$$
    Thus, we have
    $$E\cdot\widehat{\Gamma}=\sum_{z\in\Delta}\operatorname{mult}_z((\pi\circ f_j)^*E)\geq0.$$

    Take a positive integer $m$ divisible by all the $r_i$.
    Let $\rho$ be $1/m$ times the first Chern form of a smooth Hermitian metric on
    $$\mathcal{O}_Z\left(mK_Z+\sum_{i=1}^lm\left(1-\frac1{r_i}\right)D_i\right).$$
    By the ramification formula, we have $\frac{i}{2\pi}\Theta_{K_{\mathcal{Z}},h_{K_{\mathcal{Z}}}}=\pi^*\rho+dd^c\psi$ for some smooth real function $\psi$ on $\mathcal{Z}$.
    Since $\pi^{-1}(K)$ is compact, by Stokes' formula and Step~1, we have
    $$\int_\Delta f_j^*dd^c\psi=\int_{\partial\Delta_{r_0}}f_j^*d^c\psi+O\left(\int_{\Delta\setminus\Delta_{r_0}}f_j^*\omega\right)\longrightarrow0.$$
    Therefore,
    $$\lim_{j\rightarrow+\infty}\int_\Delta f_j^*\left(\frac{i}{2\pi}\Theta_{K_{\mathcal{Z}},h_{K_{\mathcal{Z}}}}\right)=K_{\mathcal{Z}}\cdot\widehat\Gamma.$$

    Let $e_{i,j}$ and $c_i$ be holomorphic frames of $\mathcal{R}_{i,j}$ on $\Delta$ and $\mathcal{O}_Z(D_i)$ on $U_y$, respectively.
    By the isomorphism $\mathcal{R}_{i,j}^{\otimes r_i}\simeq(\pi\circ f_j)^*\mathcal{O}_Z(D_i)$, there exists a nowhere vanishing holomorphic function $\lambda_{i,j}$ on $\{z\in\Delta~|~r_0<|z|<1\}$ such that
    $$e_{i,j}^{\otimes r_i}=\lambda_{i,j}(\pi\circ f_j)^*c_i.$$
    For a nowhere vanishing holomorphic function $v$ on $\{z\in\Delta~|~r_0<|z|<1\}$, consider the winding number
    $$\operatorname{wind}(v):=\frac{1}{2\pi i}\int_{\partial\Delta_r}\frac{dv}{v}=\int_{\partial\Delta_r}d^c\log|v|^2\in\mathbb{Z},$$
    where $r_0<r<1$ and $\partial\Delta_r$ is positively oriented.
    This integer is independent of $r$.
    Since $\widehat{F}_j^*c_i$ is a continuous frame of $\widehat{F}_j^*\mathcal{O}_Z(D_i)$ on $\mathbb{P}^1\setminus\overline\Delta_{r_0}$ and
    $$\widehat{F}_j^*c_i=\lambda_{i,j}^{-1}e_{i,j}^{\otimes r_i} \quad\text{on }\{r_0<|z|<1\},$$
    we obtain
    \begin{align*}
        D_i\cdot\widehat{\Gamma}=\left\langle c_1(\widehat{F}_j^*\mathcal{O}_Z(D_i)),[\mathbb{P}^1]\right\rangle=\operatorname{wind}(\lambda_{i,j}^{-1})=-\operatorname{wind}(\lambda_{i,j}).
    \end{align*}

    On the universal cover of the annulus, $\lambda_{i,j}^{-1/r_i}e_{i,j}$ is a frame whose $r_i$-th tensor power is $(\pi\circ f_j)^*c_i$.
    Under $\theta\mapsto\theta+2\pi$, this frame is multiplied by $\exp\left(-\frac{2\pi i}{r_i}\operatorname{wind}(\lambda_{i,j})\right).$
    Since the corresponding root coordinate transforms by the inverse factor, for $y\in D_i$, we have
    $$e^{2\pi i a_i}=\exp\left(\frac{2\pi i}{r_i}\operatorname{wind}(\lambda_{i,j})\right)=\exp\left(-\frac{2\pi i}{r_i}D_i\cdot\widehat\Gamma\right).$$
    If $y\notin D_i$, we may take $c_i=s_{D_i}$ after shrinking $U_y$, so that $\lambda_{i,j}^{-1}=(\sigma_{i,j}/e_{i,j})^{r_i}$.
    Thus $D_i\cdot\widehat\Gamma\in r_i\mathbb{Z}$ in this case.
    This implies that $g$ is independent of $j$ and \eqref{eq:disc age} holds.

    \medskip
    \textbf{Step 3. Proof of \eqref{eq:index}.}

    Let $s$ be the order of $g$ and let $e^{2\pi i b_k}$, $0\leq b_k<1$, $1\leq k\leq n$, be the eigenvalues of $dg_{\widetilde y}$ on $T_{\widetilde y}\widetilde U_y$.
    Then $sb_k\in\mathbb{Z}$, $\sum_{k=1}^n b_k=\operatorname{age}(g)$, and $s\leq\prod_{i=1}^l r_i$.
    On the $s$-fold cover of the annulus $\{r_0<|z|<1\}$, write $z=re^{i\theta}$ with $\theta\in\mathbb{R}/(2\pi s\mathbb{Z})$ and put $z^{b_k}=r^{b_k}e^{ib_k\theta}$.
    Since $g^s=1$, the monodromy relation implies that $\widetilde f_j$ descends to this $s$-fold cover.
    Unless otherwise specified, all boundary norms below are taken on the covering circle $\mathbb{R}/(2\pi s\mathbb{Z})$, where $H^1=W^{1,2}$, $H^{1/2}=W^{1/2,2}$ and $H^{-1/2}=(H^{1/2})^*$.
    Denote by $\partial_\nu$ the outward normal derivative at $r=1$.

    In local coordinates $x=(x^1,\ldots,x^n)$ centered at $\widetilde{y}$ in which $g$ acts diagonally, put
    $$x_j=\frac{1}{2\pi s}\int_0^{2\pi s}\widetilde{f}_j(1,\theta)\,d\theta.$$
    By Step~1 and the local form of $\pi_y$, $\widetilde f_j\rightarrow\widetilde y$ uniformly on the $s$-fold cover of $\{r_0\leq|z|\leq1\}$.
    Hence $x_j\rightarrow\widetilde y$.
    Moreover, $g(x_j)=x_j$ by the monodromy relation.
    By holomorphicity, the Cauchy-Schwarz inequality and \eqref{ineq:disc B}, we have
    $$\|\widetilde{f}_j-x_j\|_{L^\infty}+\|\partial_\theta\widetilde{f}_j\|_{L^2}+\|\partial_\nu\widetilde{f}_j\|_{L^2}\leq C\sqrt{B(f_j)}\leq C\sqrt{\mu_j}.$$

    Since $g(x_j)=x_j$ and $h^\omega$ is $g$-invariant, applying the Gram-Schmidt process to a fixed eigenbasis of $dg_{\widetilde{y}}$ in the above order, we obtain a constant frame $(e_1^{(j)},\ldots,e_n^{(j)})$ which is unitary at $x_j$ with respect to $h^\omega$.
    Let $\sum_{k=1}^n\Gamma_k^{(j)}\,dx^k$ be the Chern connection matrix in this frame and put
    $$(\varepsilon_1^{(j)},\ldots,\varepsilon_n^{(j)})=(e_1^{(j)},\ldots,e_n^{(j)})\left(I_n-\sum_{k=1}^n(x^k-x_j^k)\Gamma_k^{(j)}(x_j)\right),$$
    where $x_j=(x_j^1,\ldots,x_j^n)$.
    Then $(\varepsilon_1^{(j)},\ldots,\varepsilon_n^{(j)})$ is a holomorphic frame near $x_j$ which is unitary at $x_j$ and whose Chern connection matrix vanishes at $x_j$.
    By the $g$-invariance of the Chern connection, we have
    $$dg_x(\varepsilon_k^{(j)}(x))=e^{2\pi i b_k}\varepsilon_k^{(j)}(gx),\qquad 1\leq k\leq n.$$
    Since $x_j\rightarrow\widetilde{y}$, these frames converge smoothly on a smaller chart to a frame unitary at $\widetilde{y}$.

    Put
    $(G_j)_{\ell k}=h^\omega(\varepsilon_k^{(j)},\varepsilon_\ell^{(j)})\circ\widetilde f_j,\qquad 1\leq\ell,k\leq n$.
    Since the first derivatives of the metric matrix vanish at $x_j$, by Taylor's formula, we have
    \begin{align*}
        \|G_j-I_n\|_{L^\infty}&\leq C\|\widetilde{f}_j-x_j\|_{L^\infty}^2,       \\
        \|\partial_\theta G_j\|_{L^2}+\|\partial_\nu G_j\|_{L^2}&\leq C\|\widetilde{f}_j-x_j\|_{L^\infty}\big(\|\partial_\theta\widetilde{f}_j\|_{L^2}+\|\partial_\nu\widetilde{f}_j\|_{L^2}\big).
    \end{align*}
    Therefore, we have
    \begin{equation}\label{ineq:disc G}
        \|G_j-I_n\|_{H^1}+\|\partial_\nu G_j\|_{L^2}\leq C\mu_j.
    \end{equation}
    Since $\varpi^{-1}(0)$ is compact, we can take $C$ independent of $\varphi$.

    Let $\xi^{(j)}$ be a holomorphic section of $f_j^*T\mathcal{Z}$ on $\{r_0<|z|<1\}$.
    On the $s$-fold cover, write
    $$\xi^{(j)}=\sum_{k=1}^n U_k^{(j)}\varepsilon_k^{(j)}\circ\widetilde{f}_j \quad\text{and}\quad U^{(j)}=(U_1^{(j)},\ldots,U_n^{(j)})^t.$$
    Since $U_k^{(j)}(r,\theta+2\pi)=e^{2\pi i b_k}U_k^{(j)}(r,\theta)$, the functions $z^{-b_k}U_k^{(j)}$ are single-valued and holomorphic on $\{r_0<|z|<1\}$.
    Thus we obtain a holomorphic vector bundle $E_j$ on $\mathbb{P}^1$ by gluing $f_j^*T\mathcal{Z}$ over $\Delta$ to the trivial bundle over $\mathbb{P}^1\setminus\overline\Delta_{r_0}$ via the isomorphism
    $$\xi^{(j)}\longmapsto\widehat U^{(j)}:=(z^{-b_1}U_1^{(j)},\ldots,z^{-b_n}U_n^{(j)})^{\mathrm{t}}.$$

    Let $e_j^{\det}$ be a holomorphic frame of $f_j^*K_{\mathcal{Z}}^{-1}$ on $\Delta$ and let $w_j$ be its coefficient on $\{r_0<|z|<1\}$ in the standard frame of $\det E_j$ over $\mathbb{P}^1\setminus\overline\Delta_{r_0}$.
    As in Step~2, we have
    $$\deg E_j=-\operatorname{wind}(w_j).$$
    By the above gluing isomorphism, on the $s$-fold cover of the annulus, we have
    $$e_j^{\det}=z^{\operatorname{age}(g)}w_j(\varepsilon_1^{(j)}\wedge\cdots\wedge\varepsilon_n^{(j)})\circ\widetilde{f}_j.$$
    Therefore,
    $$\log|e_j^{\det}|^2=\log\det G_j+\operatorname{age}(g)\log|z|^2+\log|w_j|^2,$$
    where the norm is induced by $h^\omega$.

    Fix $r_0<r<1$.
    Since $\det G_j$ is single-valued and
    $|f_j'|_{h^\omega}\rightarrow0$ uniformly on $\partial\Delta_r$ by Step~1, we have
    $$\int_{\partial\Delta_r}d^c\log\det G_j\longrightarrow0.$$
    Since $e_j^{\det}$ is a holomorphic frame of $f_j^*K_{\mathcal{Z}}^{-1}$, by Stokes' formula, we obtain
    \begin{align*}
        \int_{\Delta_r}f_j^*\left(\frac{i}{2\pi}
        \Theta_{K_{\mathcal{Z}},h_{K_{\mathcal{Z}}}}\right)=\int_{\partial\Delta_r}d^c\log|e_j^{\det}|^2=\operatorname{wind}(w_j)+\operatorname{age}(g)+o(1).
    \end{align*}
    Since $\omega$ has bounded curvature and $\int_{\Delta\setminus\Delta_r}f_j^*\omega\rightarrow0$, by Step~2, we obtain
    $$\deg E_j\longrightarrow -K_{\mathcal{Z}}\cdot\widehat\Gamma+\operatorname{age}(g)=J.$$
    Hence $J\in\mathbb{Z}$ and $\deg E_j=J$ for all sufficiently large $j$.

    We now establish a uniform estimate for holomorphic sections of $E_j$.
    Identify $T_{\widetilde{y}}\widetilde{U}_y$ with $\mathbb{C}^n$ via the unitary basis
    $\left(\lim_{j\rightarrow+\infty}\varepsilon_k^{(j)}(\widetilde{y})\right)_{1\leq k\leq n}$.
    In this basis,
    $dg_{\widetilde{y}}=\operatorname{diag}(e^{2\pi i b_1},\ldots,e^{2\pi i b_n})$.

    Let $\xi^{(j)}$ be the restriction to $\Delta$ of a nonzero holomorphic section of $E_j$ and put
    $$v_j=\widehat U^{(j)}(\infty)=(v_{j,1},\ldots,v_{j,n})^t.$$
    Since $\widehat U^{(j)}$ is holomorphic across $\partial\Delta$ and $\widetilde f_j$ is of class $W^{1,p}$ for $2<p<4$, so is $\xi^{(j)}$.
    Assume that
    $$dg_{\widetilde y}(v_j)=v_j,\quad \xi^{(j)}(0)\in T_{f_j(0)}H \quad\text{and}\quad \partial_{\xi^{(j)}}(A-\beta_j\Psi)=0.$$
    Since $v_{j,k}=0$ whenever $b_k\neq0$, expanding $\widehat U^{(j)}$ at $\infty$, we obtain
    $$U_k^{(j)}(z)=z^{b_k}\widehat{U}_k^{(j)}(z)=v_{j,k}+\sum_{m=1}^{+\infty}c_{km}^{(j)}z^{-m+b_k}.$$
    By multiplying the section by a constant, we may assume that
    $$|v_j|^2+P_j=1,\qquad P_j:=\sum_{k=1}^n\sum_{m=1}^{+\infty}(m-b_k)|c_{km}^{(j)}|^2.$$
    Since $m-b_k\geq1/s$ and $\partial_\nu U^{(j)}=-i\partial_\theta U^{(j)}$ on the covering circle, by Parseval's identity, we have
    \begin{align*}
        \|U^{(j)}-v_j\|_{H^{1/2}}^2+\|\partial_\nu U^{(j)}\|_{H^{-1/2}}^2\leq CP_j,\quad\text{and}\quad
        \frac{1}{4s}\int_0^{2\pi s}\partial_\nu|U^{(j)}|^2\,d\theta=-\pi P_j.
    \end{align*}

    For a smooth closed real $(1,1)$-form $\rho$ on $\mathcal{Z}$, put $S_\rho^{(j)}=h^\rho(\xi^{(j)},\xi^{(j)})$.
    By \eqref{eq:disk order 2} and Stokes' formula on $\Delta_r$, letting $r\rightarrow1$ and using the radial $L^2$ convergence in Lemma~\ref{lemma sec 3:disc min}, we obtain
    $$\mathcal{H}_{\xi^{(j)}}A=\frac14\int_{\partial\Delta}\partial_\nu S_\omega^{(j)}\,ds=\frac{1}{4s}\int_0^{2\pi s}\partial_\nu\big((U^{(j)})^*G_jU^{(j)}\big)\,d\theta.$$
    Since $H^{1/2}\hookrightarrow L^4$ and the multiplication $H^1\times H^{1/2}\rightarrow H^{1/2}$ is continuous
    on the circle, by \eqref{ineq:disc G} and the above estimates, we have
    $$\left|\mathcal{H}_{\xi^{(j)}}A+\pi P_j\right|\leq C(\|G_j-I_n\|_{H^1}+\|\partial_\nu G_j\|_{L^2})\leq C\mu_j.$$
    Since $\|S_\omega^{(j)}\|_{L^2(\partial\Delta)}\leq C\|U^{(j)}\|_{L^4}^2\leq C$,
    by the Poisson formula and the Cauchy-Schwarz inequality, we have
    $$\mathcal{P}(S_\omega^{(j)})(z)\leq C(1-|z|)^{-1/2}.$$
    Since $C'_\varphi\mu_j\rightarrow0$ and $A(f_j)\rightarrow L$, by \eqref{ineq:disc collar} for $1/2\leq r<1$ and the bound $A(f_j)\leq L+1$ for $j$ large enough, we obtain
    $$\int_{\Delta\setminus\Delta_r}f_j^*\omega\leq C(1-r),\qquad 0<r<1,$$
    where $C$ is independent of $\varphi$.
    Hence, by \eqref{eq:disk order 2} and Fubini's theorem, we have
    \begin{align*}
        -\mathcal{H}_{\xi^{(j)}}\Psi\leq C\int_\Delta\frac{f_j^*\omega}{\sqrt{1-|z|}}=C\left(A(f_j)+\frac{1}{2}\int_0^1\frac{\int_{\Delta\setminus\Delta_r}f_j^*\omega}{(1-r)^{3/2}}\,dr\right)\leq C'.
    \end{align*}
    Since $|S_\alpha^{(j)}|\leq C_\alpha S_\omega^{(j)}$ and $\|S_\omega^{(j)}\|_{L^2(\partial\Delta)}\leq C$, by \eqref{eq:disc test} with $c=0$ and the above estimates, we have
    $$\pi P_j+\frac{\mu_j}{2}\int_{\partial\Delta}S_{dd^c\varphi}^{(j)}\,ds\leq C(\mu_j+\beta_j).$$
    Thus, by \eqref{ineq:disc B}, there is a constant $C>0$ independent of $\varphi$ and the normalized section such that
    $$\frac{P_j}{\mu_j}+\frac{1}{2\pi}\int_{\partial\Delta}S_{dd^c\varphi}^{(j)}\,ds\leq C.$$

    Fix $D>C$ and suppose that $J+a>2$.
    By the definition of $a$, there exists an $a$-dimensional subspace $V\subset\ker(dg_{\widetilde{y}}-I_n)\subset\mathbb{C}^n$
    such that
    $$h^{dd^c\varphi}_{\widetilde y}(v,v)>D|v|^2\quad\text{for every }v\in V\setminus\{0\}.$$

    By the Riemann-Roch theorem, we have
    $$h^0(\mathbb{P}^1,E_j)\geq n+\deg E_j=n+J.$$
    Since $\dim V=a$ and $H$ is a hypersurface, the conditions
    $$\widehat U^{(j)}(\infty)\in V \quad\text{and}\quad \xi^{(j)}(0)\in T_{f_j(0)}H$$
    define a linear subspace of $H^0(\mathbb{P}^1,E_j)$ of dimension at least
    $$(n+J)-(n-a)-1=J+a-1\geq2.$$
    By applying Lemma~\ref{lemma sec 3:disc frame} to the restrictions of two linearly independent sections in this subspace, we obtain a holomorphic family $f_{j,\tau}$ with $\tau\in\Delta_\varepsilon^2$ and $f_{j,0}=f_j$.
    Since
    $$\left.\partial_\tau\big((A-\beta_j\Psi)(f_{j,\tau})\big)\right|_{\tau=0}\in(\mathbb{C}^2)^*$$
    has a nontrivial kernel, we may choose a nonzero linear combination of these two sections whose restriction $\xi^{(j)}$ satisfies $\partial_{\xi^{(j)}}(A-\beta_j\Psi)=0$.
    We normalize this section as above.

    For fixed $\varphi$, we have
    $$\left|\int_{\partial\Delta}S_{dd^c\varphi}^{(j)}\,ds\right|\leq C_\varphi\int_{\partial\Delta}S_\omega^{(j)}\,ds\leq C'_\varphi.$$
    Hence $P_j\leq C''_\varphi\mu_j\rightarrow0$.
    By the normalization and Parseval's identity, we obtain
    $$|v_j|^2\rightarrow1 \quad\text{and}\quad \|U^{(j)}-v_j\|_{L^2}\rightarrow0.$$
    By the uniform convergence of the lifted boundaries and the local frames, we obtain
    $$C\geq\frac{1}{2\pi}\int_{\partial\Delta}S_{dd^c\varphi}^{(j)}\,ds=h^{dd^c\varphi}_{\widetilde y}(v_j,v_j)+o(1)\geq D|v_j|^2+o(1).$$
    Letting $j\rightarrow+\infty$, we obtain $C\geq D$, which is a contradiction.
    Thus \eqref{eq:index} holds.
\end{proof}

\subsection{Rational curves on the central fiber}

In this subsection, we consider the case $\mathcal{S}=\Delta$ and $o=0$ in Theorem~\ref{MainThm}.
Let $p:\mathcal{X}\rightarrow\Delta$ be the proper holomorphic submersion and $\omega$ a K\"ahler form on $\mathcal{X}$.
Write $X_0=p^{-1}(0)$ and $\omega_0=\omega|_{X_0}$.

\begin{lemma}\label{lemma:disc limit}
    Let $f_j:\Delta\rightarrow\mathcal{X}$ be holomorphic discs extending continuously to $\overline\Delta$ such that $f_j(0)\in X_0$ and $\varlimsup_{j\rightarrow+\infty}A(f_j)\leq M<+\infty$ for some constant $M>0$.
    Assume that there exists a point $y\in\mathcal{X}$ such that for every $0<r<1$,
    $$f_j\longrightarrow y\quad\text{uniformly on } \{z\in\overline\Delta~|~r\leq|z|\leq1\}.$$
    Then $y\in X_0$ and, up to a subsequence, there exists an effective $1$-cycle $T=\sum_{i=1}^N m_i C_i$ on $X_0$ such that
    $$\int_T\omega_0=\sum_{i=1}^N m_i\int_{C_i}\omega_0\leq M,$$
    where $C_i$ are distinct irreducible rational curves and $m_i$ are positive integers, and the following properties hold.
    \begin{itemize}
        \item[(1)] Let $\Gamma_j:=\{(z,f_j(z))\in\Delta\times\mathcal{X}~|~z\in\Delta\}$.
        Then
        $$[\Gamma_j]\rightharpoonup[\Delta\times\{y\}]+[\{0\}\times T]$$
        as currents on $\Delta\times\mathcal{X}$.
        \item[(2)] The compact sets $f_j(\overline\Delta)$ converge to $\{y\}\cup\supp T$ in the Hausdorff topology.
    \end{itemize}
    If $T\neq0$, then $\supp T$ is connected and $y\in\supp T$.
\end{lemma}
\begin{proof}
    We follow the proof of \cite[Lemma~8.1]{LSWZ26}.
    By the maximum principle, we have
    $$\sup_{\overline{\Delta}}|p\circ f_j-p(y)|=\sup_{\partial\Delta}|p\circ f_j-p(y)|\longrightarrow0.$$
    Since $p(f_j(0))=0$, we have $y\in X_0$ and $f_j(\overline{\Delta})\subset p^{-1}(\overline{\Delta}_{1/2})$ for $j$ large enough.

    Since $p$ is proper, $p^{-1}(\overline\Delta_{1/2})$ is compact.
    Moreover, with respect to the product metric, we have
    $$\operatorname{Area}(\Gamma_j)=\int_\Delta(d\lambda_z+f_j^*\omega)=\pi+A(f_j).$$
    Thus $\varlimsup_{j\rightarrow+\infty}\operatorname{Area}(\Gamma_j)\leq\pi+M<+\infty$.
    By Bishop's compactness theorem, after passing to a subsequence, there exists an effective analytic $1$-cycle $\Gamma$ on $\Delta\times\mathcal{X}$ such that
    $$[\Gamma_j]\rightharpoonup[\Gamma]$$
    as currents and $\Gamma_j$ converge to $\supp\Gamma$ locally in the Hausdorff topology.
    Since $f_j\rightarrow y$ locally uniformly on $\Delta\setminus\{0\}$, by Cauchy's estimates, the convergence is locally smooth.
    Hence
    $$\Gamma|_{(\Delta\setminus\{0\})\times\mathcal{X}}=(\Delta\setminus\{0\})\times\{y\}$$
    as analytic cycles.
    Moreover, since $p\circ f_j\rightarrow0$ uniformly on $\overline{\Delta}$, we have $\supp\Gamma\subset\Delta\times X_0$.
    Therefore, there is an effective $1$-cycle $T$ on $X_0$ such that
    $$\Gamma=\Delta\times\{y\}+\{0\}\times T.$$
    This proves (1).

    By the local Hausdorff convergence of the supports, each point in $\{y\}\cup\supp T$ is a limit of points $f_j(z_j)$ with $z_j\rightarrow0$.
    Conversely, suppose that $f_j(z_j)\rightarrow x$ for some $z_j\in\overline{\Delta}$.
    After passing to a subsequence, we may assume that $z_j\rightarrow z\in\overline\Delta$.
    If $z=0$, then $x\in\{y\}\cup\supp T$ by the local Hausdorff convergence.
    If $z\neq0$, then $x=y$ by the uniform convergence of $f_j$.
    Since $p^{-1}(\overline\Delta_{1/2})$ is compact, this proves (2).
    In particular, $\{y\}\cup\supp T$ is connected.

    It remains to show that $\int_T\omega_0\leq M$ and that every irreducible component of $T$ is rational.
    Take $\vartheta\in C^\infty_c(\Delta)$ such that $0\leq\vartheta\leq1$ and $\vartheta\equiv1$ near $0$.
    For every smooth compactly supported real $2$-form $\eta$ on $\mathcal{X}$, by applying (1) to $\vartheta(z)\operatorname{pr}_2^*\eta$, we obtain
    $$\lim_{j\rightarrow+\infty}\int_\Delta\vartheta f_j^*\eta=\int_T\eta.$$
    Letting $\eta=\omega$ on a neighborhood of $p^{-1}(\overline{\Delta}_{1/2})$, we obtain
    $$\int_T\omega_0=\lim_{j\rightarrow+\infty}\int_\Delta\vartheta f_j^*\omega\leq\varlimsup_{j\rightarrow+\infty}A(f_j)\leq M.$$

    If $T=0$, the proof is complete.
    Otherwise, $\supp T$ is connected and $y\in\supp T$.
    Write $T=\sum_{i=1}^N m_iC_i$, where $C_i$ are distinct irreducible curves and $m_i$ are positive integers.

    Suppose that the normalization of some $C_i$ has positive genus.
    As in \cite[proof of Lemma~8.1, (8.1)]{LSWZ26}, we can choose smooth compactly supported real $1$-forms $\eta_1,\eta_2$ on $\mathcal{X}$, closed on a neighborhood of $\supp T$ and vanishing on a neighborhood of $\{y\}\cup\bigcup_{k\neq i}C_k$, such that
    $$\int_{C_i}\eta_1\wedge\eta_2=1.$$

    By (2), $f_j^*\eta_1$ and $f_j^*\eta_2$ are closed on $\Delta$ for $j$ large enough.
    Since $\Delta$ is simply connected, we may write $f_j^*\eta_1=du_j$ for some $u_j\in C^\infty(\Delta,\mathbb{R})$.
    Moreover, since $\eta_2$ vanishes near $y$, the uniform convergence of $f_j$ implies that
    $$\supp(f_j^*\eta_2)\subset\{\vartheta=1\}\Subset\Delta$$
    for all sufficiently large $j$.
    Hence, by Stokes' formula,
    \begin{align*}
        \int_\Delta\vartheta f_j^*(\eta_1\wedge\eta_2)=\int_\Delta f_j^*(\eta_1\wedge\eta_2)=\int_\Delta d(u_jf_j^*\eta_2)=0.
    \end{align*}
    Letting $j\rightarrow+\infty$, we obtain
    $$0=\int_T\eta_1\wedge\eta_2=m_i\int_{C_i}\eta_1\wedge\eta_2=m_i>0,$$
    a contradiction.
    Thus each $C_i$ is rational.
\end{proof}

\bigskip

\bigskip

\section{Extension with a small loss of positivity} \label{Section:Extension with a small loss of positivity}

We use the notation in Section~\ref{sec:metric reduction}.
The main goal of this section is to prove the following Proposition~\ref{prop:loss}.

\begin{proposition}\label{prop:loss}
    Let $0<b_0<b_1<1$, $0<\delta\leq1$. Let $\alpha^-:=\theta+\frac{\delta}{2}\omega$ and $\alpha^-_0:=\alpha^-|_{X_0}$.
    There exist
    $$w_\delta\in\PSH(X(b_1),\alpha^-),\qquad \zeta_\delta\in\PSH(X_0,\alpha^-_0),\qquad C_\delta>0$$
    such that
    \begin{align*}
        \sup_{X(b_0)}w_\delta<+\infty,\qquad w_\delta|_{X_0}\geq\zeta_\delta-C_\delta,\qquad \zeta_\delta\leq\chi,\qquad \int_{X_0}|\zeta_\delta-\chi|\omega_0^n\leq\delta.
    \end{align*}
    Moreover, there exist a modification $\mu:S\rightarrow X_0$ and an effective $\mathbb{R}$-divisor $D_\delta$ on $S$ such that
    $$\zeta_\delta\circ\mu=u_{D_\delta}+\widetilde{\zeta}_{\delta,\sm}, \qquad \widetilde{\zeta}_{\delta,\sm}\in C^\infty(S).$$
    In particular,
    $$\zeta_\delta\in C^\infty\big(X_0\setminus\mu(\supp D_\delta\cup\operatorname{Exc}(\mu))\big).$$
\end{proposition}

\subsection{A projective family near a fiber of the MRC fibration}

\begin{lemma} \label{lemma:loss chart}
    There exist an open subset $\mathcal{V}\subset\mathcal{X}$ and a proper projective submersion with connected fibers
    $$\pi_\loc:\mathcal{V}\rightarrow B\times\Delta_\nu$$
    such that $\operatorname{pr}_2\circ\pi_\loc=p|_{\mathcal V}$, where $B$ is a polydisc and $0<\nu<1$.
    For every smaller product $B'\times\Delta_{\nu'}\Subset B\times\Delta_\nu$, put
    $$\mathcal{V}':=\pi_\loc^{-1}(B'\times\Delta_{\nu'}).$$
    Then for every $M>0$, there exists a nonempty open subset  $U_M\Subset\mathcal{V}'\cap X_0$ such that for every connected reduced compact curve $C\subset X_0$ with rational irreducible components satisfying
    $$C\cap U_M\neq\emptyset\quad\text{and}\quad \int_C\omega_0\leq M,$$
    we have $C\subset\mathcal{V}'$.
\end{lemma}
\begin{proof}
    Let $q_{\mathrm{MRC}}:X_0\dashrightarrow Z$ be the maximal rationally connected (MRC) fibration of $X_0$ (see \cite{Cam92,KMM92}) and let $F$ be a very general fiber.
    Since $F$ is a smooth rationally connected projective manifold, we have
    $$H^j(F,\mathcal O_F)=0\quad\text{for every }j>0.$$
    Since $q_{\mathrm{MRC}}$ is a holomorphic submersion near $F$, the normal bundle sequence
    $$0\longrightarrow\mathcal{O}_F^{\dim Z}\longrightarrow N_{F/\mathcal{X}}\longrightarrow\mathcal{O}_F\longrightarrow0$$
    splits by $H^1(F,\mathcal{O}_F)=0$.
    Hence
    $$N_{F/\mathcal{X}}\simeq\mathcal{O}_F^{1+\dim Z} \quad\text{and}\quad H^1(F,N_{F/\mathcal{X}})=0.$$

    By Kodaira's deformation theorem \cite{Kod62}, the local deformations of $F$ in $\mathcal{X}$ give rise to a proper holomorphic submersion with connected fibers
    $$\pi_\loc:\mathcal{V}\rightarrow U,\qquad \pi_\loc^{-1}(0)=F,$$
    where $\mathcal{V}$ is a neighborhood of $F$ in $\mathcal{X}$ and $U$ is a neighborhood of $0$ in $\mathbb{C}^{1+\dim Z}$.
    Since $p$ is constant on each compact connected fiber of $\pi_\loc$, there exists a holomorphic map $\widetilde{p}:U\rightarrow\Delta$ such that $p|_{\mathcal{V}}=\widetilde{p}\circ\pi_\loc$.
    Since $p$ is a submersion, so is $\widetilde{p}$.
    After shrinking $U$ and choosing suitable local coordinates, we may assume that
    $$U=B\times\Delta_\nu\quad\text{and}\quad \widetilde{p}(b,t)=t.$$

    After shrinking $U$, by Ehresmann's theorem, Grauert's theorem \cite{Gra60} and Cartan's theorem~B, we have
    $$H^2(\mathcal{V},\mathbb{Z})\simeq H^2(F,\mathbb{Z}), \qquad H^j(\mathcal{V},\mathcal{O}_{\mathcal{V}})=0 \quad(j=1,2).$$
    Hence the exponential sequence yields
    $\operatorname{Pic}(\mathcal{V})\simeq\operatorname{Pic}(F)$.
    Then we can obtain a $\pi_\loc$-very ample line bundle $H_1$ after shrinking $U$.

    After shrinking $U$ further, we may assume that $q_{\mathrm{MRC}}$ is holomorphic on $\mathcal{V}\cap X_0$ with image contained in a coordinate neighborhood in $Z$.
    Fix $M>0$ and let $x\in\mathcal{V}'\cap X_0$ be a very general point.
    Since $\pi_\loc^{-1}(\pi_\loc(x))$ is compact and connected, $q_{\mathrm{MRC}}$ is constant on this fiber.
    Since
    $$\dim\pi_\loc^{-1}(\pi_\loc(x))=\dim F=\dim X_0-\dim Z,$$
    we have
    $$F_x:=\pi_\loc^{-1}(\pi_\loc(x))=q_{\mathrm{MRC}}^{-1}(q_{\mathrm{MRC}}(x))\subset\mathcal{V}'.$$
    In particular, every rational curve in $X_0$ meeting $F_x$ is contained in $F_x$.

    Suppose that the assertion does not hold.
    Then there exist connected reduced compact curves $C_j\subset X_0$ with rational irreducible components and points $x_j\in C_j\cap\mathcal{V}'$ such that
    $$x_j\rightarrow x,\qquad
    \int_{C_j}\omega_0\leq M\quad\text{and}\quad
    C_j\not\subset\mathcal{V}'.$$
    By connectedness, there exist irreducible components $C_{j,1},\ldots,C_{j,k(j)}$ of $C_j$ such that
    \begin{gather*}
        x_j\in C_{j,1},\quad C_{j,i}\cap C_{j,i+1}\neq\emptyset\quad(1\leq i<k(j)),\quad C_{j,i}\subset\mathcal{V}'\quad(1\leq i<k(j)),\quad C_{j,k(j)}\not\subset\mathcal{V}'.
    \end{gather*}
    Since $\pi_\loc$ is constant on $C_{j,i}$ for $i<k(j)$, we have
    $$C_{j,k(j)}\cap\pi_\loc^{-1}(\pi_\loc(x_j))\neq\emptyset.$$
    We may assume that the normalization $\nu_j:\mathbb{P}^1\rightarrow C_{j,k(j)}$ satisfies
    \begin{gather*}
        \nu_j(0)\notin\mathcal{V}',\quad \nu_j(\infty)\in\pi_\loc^{-1}(\pi_\loc(x_j)),\quad \sup_{1/j\leq|z|\leq1}d_{\omega_0}(\nu_j(z),\nu_j(\infty))<1/j.
    \end{gather*}
    The last inequality follows by replacing $z$ by $R_jz$ for $R_j$ large enough.
    Since $\pi_\loc$ is proper, after passing to a subsequence, we have $\nu_j(\infty)\rightarrow y\in F_x$.
    Hence for every $0<r<1$, we have
    $$\nu_j\longrightarrow y\quad\text{uniformly on }\{z\in\overline{\Delta}~|~r\leq|z|\leq1\}.$$

    Since $A(\nu_j|_\Delta)\leq\int_{C_{j,k(j)}}\omega_0\leq M$, Lemma~\ref{lemma:disc limit} gives, after passing to a subsequence, the Hausdorff convergence of $\nu_j(\overline{\Delta})$ to $\{y\}\cup\supp T$ for some effective $1$-cycle $T$ on $X_0$ with rational irreducible components.
    Since $\{y\}\cup\supp T$ is connected and $y\in F_x$, we obtain
    $$\{y\}\cup\supp T\subset F_x\subset\mathcal{V}'.$$
    Thus $\nu_j(\overline{\Delta})\subset\mathcal{V}'$ for $j$ large enough, contradicting $\nu_j(0)\notin\mathcal{V}'$.
\end{proof}

\subsection{A local extension on a modification}

Let $b_0,b_1,\delta$ be constants as in Proposition~\ref{prop:loss}.
By shrinking $U=B\times\Delta_\nu$ in Lemma~\ref{lemma:loss chart},
we may assume that $\mathcal{V}\Subset X(b_1)$.
For $\varepsilon>0$, by Lemma~\ref{lemma:Demailly's regularization}, we obtain $b_1<b_2<1$, $k_j\in\mathbb Z_{>0}$ and
$$\psi_{j,*}\in\PSH(X(b_2),\lambda_j+\varepsilon\omega),\qquad \psi_j\leq\psi_{j,*}+O(1),\quad 0\leq j<m.$$
Let $\pi:\widetilde{X}\rightarrow X(b_2)$ be a simultaneous log resolution of $X_0$ and the ideals $\mathcal{I}(k_j\psi_j)$ given by blow-ups with smooth centers.
Let $S$ be the strict transform of $X_0$.
Write
$$\pi^*X_0=S+G_{\mathrm{exc}},\qquad K_{\widetilde{X}/\mathcal{X}}=E+G_{\mathrm{exc}}.$$
For $0\leq j<m$, write $\mathcal{I}(k_j\psi_j)\mathcal{O}_{\widetilde{X}}=\mathcal{O}_{\widetilde{X}}(-k_jD^{(j)})$, where $D^{(j)}$ is an effective $\mathbb{Q}$-divisor on $\widetilde{X}$.
Let $D_1,\ldots,D_l$ be the distinct prime components of $\sum_{j=0}^{m-1}D^{(j)}$ and write
$D^{(j)}=\sum_{i=1}^lx_{ji}D_i$, $x_{ji}\in\mathbb{Q}_{\geq0}$.
Since $\psi_j|_{X_0}\not\equiv-\infty$ for every $0\leq j<m$, we have $D_i\neq S$ for every $1\leq i\leq l$.

By Lemma~\ref{lemma:Demailly's regularization}, there is $r_{j,\sm}\in C^\infty(\widetilde{X})$ such that
\begin{equation}\label{eq:loss res}
    \psi_{j,*}\circ\pi=u_{D^{(j)}}+r_{j,\sm},\quad
    \beta_{j,*}:=\pi^*(\lambda_j+\varepsilon\omega)-\frac{i}{2\pi}\Theta_{D^{(j)},h_{D^{(j)}}^\sm}+dd^cr_{j,\sm}\geq0.
\end{equation}
For an effective $\mathbb{R}$-divisor $P$ supported on $\bigcup_{i=1}^lD_i$, define
\begin{equation}\label{eq:loss prime}
    \theta'=\pi^*\theta+\frac{i}{2\pi}\Theta_{E-P/m,h_{E-P/m}^\sm} \quad\text{and}\quad \chi'=\chi\circ(\pi|_S)+u_{E-P/m}|_S,
\end{equation}
where $\chi'$ is initially defined on $S\setminus\supp(P|_S)$.

\begin{lemma}\label{lemma:loss local}
    There exists $0<\tau<\tau_0$, independent of $\varepsilon$, $k_j$, $\psi_{j,*}$ $(0\leq j<m)$ and $\pi$, such that
    $$P_\tau:=\sum_{j=0}^{m-1}\lfloor(1+\tau)D^{(j)}\rfloor \quad\text{satisfies}\quad P_\tau|_S\leq(\pi|_S)^*\divisor(s)+mE|_S.$$
    In particular, for every $\mathbb{R}$-divisor $0\leq P\leq P_\tau$, the function $\chi'$ extends to a function in $\PSH(S,\theta'|_S)$.
    Moreover, after shrinking $U$, there exists $C>0$ such that for every $x\in S\cap\pi^{-1}(\mathcal{V})$ and every holomorphic disc $f\in\mathcal{A}(\pi^{-1}(\mathcal{V}),x)$,
    \begin{equation}\label{ineq:loss local Q}
        \chi'(x)\leq Q_{\theta'+\frac{\delta}{4}\pi^*\omega}(f)+C.
    \end{equation}
\end{lemma}
\begin{proof}
    Note that $K_{\widetilde{X}}+S-\pi^*(K_{\mathcal{X}}+X_0)=K_{\widetilde{X}/\mathcal{X}}-G_{\mathrm{exc}}=E\geq0$.
    Thus $E$ is the zero divisor of the natural morphism $\pi^*(K_{\mathcal{X}}+X_0)\rightarrow K_{\widetilde{X}}+S$.
    By the Poincar\'e residue morphism $\operatorname{Res}$, for every local section $\sigma$ of $K_{\mathcal{X}}+X_0$, we have $\operatorname{Res}_S(\pi^*\sigma)=(\pi|_S)^*(\operatorname{Res}_{X_0}\sigma)$.
    Hence via the adjunction, the restriction of the above natural morphism to $S$ coincides with the natural pullback $(\pi|_S)^*K_{X_0}\rightarrow K_S$.
    Therefore, we obtain $E|_S=K_{S/X_0}.$
    Hence there exists a smooth positive volume form $dV_S$ on $S$ such that
    $$(\pi|_S)^*\omega_0^n=\|s_E|_S\|_{h_E^\sm}^2\,dV_S.$$
    In local frames, let $f_0$ be the coefficient of $s$ and put $f_j=1$ for $1\leq j<m$.
    For $0<\tau<\tau_0$, by \eqref{eq:integrability 2}, \eqref{eq:loss res}, and $\psi_j\leq\psi_{j,*}+O(1)$, we have
    \begin{align*}
        |(\pi|_S)^*f_j|^2\|s_E|_S\|_{h_E^\sm}^2e^{-(1+\tau)u_{D^{(j)}}|_S}\leq C\|s_E|_S\|_{h_E^\sm}^2(\pi|_S)^*F_{j,\tau}\in L^1_\loc(S).
    \end{align*}
    Since $S+\sum_iD_i$ has simple normal crossings, we have
    \begin{align*}
        \lfloor(1+\tau)D^{(j)}\rfloor|_S\leq E|_S+\divisor((\pi|_S)^*f_j), \quad\text{and}\quad P_\tau|_S&\leq mE|_S+(\pi|_S)^*\divisor(s).
    \end{align*}
    Since $(\pi|_S)^*\divisor(s)+mE|_S-P|_S\geq0$, by \eqref{eq:loss prime}, $\chi'$ extends to a quasi-psh function on $S$ satisfying
    $$\theta'|_S+dd^c\chi'=\frac1m\big[(\pi|_S)^*\divisor(s)+mE|_S-P|_S\big]\geq0.$$

    \medskip
    \textbf{Step 1. The sections to be extended.}

    For $k\in\mathbb{Z}_{\geq0}$ and $0\leq i<m$, put $\mathcal{L}_{km+i}:=kL+\sum_{j=1}^iL_j$.
    Then $\mathcal{L}_0=0$ and $\mathcal{L}_{km+i}-\mathcal{L}_{km+i-1}=L_i$ for $km+i\geq1$.
    Let $H_1$ be the $\pi_\loc$-very ample line bundle in the proof of Lemma~\ref{lemma:loss chart}.
    After shrinking $U$, we may choose a smooth Hermitian metric $h_{H_1}^\sm$ on $H_1$ such that $b\omega\leq\frac{i}{2\pi}\Theta_{H_1,h_{H_1}^\sm}\leq b'\omega$ for some constants $b,b'>0$.
    By the relative Serre theorem and Cartan's theorem~A, after shrinking $U$, there exists $\ell_0\in\mathbb{Z}_{>0}$ such that the line bundles
    $$\ell_0H_1-K_{\mathcal{X}},\qquad \ell_0H_1-L_j,\qquad \ell_0H_1+iK_{\mathcal{X}}+\mathcal{L}_i, \qquad 0\leq i,j<m,$$
    are generated by finitely many global sections on $\mathcal{V}$.

    Fix $0<c<\delta/(8b')$.
    For $d\in m\mathbb{Z}_{>0}$ large enough, set
    $$A_d:=(\ell_0+\lfloor cd\rfloor)H_1,\qquad \mathcal{M}_{km+i}:=A_d+(km+i)K_{\mathcal{X}}+\mathcal{L}_{km+i},\qquad 0\leq km+i\leq d.$$
    Let $h_{A_d}^\sm$ be the smooth metric induced by $h_{H_1}^\sm$ on $A_d$.
    Then $\frac{i}{2\pi d}\Theta_{A_d,h_{A_d}^\sm}\leq\frac{\delta}{4}\omega$.
    Let $Z_0,\ldots,Z_N\in H^0(\mathcal V,H_1)$ be the sections defining the relative projective embedding $\mathcal{V}\hookrightarrow U\times\mathbb{P}^N$.
    For $0\leq i<m$, let $\sigma_{i,1},\ldots,\sigma_{i,q_i}$ be generators of $\ell_0H_1+iK_{\mathcal{X}}+\mathcal{L}_i$.
    Denote by $\{c_{i,\ell}\}_\ell$ the sections
    $$\left.(\sigma_{i,j}Z_0^{\alpha_0}\cdots Z_N^{\alpha_N}) \right|_{\mathcal{V}\cap X_0}, \qquad \alpha_0,\ldots,\alpha_N\in\mathbb{Z}_{\geq0}, \quad\sum_{j'=0}^N\alpha_{j'}=\lfloor cd\rfloor,$$
    as $\sigma_{i,j}$ ranges over the chosen generators.
    Then $\{c_{i,\ell}\}_\ell$ generates $\mathcal{M}_i|_{\mathcal{V}\cap X_0}$.

    Put $V:=\pi^{-1}(\mathcal{V})$.
    Then we have $K_V=\pi^*K_{\mathcal X}+E+G_{\mathrm{exc}}$.
    We denote the restrictions of divisors and line bundles to $V$ by the same symbols.
    Following P\u{a}un \cite{Pau07}, for $1\leq km+i\leq d$, by induction, we now construct holomorphic sections
    \begin{equation}\label{eq:loss tower}
        \begin{aligned}
            T_{km+i,\ell}
            &\in H^0\big(V,(km+i)K_V
            +\pi^*(A_d+\mathcal L_{km+i})\big),\\
            T_{km+i,\ell}|_S
            &=(\pi|_S)^*(s^kc_{i,\ell})
            (s_{E+G_{\mathrm{exc}}}|_S)^{km+i}.
        \end{aligned}
    \end{equation}

    \medskip
    \textbf{Step 2. Construction of an auxiliary weight.}

    Let $F'$ be a fiber of $\pi_\loc$ and put
    $$r_d:=\ell_0+\lfloor cd\rfloor+2\ell_0d,\qquad
    N_d:=\binom{\lfloor cd\rfloor+\dim F'}{\dim F'}.$$
    By Step~1, $r_dH_1-\mathcal{M}_{km+i}$ is globally generated for $0\leq km+i\leq d$.
    Let $F$ be a fiber over $B\times\{0\}$ with $s|_F\not\equiv0$.
    By Bertini's theorem, we may choose
    $$s_{H_1}\in\operatorname{Span}_{\mathbb{C}}\{Z_0,\ldots,Z_N\}, \qquad Y_{H_1}:=\divisor(s_{H_1}),$$
    such that $Y_{H_1}$ intersects $F$ transversely and $\pi^*Y_{H_1}$ contains no irreducible component of $(G_{\mathrm{exc}}+\sum_{i=1}^lD_i)|_V$.
    After shrinking $U$, we may assume that $Y_{H_1}$ is smooth over $U$ and is empty if $\dim F'=0$.

    If $\dim F'>0$, by the relative Serre vanishing theorem, for $d$ large enough, there is $C$ independent of $F'$ and $s_{H_1}$ such that
    \begin{align*}
        h^0(Y_{H_1}\cap F',\mathcal{M}_{km+i}|_{Y_{H_1}\cap F'}) \leq h^0(Y_{H_1}\cap F',r_dH_1|_{Y_{H_1}\cap F'})\leq Cd^{\dim F'-1}<N_d.
    \end{align*}
    Fix such a $d$ and put
    $$N_*:=\max\{1,r_d(H_1^{\dim F'}\cdot F')\}.$$
    Note that $d$ and $N_*$ can be chosen independently of $\varepsilon$, $k_j$, $\psi_{j,*}$ $(0\leq j<m)$ and $\pi$.

    For a general point $x\in F$, we may assume that
    $$s(x)\neq0,\qquad Z_0(x)\neq0,\qquad \sigma_{i,1}(x)\neq0,\quad 0\leq i<m,$$
    and $(Z_1/Z_0,\ldots,Z_{\dim F}/Z_0)|_F$ form local coordinates at $x$ if $\dim F>0$.
    Considering the monomials of degree $\lfloor cd\rfloor$ in $Z_0,\ldots,Z_{\dim F}$, by Step~1, after shrinking $U$, we may assume that
    $$s^kc_{i,1}|_{F'},\ldots,s^kc_{i,N_d}|_{F'}$$
    are linearly independent for every fiber $F'$ over $B\times\{0\}$.

    Suppose that \eqref{eq:loss tower} holds for some $1\leq km+i<d$.
    By Hartogs' extension theorem, there exist
    $\widehat{T}_\ell\in H^0(\mathcal{V},\mathcal{M}_{km+i})$
    such that
    $$T_{km+i,\ell}=\pi^*\widehat{T}_\ell\, s_{E+G_{\mathrm{exc}}}^{km+i}, \quad\text{and}\quad \widehat{T}_\ell|_{\mathcal{V}\cap X_0}=s^kc_{i,\ell}.$$
    By generic base change and the above dimension estimate, the rank of the kernel of the following morphism is positive
    \begin{align*}
        \mathcal{O}_U^{N_d}\longrightarrow(\pi_\loc|_{Y_{H_1}})_*(\mathcal{M}_{km+i}|_{Y_{H_1}}),\qquad (g_\ell)\longmapsto\sum_{\ell=1}^{N_d} (g_\ell\circ\pi_\loc)\widehat{T}_\ell|_{Y_{H_1}}.
    \end{align*}
    By Cartan's theorem~A, take a nonzero section $(g_\ell)$ of this kernel.
    Since $Y_{H_1}$ is smooth over $U$, we may assume that $(g_\ell)|_{B\times\{0\}}\not\equiv0$.

    After shrinking $U$ about a point of $B\times\{0\}$ at which $(g_1,\ldots,g_{N_d})\neq0$, we may assume that $\sum_{\ell=1}^{N_d}|g_\ell|^2>0$ on $U$.
    Consider
    $$c':=\sum_{\ell=1}^{N_d}(\pi_\loc^*g_\ell)|_{\mathcal{V}\cap X_0}\,c_{i,\ell}\in H^0(\mathcal{V}\cap X_0,\mathcal{M}_i|_{\mathcal{V}\cap X_0}).$$
    By linear independence, $c'|_{F'}\not\equiv0$ for every fiber $F'$ over $B\times\{0\}$.

    Since $\sum_{\ell=1}^{N_d}(\pi_\loc^*g_\ell)\widehat{T}_\ell=0$ on $Y_{H_1}$, the section
    \begin{align*}
        \Sigma:=\frac{\sum_{\ell=1}^{N_d}((\pi_\loc\circ\pi)^*g_\ell)T_{km+i,\ell}}{\pi^*s_{H_1}}=\pi^*\left(\frac{\sum_{\ell=1}^{N_d}(\pi_\loc^*g_\ell)\widehat{T}_\ell}{s_{H_1}}\right)s_{E+G_{\mathrm{exc}}}^{km+i}
    \end{align*}
    is holomorphic.
    Let $\varphi_{H_1}$ be a local weight of $h_{H_1}^\sm$ and put $\psi':=\log|\Sigma|^2+\pi^*\varphi_{H_1}$.
    Then
    $$dd^c\psi'\geq\frac{i}{2\pi}\pi^*\Theta_{H_1,h_{H_1}^\sm}\geq b\pi^*\omega.$$
    For $x\in F'$ over $B\times\{0\}$ with $\dim F'>0$, by intersecting $F'$ with $\dim F'-1$ general hyperplanes through $x$, we obtain
    $$\operatorname{ord}_x c'\leq\operatorname{ord}_x(c'|_{F'})\leq\mathcal{M}_i\cdot H_1^{\dim F'-1}\cdot F'\leq N_*.$$
    If $\dim F'=0$, we have $\operatorname{ord}_x c'=0$.
    Hence, by Skoda's integrability theorem,
    $$|c'|^{-2\gamma}\in L^1_\loc(\mathcal V\cap X_0)\quad\text{for every }0<\gamma<1/N_*.$$

    \medskip
    \textbf{Step 3. Integrability and vanishing orders.}

    By the uniform choice of $b$ and $N_*$, we may fix $0<\gamma<1$ and $0<\tau<\tau_0$ such that
    $$\frac{\gamma p_1}{p_1-1}<\frac{1}{N_*} \quad\text{and}\quad \tau\lambda_j\leq\gamma b\omega,\qquad 0\leq j<m,$$
    on $\mathcal{V}$.

    For $2\leq km+i\leq d$, suppose that
    $T_{km+i-1,\ell}$ have been constructed.
    Let $\Sigma$, $\psi'$ and $c'$ be obtained by applying
    Step~2 to $T_{km+i-1,\ell}$.
    Now consider the line bundle
    $$(km+i-1)K_V+\pi^*(A_d+\mathcal L_{km+i}),$$
    and the singular Hermitian metric with local weight
    \begin{equation}\label{eq:loss weight}
        \Phi_{km+i}:=(1-\gamma)\log\sum_\ell|T_{km+i-1,\ell}|^2+\gamma\psi' +(1+\tau)\pi^*\varphi_i-\tau\pi^*\varphi_{i,\sm}.
    \end{equation}
    For $km+i=1$, replace the first two terms by the smooth weight of $\pi^*h_{A_d}^\sm$.
    Then we have
    $$dd^c\Phi_{km+i}\geq\pi^*(\gamma b\omega-\tau\lambda_i)\geq0.$$

    In local frames on $S$, set $\sigma_0=1$ and $\sigma_{km+i}:=((\pi|_S)^*f_0)^k(s_{E+G_{\mathrm{exc}}}|_S)^{km+i}$.
    Since $f_i=1$ for $1\leq i<m$, we have
    $$\frac{\sigma_{km+i}}{s_{G_{\mathrm{exc}}}|_S}=(\pi|_S)^*f_i\,(s_E|_S)\sigma_{km+i-1},\qquad 1\leq km+i\leq d.$$
    For $km+i\geq2$, by \eqref{eq:loss tower}, the generators in Step~1 and the construction in Step~2, we have
    \begin{align*}
        \big|\sigma_{km+i-1}\big|^2\leq C\sum_\ell\big|T_{km+i-1,\ell}|_S\big|^2\quad\text{and}\quad
        \big|\sigma_{km+i-1}\big|^2\big|(\pi|_S)^*c'\big|^2\leq C\big|\Sigma|_S\big|^2.
    \end{align*}
    In particular, $\Phi_{km+i}|_S\not\equiv-\infty$.

    Note that the section
    $$\frac{(\pi|_S)^*(s^kc_{i,\ell})(s_{E+G_{\mathrm{exc}}}|_S)^{km+i}}{s_{G_{\mathrm{exc}}}|_S}$$
    is holomorphic on $S\cap V$.
    In local frames, by \eqref{eq:integrability 2} and H\"older's inequality, we have
    \begin{align*}
        \left|\frac{\sigma_{km+i}(\pi|_S)^*c_{i,\ell}}{s_{G_{\mathrm{exc}}}|_S}\right|^2e^{-\Phi_{km+i}|_S}\leq C\|s_E|_S\|_{h_E^\sm}^2(\pi|_S)^*\big(F_{i,\tau}|c'|^{-2\gamma}\big)\in L^1_\loc(S).
    \end{align*}
    For $km+i=1$, the same estimate holds without the factor $|c'|^{-2\gamma}$.

    By applying Lemma~\ref{lem:lift} with $\divisor(p\circ\pi)=S+G_{\mathrm{exc}}$ and the weight $\Phi_{km+i}$ to the above quotient and then multiplying the extension by $s_{G_{\mathrm{exc}}}$, we obtain the sections $T_{km+i,\ell}$ in \eqref{eq:loss tower} satisfying
    $$\frac{T_{km+i,\ell}}{s_{G_{\mathrm{exc}}}}\in\mathcal I(\Phi_{km+i}).$$
    This completes the induction.

    For every prime component $D'$ of $(G_{\mathrm{exc}}+\sum_{i=1}^lD_i)|_V$, put
    $$\nu_{km+i}:=\min_\ell\operatorname{ord}_{D'}T_{km+i,\ell},\qquad \nu_0=0.$$
    Since $\operatorname{ord}_{D'}(\pi^*s_{H_1})=0$, by Step~2, we have
    $$\operatorname{ord}_{D'}\Sigma\geq\nu_{km+i-1} \quad\text{for }km+i\geq2.$$
    Near a general point of $D'=\{x=0\}$, by $\psi_i\leq\psi_{i,*}+O(1)$, \eqref{eq:loss res} and \eqref{eq:loss weight}, we have
    $$\Phi_{km+i}\leq\big(\nu_{km+i-1}+(1+\tau)\operatorname{ord}_{D'} D^{(i)}\big)\log|x|^2+O(1).$$
    Since $T_{km+i,\ell}/s_{G_{\mathrm{exc}}}\in\mathcal{I}(\Phi_{km+i})$, we obtain
    $$\nu_{km+i}\geq\nu_{km+i-1}+\operatorname{ord}_{D'}G_{\mathrm{exc}}+\lfloor(1+\tau)\operatorname{ord}_{D'}D^{(i)}\rfloor.$$
    Summing over $1\leq km+i\leq d$ and noting that
    each $i$ occurs $d/m$ times, we obtain
    $$\nu_d\geq d\operatorname{ord}_{D'}G_{\mathrm{exc}}+\frac dm\operatorname{ord}_{D'}P_\tau.$$
    Hence
    \begin{align*}
        \widetilde{T}_{d,\ell}:=\frac{T_{d,\ell}}{s_{dG_{\mathrm{exc}}+(d/m)P_\tau}}\in H^0\left(V,\pi^*A_d+d(\pi^*K_{\mathcal{X}}+E)+\frac{d}{m}(\pi^*L-P_\tau)\right).
    \end{align*}

    With respect to the induced smooth Hermitian metrics, put
    $$U_V:=\frac{1}{d}\log\sum_\ell|\widetilde{T}_{d,\ell}|^2+\frac{1}{m} u_{P_\tau-P}.$$
    Since $P_\tau-P\geq0$, by \eqref{eq:loss prime}, we have
    $$\theta'+\frac{i}{2\pi d}\pi^*\Theta_{A_d,h_{A_d}^\sm}+dd^cU_V\geq0.$$
    Since $c_{0,\ell}$ generate $A_d|_{\mathcal{V}\cap X_0}$, by \eqref{eq:loss tower} for $k=d/m$ and $i=0$, on relatively compact subsets of $S\cap V$, we obtain
    \begin{align*}
        U_V|_S=\chi'+\frac{1}{d}\log\sum_\ell|(\pi|_S)^*c_{0,\ell}|^2_{(\pi|_S)^*h_{A_d}^\sm}=\chi'+O(1).
    \end{align*}

    After shrinking $U$, we may assume that $\sup_V U_V<+\infty$.
    Since
    $\frac{i}{2\pi d}\Theta_{A_d,h_{A_d}^\sm}\leq\frac{\delta}{4}\omega$, by Green's formula, we obtain
    $$\chi'(x)\leq U_V(x)+O(1)\leq Q_{\theta'+\frac{\delta}{4}\pi^*\omega}(f)+O(1)$$
    for every $x\in S\cap V$ and $f\in\mathcal A(V,x)$.
    This proves \eqref{ineq:loss local Q}.
\end{proof}

\subsection{Auxiliary orbifolds and comparison of disc functionals}
\label{sec:loss orbifolds}

Fix $\tau$ as in Lemma~\ref{lemma:loss local} and choose constants
\begin{equation}\label{ineq:loss epsilon}
    C_{\tau}>1/\tau,\qquad 0<(1+C_{\tau})\varepsilon<\delta/4.
\end{equation}
For this $\varepsilon$, take $\pi$ and $D^{(j)}$ as in \eqref{eq:loss res}.
Define
\begin{equation}\label{eq:loss round}
    \begin{aligned}
        \beta_{ji}&:=x_{ji}-\lfloor x_{ji}\rfloor,\qquad
        a_{ji}:=\min\{\beta_{ji},C_{\tau}(1-\beta_{ji})\},\qquad
        \bar{a}_i:=\frac{1}{m}\sum_{j=0}^{m-1}a_{ji},\\
        P^{(j)}&:=D^{(j)}-\sum_{i=1}^l a_{ji}D_i,\qquad
        P:=\sum_{j=0}^{m-1}P^{(j)}.
    \end{aligned}
\end{equation}
If $a_{ji}=\beta_{ji}$, then $x_{ji}-a_{ji}=\lfloor x_{ji}\rfloor$.
Otherwise, since $C_{\tau}>1/\tau$, we have
$$\beta_{ji}>\frac{C_{\tau}}{1+C_{\tau}}>\frac{1}{1+\tau}, \qquad \lfloor x_{ji}\rfloor\leq x_{ji}-a_{ji}<\lfloor x_{ji}\rfloor+1\leq\lfloor(1+\tau)x_{ji}\rfloor.$$
Hence
$$\lfloor D^{(j)}\rfloor\leq P^{(j)}\leq\lfloor(1+\tau)D^{(j)}\rfloor,\qquad 0\leq P\leq P_\tau,\qquad 0\leq\bar{a}_i<1.$$
Let $\theta'$ and $\chi'$ be as in \eqref{eq:loss prime}.

Fix $\eta>0$ and a K\"ahler form $\omega_{\widetilde{X}}$ near $\pi^{-1}(\overline{X(b_1)})$.
By Sard's theorem, we can choose $R\in(b_1,b_2)$ such that $R^2$ is a regular value of $|p\circ\pi|^2$ on $\widetilde{X}$ and on every intersection of components of $S+\sum_iD_i$.
From now on, we write $\widetilde{X}$ for $\pi^{-1}(X(R))$ and use the same notation for the restricted data, which extend over a slightly larger disc.
After relabeling the prime components if necessary, we still write
$$D^{(j)}=\sum_{i=1}^l x_{ji}D_i,\qquad 0\leq j<m.$$

Put $I:=\{1\leq i\leq l~|~\bar a_i>0\}$ and $\xi:=\theta'+\frac{\delta}{4}\pi^*\omega+\frac{\eta}{2}\omega_{\widetilde{X}}.$
For every holomorphic disc $f:\Delta\rightarrow\widetilde{X}$ with $f(0)\in S$ and $\int_\Delta f^*\omega_{\widetilde{X}}<+\infty$,
define
$$q_{\widetilde{X}}(f):=\chi'(f(0))-Q_\xi(f).$$
We use Bott-Chern classes of smooth closed real $(1,1)$-forms.
Since $K_{\widetilde{X}}+S\sim\pi^*K_{\mathcal{X}}+E$, by \eqref{eq:loss res}, \eqref{eq:loss prime} and \eqref{eq:loss round}, we have
\begin{equation}\label{eq:loss beta}
    \{\xi\}=c_1(K_{\widetilde X}+S)+\sum_{i\in I}\bar a_i c_1(D_i)+\{\beta\},\quad\text{where }\beta:=\frac1m\sum_{j=0}^{m-1}\beta_{j,*}+\left(\frac{\delta}{4}-\varepsilon\right)\pi^*\omega+\frac{\eta}{2}\omega_{\widetilde X}>0.
\end{equation}

By perturbing $\omega_{\widetilde{X}}$ by sufficiently small real multiples of the Chern forms of $K_{\widetilde X}+S$ and $D_1,\ldots,D_l$, we may choose a K\"ahler form $\Omega$ on a neighborhood of $\widetilde{X}$ satisfying $\frac{1}{2}\omega_{\widetilde{X}}\leq\Omega\leq2\omega_{\widetilde{X}}$, such that for every $\Lambda\in H_2(\widetilde{X},\mathbb{Z})$, if $\{\Omega\}\cdot\Lambda=0$, then
\begin{equation}\label{eq:loss degrees}
    (K_{\widetilde X}+S)\cdot\Lambda=0,\qquad D_i\cdot\Lambda=0\quad(1\leq i\leq l).
\end{equation}
Indeed, for every $\Lambda$ with
$\big((K_{\widetilde X}+S)\cdot\Lambda,D_1\cdot\Lambda,\ldots,D_l\cdot\Lambda\big)\neq0$, the equation $\{\Omega\}\cdot\Lambda=0$ defines a proper affine hyperplane in $\mathbb{R}^{l+1}$.
Since $H_2(\widetilde{X},\mathbb{Z})$ is countable, we may avoid these hyperplanes simultaneously.

To apply Proposition~\ref{disc:index} in the next subsection, we put $D_0:=S$ and consider the following two families of divisors
$$\mathrm{(I)}\quad \{D_0\}, \qquad\qquad \mathrm{(II)}\quad \{D_i\}_{i\in\{0\}\cup I}.$$
For $r\in\mathbb{Z}_{>0}$ sufficiently large, put
$$e:=1-\frac1r,\qquad N_0:=1,\qquad N_i:=\lfloor r\bar{a}_i\rfloor+1,\qquad \gamma_i:=\frac{N_i}{r}\quad(i>0).$$
Then $\bar{a}_i<e$ and $0<\gamma_i-\bar{a}_i\leq1/r$ for $i>0$.
Let $Z$ be the fiber product over $\widetilde X$ of $\operatorname{Bl}_{D_i\times\{o_i\}}(\widetilde X\times\mathbb P^{N_i}),$ where $o_i=[1:0:\cdots:0].$
Write $\varrho:Z\rightarrow\widetilde{X}$ and $\varrho_i:Z\rightarrow\mathbb{P}^{N_i}$ for the projections and put $G_i:=\varrho_i^*\mathcal{O}_{\mathbb{P}^{N_i}}(1)$.
Let $[Y_{i,0}:\cdots:Y_{i,N_i}]$ be homogeneous coordinates on $\mathbb{P}^{N_i}$ and let $B_i$ be the pullback to $Z$ of the exceptional divisor of the $i$-th blow-up.
Put
\begin{equation}\label{eq:loss div}
    R_i:=\varrho^*D_i-B_i,\qquad I_{i,k}:=\divisor(\varrho_i^*Y_{i,k})-B_i \sim G_i-B_i,\quad 1\leq k\leq N_i.
\end{equation}
Then $Z$ is smooth and $\sum_i\left(B_i+R_i+\sum_{k=1}^{N_i}I_{i,k}\right)$ is a reduced simple normal crossing divisor.
Let $x_i$ be a local defining function of $D_i$.
In the blow-up chart given by
$$\varrho_i^*\left(\frac{Y_{i,k}}{Y_{i,0}}\right)=(\varrho^*x_i)w_{i,k},\qquad 1\leq k\leq N_i,$$
the strict transform of $\widetilde{X}\times\prod_i\{o_i\}$ defines a section $\iota:\widetilde{X}\rightarrow Z$ of $\varrho$ by $w_{i,k}=0$ for all $i,k$.
Thus
$$\iota^*B_i=D_i,\qquad \iota(\widetilde{X})\cap R_i=\emptyset,\qquad \iota(\widetilde{X})\subset I_{i,k}.$$

Let $\pi_{\mathrm{orb}}:\mathcal{Z}\rightarrow Z$ be the orbifold obtained by taking the $r$-th root along each component of $\sum_i R_i+\sum_{i>0}\sum_{k=1}^{N_i}I_{i,k}$.
Put
$$\varpi:=p\circ\pi\circ\varrho:Z\rightarrow\Delta_R,\qquad H:=B_0,\qquad \varrho_{\mathrm{orb}}:=\varrho\circ\pi_{\mathrm{orb}}.$$
Then $\varpi$ is proper and $H\subset\varpi^{-1}(0)$ is a smooth compact hypersurface.
As in Subsection~\ref{subsection:Concentration and the index estimate}, we still denote $\pi_{\mathrm{orb}}^{-1}(H)$ by $H$ and $\varpi\circ\pi_{\mathrm{orb}}$ by $\varpi$.
On $\widetilde{X}$, set
$$\psi_R:=\log\frac{R^2}{R^2-|p\circ\pi|^2}.$$

\begin{lemma}\label{lemma:loss orbifold}
    Let $r$ be sufficiently large, $M\geq2$ and $\epsilon_i>0$ with $\sum_i\epsilon_i$ sufficiently small.
    The following hold for two families of divisors (I) and (II).
    \begin{itemize}
        \item[(1)] We have
        \begin{equation}\label{loss:canonical}
            K_{\mathcal{Z}}\sim_{\mathbb{Q}}\pi_{\mathrm{orb}}^*\Big(\varrho^*(K_{\widetilde{X}}+S)-\frac{1}{r}R_0-2G_0+\sum_{i>0}\big(\gamma_iB_i+eR_i-(1+\gamma_i)G_i\big)\Big).
        \end{equation}
        \item[(2)] There exist a complete orbifold K\"ahler form $\Omega_c$, a smooth closed real $(1,1)$-form $\xi_c$ and $\chi_c\in\PSH(H,\xi_c|_H)$ satisfying the assumptions on $\omega,\alpha,u$ in Proposition~\ref{disc:index}, respectively, with
        \begin{align*}
            \mathrm{(I)}\quad \xi_c=\varrho_{\mathrm{orb}}^*\xi,\qquad \mathrm{(II)}\quad\xi_c=\frac{\sqrt{-1}}{2\pi}\Theta_{K_{\mathcal{Z}},h_{K_{\mathcal{Z}}}}+\lambda_A+d_A\Omega_c,
        \end{align*}
        where $h_{K_{\mathcal{Z}}}$ is induced by $\Omega_c$, $\lambda_A$ is a smooth semi-positive $(1,1)$-form and $d_A>0$.
        \item[(3)] Write $A_\Omega(f):=\int_\Delta f^*\Omega$ and $A_{\Omega_c}(F):=\int_\Delta F^*\Omega_c$.
        For every holomorphic disc $F:\Delta\rightarrow\mathcal{Z}$ with $F(0)\in H$ and $A_{\Omega_c}(F)<+\infty$, we have
        \begin{equation}\label{ineq:loss comparison}
            A_\Omega(\varrho_{\mathrm{orb}}\circ F)\leq2A_{\Omega_c}(F),\quad q_{\mathcal{Z}}(F):=\chi_c(F(0))-Q_{\xi_c}(F)\leq q_{\widetilde{X}}(\varrho_{\mathrm{orb}}\circ F).
        \end{equation}
        For every $x\in S$ and $f\in\mathcal{A}(\widetilde{X},x)$, there exists $\widetilde{f}\in\mathcal{A}_H$ such that $\pi_{\mathrm{orb}}\circ\widetilde{f}=\iota\circ f$.
        If $|p\circ\pi\circ f|\leq R'<R$ on $\overline{\Delta}$, then
        \begin{equation}\label{eq:loss section}
            \widetilde{f}^*\Omega_c=f^*(\Omega+dd^c\psi_R), \qquad q_{\mathcal{Z}}(\widetilde{f})=q_{\widetilde{X}}(f)+O(1),
        \end{equation}
        uniformly in $f$ for fixed $R'$.
    \end{itemize}
\end{lemma}

\begin{proof}
    \textbf{Step 1. The canonical class and the divisor metrics.}

    By the blow-up and ramification formulas,
    $$K_{\mathcal{Z}}\sim_{\mathbb{Q}}\pi_{\mathrm{orb}}^*\Big(\varrho^*K_{\widetilde{X}}+\sum_i\big(N_iB_i-(N_i+1)G_i+eR_i\big)+e\sum_{i>0}\sum_{k=1}^{N_i}I_{i,k}\Big).$$
    By substituting \eqref{eq:loss div}, we obtain \eqref{loss:canonical}.

    Let $h_{\mathrm{FS}}$ be the Fubini-Study metric on $\mathcal{O}_{\mathbb{P}^{N_i}}(1)$ and write
    $$\omega_{\mathrm{FS}}:=\frac{\sqrt{-1}}{2\pi}\Theta_{\mathcal{O}_{\mathbb{P}^{N_i}}(1),h_{\mathrm{FS}}},\qquad \int_{\mathbb{P}^1}\omega_{\mathrm{FS}}=1.$$
    On $Z\setminus B_i$, define a Hermitian metric $h_{R_i}^\sm$ on $\mathcal{O}_Z(R_i)$ by
    $$|s_{R_i}|^2_{h_{R_i}^\sm}=\frac{\varrho^*|s_{D_i}|^2_{h_{D_i}^\sm}}{\varrho^*|s_{D_i}|^2_{h_{D_i}^\sm}+\sum_{k=1}^{N_i}|\varrho_i^*Y_{i,k}|_{\varrho_i^*h_{\mathrm{FS}}}^2}.$$
    In local frames, writing $\varphi_{D_i}$ and $\varphi_{\mathrm{FS}}$ for the local weights of $h_{D_i}^\sm$ and $h_{\mathrm{FS}}$, respectively, the local weight of $h_{R_i}^\sm$ is
    $$\varphi_{R_i}=\log\left(|s_{R_i}|^2+e^{\varrho^*\varphi_{D_i}-\varrho_i^*\varphi_{\mathrm{FS}}}\sum_{k=1}^{N_i}|s_{I_{i,k}}|^2\right).$$
    By the construction of the blow-up, the sections $s_{R_i},s_{I_{i,1}},\ldots,s_{I_{i,N_i}}$ have no common zero and induce homogeneous coordinates on each exceptional fiber of the $i$-th blow-up.
    Hence $h_{R_i}^\sm$ extends smoothly across $B_i$ and $\sqrt{-1}\Theta_{\mathcal{O}_Z(R_i),h_{R_i}^\sm}$ is positive along these fibers.

    Moreover, by the above expression for $\varphi_{R_i}$,
    \begin{align*}
    \frac{\sqrt{-1}}{2\pi}\Theta_{R_i,h_{R_i}^\sm}=dd^c\varphi_{R_i}\geq(1-e^{u_{R_i}})\left(\frac{\sqrt{-1}}{2\pi}\varrho^*\Theta_{D_i,h_{D_i}^\sm}-\varrho_i^*\omega_{\mathrm{FS}}\right).
    \end{align*}
    Since $\varrho_i\circ\iota\equiv o_i$ and $0\leq e^{u_{R_i}}\leq1$, there exists a constant $C>0$ independent of $r$ such that
    \begin{equation}\label{ineq:loss theta}
        \iota^*u_{R_i}=0\qquad\text{and}\qquad \frac{\sqrt{-1}}{2\pi}\Theta_{R_i,h_{R_i}^\sm}\geq-C\varrho^*\omega_{\widetilde{X}}-\varrho_i^*\omega_{\mathrm{FS}}.
    \end{equation}
    By the definition of the fiber product, the fiber of $(\varrho,(\varrho_i)_i):Z\rightarrow \widetilde{X}\times\prod_i\mathbb{P}^{N_i}$ over $(x,(y_i)_i)$ is isomorphic to $\prod_{\{i|x\in D_i,\ y_i=o_i\}}\mathbb{P}^{N_i}$.
    Then for any $\epsilon_i>0$, we have
    $$\sum_i\epsilon_i\frac{\sqrt{-1}}{2\pi}\Theta_{R_i,h_{R_i}^\sm}>0\quad\text{on }\ker d\varrho\cap\bigcap_i\ker d\varrho_i.$$

    \medskip
    \textbf{Step 2. The complete orbifold metric.}

    For $\kappa>0$ sufficiently small, put
    $$v_A:=\kappa\pi_{\mathrm{orb}}^*\left(\sum_i e^{u_{R_i}/r}+\sum_{i>0}\sum_{k=1}^{N_i}e^{u_{I_{i,k}}/r}\right).$$
    By the local expression of $\pi_{\mathrm{orb}}$, we have
    $v_A\in C^\infty(\mathcal{Z})$ and $dd^cv_A>0$ on $\ker d\pi_{\mathrm{orb}}$.
    Moreover, by \eqref{ineq:loss theta} and $\iota(\widetilde{X})\subset I_{i,k}$, $v_A$ is constant on $\pi_{\mathrm{orb}}^{-1}(\iota(\widetilde{X}))$.

    Define
    \begin{equation}\label{eq:loss metric}
        \Omega_A:=\pi_{\mathrm{orb}}^*\left(\varrho^*\Omega+\sum_i\left(M\varrho_i^*\omega_{\mathrm{FS}}+\epsilon_i\frac{\sqrt{-1}}{2\pi}\Theta_{R_i,h_{R_i}^\sm}\right)\right)+dd^cv_A, \quad\Omega_c:=\Omega_A+\varrho_{\mathrm{orb}}^*dd^c\psi_R.
    \end{equation}
    If $\sum_i\epsilon_i<\min\{1,1/(4C)\}$, by Step~1, we have
    $$\frac{1}{2}\left(\varrho^*\Omega+M\sum_i\varrho_i^*\omega_{\mathrm{FS}}\right)+\sum_i\epsilon_i\frac{\sqrt{-1}}{2\pi}\Theta_{R_i,h_{R_i}^\sm}>0.$$
    By properness of the extended family and positivity of $dd^cv_A$ on $\ker d\pi_{\mathrm{orb}}$, we may choose $\kappa>0$ sufficiently small such that $\Omega_A$ is K\"ahler over a neighborhood of $\overline{\Delta}_R$ and
    \begin{equation}\label{eq:loss metric bound}
        \Omega_A\geq\frac12\pi_{\mathrm{orb}}^*\left(\varrho^*\Omega+M\sum_i\varrho_i^*\omega_{\mathrm{FS}}\right).
    \end{equation}
    Since $\varpi$ is proper and $\varrho_{\mathrm{orb}}^*dd^c\psi_R$ is the pullback of a complete Poincar\'e metric, $\Omega_c$ is complete.
    By the choice of $R$, we may take $(\varpi,z')$ as local coordinates on finitely many local covers near $\{|\varpi|=R\}$.
    For $x$ near $\{|\varpi|=R\}$, let
    $z_1:=\frac{\varpi-\varpi(x)}{1-\overline{\varpi(x)}\varpi/R^2}.$
    By the invariance of the Poincar\'e metric, we have
    $$\Omega_c=\Omega_A+dd^c\log\frac{R^2}{R^2-|z_1|^2}.$$
    Since $\Omega_A$ extends to a K\"ahler form over a larger disc, by Cauchy's estimates, in the coordinates $z=(z_1,z'-z'(x))$, there is a constant $C>0$ such that
    $$C^{-1}dd^c|z|^2\leq\Omega_c\leq Cdd^c|z|^2 \quad\text{and}\quad \|\Omega_c\|_{C^2}\leq C$$
    on a small coordinate ball near $x$.
    Hence $\Omega_c$ has bounded curvature and satisfies the uniform coordinate bounds in Subsection~\ref{subsection:Concentration and the index estimate}.

    \medskip
    \textbf{Step 3. Comparison of the disc functionals.}

    In case~{\rm (I)}, put $\xi_c:=\varrho_{\mathrm{orb}}^*\xi$
    and $u_A:=0$.
    In case~{\rm (II)}, by \eqref{eq:loss beta}, \eqref{eq:loss div} and \eqref{loss:canonical}, the class
    $\varrho_{\mathrm{orb}}^*\{\xi\}+\pi_{\mathrm{orb}}^*\sum_{i>0}(e-\bar{a}_i)c_1(R_i)-c_1(K_{\mathcal{Z}})$ is represented by the pullback under $\pi_{\mathrm{orb}}$ of
    \begin{align*}
        \varrho^*\beta+\frac{\sqrt{-1}}{2\pi r}\Theta_{R_0,h_{R_0}^\sm}+2\varrho_0^*\omega_{\mathrm{FS}}+\sum_{i>0}\left((1+\gamma_i)\varrho_i^*\omega_{\mathrm{FS}}+(\gamma_i-\bar{a}_i)\frac{\sqrt{-1}}{2\pi}\big(\Theta_{R_i,h_{R_i}^\sm}-\varrho^*\Theta_{D_i,h_{D_i}^\sm}\big)\right).
    \end{align*}
    Since $\beta\geq\frac{\eta}{2}\omega_{\widetilde{X}}$ and $0<\gamma_i-\bar{a}_i\leq1/r$, by \eqref{ineq:loss theta}, this form dominates
    $\frac{\eta}{4}\varrho^*\omega_{\widetilde{X}}+\sum_i\varrho_i^*\omega_{\mathrm{FS}}$ for $r$ large enough.
    It is also positive on $\ker d\varrho\cap\bigcap_i\ker d\varrho_i$ by Step~1.
    Hence, as in Step~2, by adding a sufficiently small positive multiple of $dd^cv_A$ to its pullback, we obtain a K\"ahler representative over a slightly larger disc.

    By compactness, this representative dominates $d_A\Omega_A$ for some $d_A>0$ over a neighborhood of $\overline{\Delta}_R$.
    We may choose a smooth Hermitian metric $h_{K_{\mathcal{Z}}}^\sm$ on $K_{\mathcal{Z}}$ such that
    \begin{equation}\label{eq:loss positive}
        \varrho_{\mathrm{orb}}^*\xi+\pi_{\mathrm{orb}}^*\sum_{i>0}(e-\bar{a}_i)\frac{\sqrt{-1}}{2\pi}\Theta_{R_i,h_{R_i}^\sm}=\frac{\sqrt{-1}}{2\pi}\Theta_{K_{\mathcal{Z}},h_{K_{\mathcal{Z}}}^\sm}+\lambda_A+d_A\Omega_A,
    \end{equation}
    where $\lambda_A$ is a smooth semi-positive $(1,1)$-form on the same neighborhood.
    Since $\Omega_c\geq\Omega_A$, after rescaling $h_{K_{\mathcal{Z}}}^\sm$, we may assume that $h_{K_{\mathcal{Z}}}\leq h_{K_{\mathcal{Z}}}^\sm$.
    Define $\xi_c$ as in (2) and
    $$u_A:=\pi_{\mathrm{orb}}^*\sum_{i>0}(e-\bar{a}_i)u_{R_i}+\log\frac{h_{K_{\mathcal{Z}}}}{h_{K_{\mathcal{Z}}}^\sm}-d_A\varrho_{\mathrm{orb}}^*\psi_R\leq0.$$

    In both cases, $|\xi_c|_{\Omega_c}$ is bounded by Step~2.
    By \eqref{eq:loss metric}, \eqref{eq:loss positive} and the Poincar\'e-Lelong formula, we have
    $$\xi_c-\varrho_{\mathrm{orb}}^*\xi+dd^cu_A
    =\sum_{i>0}(e-\bar{a}_i)[\pi_{\mathrm{orb}}^*R_i]\geq0.$$
    Hence by Lemma~\ref{lemma:loss local},
    $$\chi_c:=\chi'\circ(\varrho_{\mathrm{orb}}|_H)+u_A|_H\in\PSH(H,\xi_c|_H).$$
    Since $\iota(S)\subset B_0$ is disjoint from every $R_i$, we have $\chi_c\not\equiv-\infty$.

    For $F$ as in (3), since $u_A\leq0$, the submean inequality and Lemma~\ref{lemma:disc scaling} imply that
    $$u_A(F(0))\leq\lim_{t\rightarrow1}Q_{\xi_c-\varrho_{\mathrm{orb}}^*\xi}(F(t\,\cdot))=Q_{\xi_c-\varrho_{\mathrm{orb}}^*\xi}(F).$$
    Together with \eqref{eq:loss metric bound}, this proves \eqref{ineq:loss comparison}.

    For $f\in\mathcal{A}(\widetilde{X},x)$ with $x\in S$, the sections $(\iota\circ f)^*s_{R_i}$ are nowhere vanishing and $(\iota\circ f)^*s_{I_{i,k}}\equiv0$.
    By a trivialization of the pulled-back line bundles on a slightly larger disc and taking $r$-th roots as in Subsection~\ref{subsection:Concentration and the index estimate},
    we obtain a lift $\widetilde{f}\in\mathcal{A}_H$ by $\iota^*B_0=S$.
    By \eqref{ineq:loss theta}, \eqref{eq:loss metric} and the constancy of $\varrho_i\circ\iota$ and $v_A\circ\widetilde{f}$, we have
    $$\widetilde{f}^*\Omega_c=f^*(\Omega+dd^c\psi_R),\qquad \widetilde{f}^*\xi_c=f^*\xi-dd^c(u_A\circ\widetilde{f}).$$
    Since $u_A$ is bounded on $\pi_{\mathrm{orb}}^{-1}(\iota(\{|p\circ\pi|\leq R'\}))$ for $R'<R$, Green's formula implies that
    $$q_{\mathcal{Z}}(\widetilde{f})=q_{\widetilde{X}}(f)+\frac{1}{2\pi}\int_{\partial\Delta}u_A\circ\widetilde{f}\,ds=q_{\widetilde{X}}(f)+O(1).$$
\end{proof}

\subsection{The disc estimate on the modification}

\begin{lemma}\label{lemma:loss global}
    There exists $C>0$ such that for every $x\in S$ and $f\in\mathcal{A}(\widetilde{X},x)$ with $|p\circ\pi\circ f|\leq b_1$ on $\overline{\Delta}$, we have
    $$\chi'(f(0))\leq Q_{\theta'+\frac{\delta}{4}\pi^*\omega+\eta\omega_{\widetilde{X}}}(f)+C.$$
\end{lemma}
\begin{proof}
    We prove this lemma by contradiction.
    Suppose that for every $C>0$, the assertion does not hold.
    For each choice of the data in Lemma~\ref{lemma:loss orbifold}, let $L_A$ denote the number in \eqref{eq:disc level} for $(\omega,\alpha,u)=(\Omega_c,\xi_c,\chi_c)$, so that $q_0=q_{\mathcal{Z}}$.

    \medskip
    \textbf{Step 1. The projected degrees.}

    Put
    $$L_*:=\lim_{b\rightarrow+\infty}\inf
    \left\{A_\Omega(f)~\Big|~
    f\in\bigcup_{x\in S}\mathcal A(\widetilde X,x),\
    q_{\widetilde X}(f)>b\right\}.$$
    By \eqref{ineq:loss comparison}, $L_*\leq2L_A$
    in both cases.

    In case~(II), take $M=2$ and choose $\tau_1>0$ such that
    $$\tau_1(\Omega+dd^c\psi_R)\leq\frac{\eta}{2}\omega_{\widetilde{X}}\quad\text{on }\{|p\circ\pi|\leq b_1\}.$$
    For every $f$ in the statement and its lift $\widetilde {f}$ in \eqref{eq:loss section},
    \begin{align*}
        q_{\mathcal{Z}}(\widetilde{f})-\tau_1Q_{\Omega_c}(\widetilde{f})\geq\chi'(f(0))-Q_{\theta'+\frac{\delta}{4}\pi^*\omega+\eta\omega_{\widetilde{X}}}(f)-C.
    \end{align*}
    Thus
    $\sup_{\mathcal{A}_H}(q_{\mathcal{Z}}-\tau_1Q_{\Omega_c})=+\infty$.
    By Proposition~\ref{disc:index}~(1), $L_*\leq2L_A<+\infty$.

    In either case, let $f\in\mathcal{A}(\widetilde{X},x)$ with $x\in S$.
    For $0<t\leq1/2$, let $\widetilde{f}_t$ be a lift of $\iota\circ f(t\,\cdot)$.
    By Schwarz's lemma and Cauchy's estimates,
    $$\sup_{\Delta_{1/2}}|p\circ\pi\circ f|\leq R/2, \qquad \int_{\Delta_t}f^*dd^c\psi_R\leq Ct^2.$$
    Since $|\xi|_\Omega$ is bounded, Lemma~\ref{lemma:disc scaling} and \eqref{eq:loss section} imply
    \begin{align*}
        q_{\mathcal{Z}}(\widetilde{f}_t)\geq q_{\widetilde{X}}(f)-C_t(1+A_\Omega(f))\quad\text{and}\quad A_{\Omega_c}(\widetilde{f}_t)\leq A_\Omega(f)+Ct^2.
    \end{align*}
    By taking a sequence with $q_{\widetilde{X}}(f)\rightarrow+\infty$ and $A_\Omega(f)\rightarrow L_*$, we have $L_A\leq L_*+Ct^2$.
    Letting $t\rightarrow0$, by the estimate following \eqref{eq:disc level}, we obtain
    $$0<L_*/2\leq L_A\leq L_*<+\infty.$$

    Fix $M>2L_*+2$.
    In either case, for $\varphi\in C^\infty_c(\mathcal{Z},\mathbb{R})$, let $F_\ell:\Delta\rightarrow\mathcal{Z}$, $y$, $\widehat{\Gamma}$, $g$, $J$ and $a$ be as in Proposition~\ref{disc:index}~(2).
    Define
    $$f_\ell:=\varrho_{\mathrm{orb}}\circ F_\ell,\qquad \Gamma_{\widetilde{X}}:=\varrho_*\widehat{\Gamma},\qquad R_i':=R_i\cdot\widehat{\Gamma},\qquad G_i':=G_i\cdot\widehat{\Gamma}.$$
    By \eqref{ineq:loss comparison} and Lemma~\ref{lemma:disc scaling},
    $$q_{\widetilde{X}}(f_\ell(\,\cdot/2))\geq q_{\mathcal{Z}}(F_\ell)-C(1+A_{\Omega_c}(F_\ell))\longrightarrow+\infty.$$
    Hence
    $$L_*\leq\lim_{\ell\rightarrow+\infty}A_\Omega(f_\ell)=\{\Omega\}\cdot\Gamma_{\widetilde{X}}.$$

    By the maximum principle, $\varpi\circ F_\ell\rightarrow0$ uniformly on $\overline{\Delta}$.
    As in Step~2 of the proof of Proposition~\ref{disc:index}, by Stokes' formula on $\Delta_{1/2}$ and concentration at $0$, we have
    $$\int_\Delta F_\ell^*dd^c(v_A+\varrho_{\mathrm{orb}}^*\psi_R)\longrightarrow0.$$
    Thus \eqref{eq:loss metric}, \eqref{eq:loss metric bound} and Proposition~\ref{disc:index}~(2) yield that
    \begin{equation}\label{eq:loss area}
        \begin{aligned}
            L_A&=\{\Omega\}\cdot\Gamma_{\widetilde{X}}+\sum_i\epsilon_iR_i'+M\sum_iG_i'\leq L_*,\\
            L_*&\leq\{\Omega\}\cdot\Gamma_{\widetilde{X}}\leq\{\Omega\}\cdot\Gamma_{\widetilde{X}}+M\sum_iG_i'\leq2L_A.
        \end{aligned}
    \end{equation}
    Since $M>2L_*$ and $G_i'\in\mathbb{Z}_{\geq0}$, we have
    $$\int_\Delta(\varrho_i\circ\pi_{\mathrm{orb}}\circ F_\ell)^*\omega_{\mathrm{FS}}\longrightarrow G_i'=0.$$
    By \eqref{ineq:disc small} on $\mathbb{P}^{N_i}$ and convergence on the outer annulus, $\varrho_i\circ\pi_{\mathrm{orb}}\circ F_\ell\rightarrow\varrho_i(y)$ uniformly on $\overline{\Delta}$.
    Since $\pi_{\mathrm{orb}}(F_\ell(0))\in B_0$, we obtain
    \begin{equation}\label{eq:loss where}
        y\in\varrho_0^{-1}(o_0)=B_0\cup I_{0,1}.
    \end{equation}
    By \eqref{ineq:loss theta} and \eqref{eq:loss area}, we have
    $$R_i'\geq-C\{\omega_{\widetilde{X}}\}\cdot\Gamma_{\widetilde{X}}\geq-4CL_*,\qquad 0\leq\{\Omega\}\cdot\Gamma_{\widetilde{X}}-L_*\leq 4CL_*\sum_i\epsilon_i.$$

    Fix a regular value $R'\in(0,R)$ of $|p\circ\pi|$.
    Let $\widehat{F}_\ell$ be the extensions of $\pi_{\mathrm{orb}}\circ F_\ell$ constructed in Step~2 of the proof of Proposition~\ref{disc:index}.
    For $\ell$ sufficiently large,
    $$(\varrho\circ\widehat{F}_\ell)(\mathbb{P}^1)\subset\{|p\circ\pi|\leq R'\},\qquad \operatorname{Area}_{h^\Omega}(\varrho\circ\widehat{F}_\ell)\leq2L_*+o(1),$$
    by \eqref{eq:loss area} and the construction of $\widehat{F}_\ell$.
    Thus, as in Step~2 of the proof of Proposition~\ref{disc:index}, the classes $\Gamma_{\widetilde{X}}$ belong to a finite set independent of $r$, $(\epsilon_i)$ and $\varphi$.

    Therefore, for $\sum_i\epsilon_i$ sufficiently small, $\{\Omega\}\cdot\Gamma_{\widetilde{X}}=L_*.$
    By applying \eqref{eq:loss degrees} to the differences of these classes, we see that the integers
    $$d_K:=-(K_{\widetilde{X}}+S)\cdot\Gamma_{\widetilde{X}}, \qquad d_i:=D_i\cdot\Gamma_{\widetilde{X}}\quad(1\leq i\leq l)$$
    are independent of $r$, $(\epsilon_i)$ and $\varphi$ and coincide in cases~(I) and~(II).

    \medskip
    \textbf{Step 2. Show that $d_K\leq0$.}

    By \eqref{eq:disc age}, a branch divisor of degree $b$ contributes $\lceil b/r\rceil-b/r$ to
    $\operatorname{age}(g)$.
    In case~(I), take $r>4CL_*+1$.
    By \eqref{loss:canonical} and $G_0'=0$, we have
    $$J=d_K+\left\lceil R_0'/r\right\rceil\geq d_K.$$
    Suppose that $d_K\geq1$.
    Then $a\leq1$ by \eqref{eq:index}.

    Take $\mathcal{V}'\Subset\mathcal{V}$ as in Lemma~\ref{lemma:loss chart} after the shrinking in Lemma~\ref{lemma:loss local}.
    Choose $C_1>0$ with $\pi^*\omega\leq C_1\Omega$ and fix $M'>2C_1L_*$.
    Let $U_{M'}$ be as in Lemma~\ref{lemma:loss chart}.
    We choose $\varphi$ so that $\pi(\varrho(y))\in U_{M'}$.
    For a smooth divisor $D'$ on $Z$ transverse to all strata of the branch divisor, put
    $$v_{D',\delta'}:=\delta'\log\left(1+\frac{|s_{D'}|_{h_{D'}^\sm}^2}{\delta'}\right),\qquad 0<\delta'<1.$$
    Since $x\mapsto\delta'\log(1+e^x/\delta')$ is convex with derivative in $[0,\delta']$, near the central fiber, we have
    $$dd^c\pi_{\mathrm{orb}}^*v_{D',\delta'}\geq-C_{D'}\delta'\Omega_c.$$
    By transversality, for every $x\in D'$, there exists a local uniformizing chart $\pi_x:\widetilde{U}_x\rightarrow U_x$ with coordinates $(z_1,\ldots,z_{\dim Z})$ centered at a lift $\widetilde{x}$ of $x$ such that
    $$\pi_x^*|s_{D'}|_{h_{D'}^\sm}^2=|z_1|^2e^{-\phi},\qquad \frac{\partial}{\partial z_1}\in
    \ker(dg_{\widetilde{x}}-\Id)$$
    for every possible monodromy element $g$ at $x$, where $\phi$ is smooth.
    Hence, at $\widetilde{x}$,
    $$dd^c\pi_x^*v_{D',\delta'}=\frac{\sqrt{-1}}{2\pi}e^{-\phi}dz_1\wedge d\bar z_1.$$

    Since $(\pi|_S)^{-1}(U_{M'})$ is nonempty and open, we may choose $\vartheta\in C^\infty(S,\mathbb{R})$ such that
    $$\vartheta\geq0,\qquad \supp\vartheta\Subset(\pi|_S)^{-1}(U_{M'}),\qquad \int_S(1-\vartheta)(\omega_{\widetilde{X}}|_S)^n=0.$$
    Hence we can solve $\operatorname{tr}_{\omega_{\widetilde{X}}|_S}dd^c\varphi_S=1-\vartheta$ for some $\varphi_S\in C^\infty(S,\mathbb{R})$.
    Extending $\varphi_S$ smoothly to $\widetilde{X}$ and using the same notation, we have
    $$\operatorname{tr}_{\omega_{\widetilde{X}}|_S}dd^c(\varphi_S|_S)=1\quad\text{on }S\setminus(\pi|_S)^{-1}(U_{M'}).$$

    Near $\varpi^{-1}(0)$, put
    $$\varphi:=\pi_{\mathrm{orb}}^*\left(\varphi_S\circ\varrho+C\left(v_{B_0,\delta'}+v_{I_{0,1},\delta'}+\sum_{G'}v_{\varrho^*G',\delta'}\right)\right),$$
    where $G'$ ranges over the prime components of
    $G_{\mathrm{exc}}$.
    Let $y\in(B_0\cup I_{0,1})\cap\varpi^{-1}(0)$ with $\pi(\varrho(y))\notin U_{M'}$ and let $g$ be a possible monodromy element at $y$ as in Proposition~\ref{disc:index}.

    If $y\in B_0$, since $R_0$ is the only branch divisor, $B_0\rightarrow S$ is a $\mathbb{P}^1$-bundle and $B_0\cap R_0\rightarrow S$ is an isomorphism, on the local cover, we have
    $$d\varrho_{\mathrm{orb},\widetilde{y}}\left(T_{\widetilde{y}}H\cap\ker(dg_{\widetilde{y}}-\Id)\right)=T_{\varrho(y)}S.$$
    Since $\operatorname{tr}_{\omega_{\widetilde{X}}|_S}dd^c(\varphi_S|_S)(\varrho(y))=1$, the Levi form of $\varphi_S\circ\varrho_{\mathrm{orb}}$ has a positive direction in $T_{\widetilde{y}}H\cap\ker(dg_{\widetilde{y}}-\Id)$.
    Since $B_0$ and $R_0$ are transverse, by the local expression for $dd^c\pi_{\mathrm{orb}}^*v_{B_0,\delta'}$, the Levi form of $\pi_{\mathrm{orb}}^*(\varphi_S\circ\varrho+Cv_{B_0,\delta'})$ is positive definite on a two-dimensional subspace of $\ker(dg_{\widetilde{y}}-\Id)$ for $C$ large enough.

    If $y\in I_{0,1}\setminus B_0$, since $I_{0,1}\cap R_0=\emptyset$ and $\pi^*X_0=S+G_{\mathrm{exc}}$, we have
    $$g=1\quad\text{and}\quad y\in I_{0,1}\cap\varrho^{-1}(G')$$
    for some prime component $G'$ of $G_{\mathrm{exc}}$.
    Since $\varrho|_{I_{0,1}}:I_{0,1}\rightarrow\widetilde{X}$ is an isomorphism, $I_{0,1}$ and $\varrho^*G'$ intersect transversely.
    By the preceding local formula, $dd^c(v_{I_{0,1},\delta'}+v_{\varrho^*G',\delta'})$ is semi-positive of rank two at $y$, independently of $\delta'$.

    By compactness and the estimate $dd^c\pi_{\mathrm{orb}}^*v_{D',\delta'}\geq-C_{D'}\delta'\Omega_c$, we may first take $C$ sufficiently large and then $0<\delta'\ll1$ such that $h^{dd^c\varphi}_{\widetilde{y}}|_{\ker(dg_{\widetilde{y}}-\Id)}$ has at least two positive eigenvalues bounded away from zero uniformly in $y$ and $g$.
    Multiplying $\varphi$ by a smooth cut-off function equal to $1$ near $\varpi^{-1}(0)$ and rescaling it by a sufficiently large positive constant, we obtain $\varphi\in C^\infty_c(\mathcal{Z},\mathbb{R})$ such that $a\geq2$ if $\pi(\varrho(y))\notin U_{M'}$.
    Therefore, $\pi(\varrho(y))\in U_{M'}$ since $a\leq1$.

    For the resulting discs, by \eqref{ineq:loss comparison} and Proposition~\ref{disc:index}~(2), we have
    $$\varlimsup_{\ell\rightarrow+\infty}\int_\Delta(\pi\circ f_\ell)^*\omega\leq2C_1L_A<M',$$
    and
    $$\pi\circ f_\ell\longrightarrow\pi(\varrho(y)) \quad\text{uniformly on }\{t\leq|z|\leq1\}, \quad 0<t<1.$$
    Since $\pi(f_\ell(0))\in X_0$, by Lemma~\ref{lemma:disc limit}, after passing to a
    subsequence, we have
    $$(\pi\circ f_\ell)(\overline{\Delta})\longrightarrow\{\pi(\varrho(y))\}\cup\supp T \quad\text{in the Hausdorff topology},\qquad \int_T\omega_0\leq M'.$$
    If $T\neq0$, by Lemma~\ref{lemma:loss chart}, we obtain $\supp T\subset\mathcal{V}'$.
    Hence, for $\ell$ large enough, $f_\ell(\overline{\Delta})\subset\pi^{-1}(\mathcal{V}').$
    Since $\xi\geq\theta'+\frac{\delta}{4}\pi^*\omega$, by \eqref{ineq:loss local Q}, we obtain $q_{\widetilde{X}}(f_\ell(\,\cdot/2))\leq C'$, contradicting Step~1.
    Thus $d_K\leq0$.

    \medskip
    \textbf{Step 3. The negative degrees.}

    Fix a projected class $\Gamma_{\widetilde X}^{(0)}$ obtained in case~(I) and put $w:=\{\pi^*\omega\}\cdot\Gamma_{\widetilde{X}}^{(0)}\geq0$.
    Since $\xi_c=\varrho_{\mathrm{orb}}^*\xi$, Proposition~\ref{disc:index}~(2) and \eqref{eq:loss res} imply
    $\{\xi\}\cdot\Gamma_{\widetilde X}^{(0)}\leq0$, $\{\omega_{\widetilde{X}}\}\cdot\Gamma_{\widetilde{X}}^{(0)}\geq L_*/2>0$, and
    $$(D^{(j)}-\pi^*L_j)\cdot\Gamma_{\widetilde{X}}^{(0)}=\varepsilon w-\{\beta_{j,*}\}\cdot\Gamma_{\widetilde{X}}^{(0)}\leq\varepsilon w,\qquad 0\leq j<m.$$
    By \eqref{eq:loss beta},
    \begin{equation}\label{eq:loss num}
        \frac{\delta}{4}w<-\{\theta'\}\cdot\Gamma_{\widetilde{X}}^{(0)}\leq d_K-\sum_{i\in I}\bar a_i d_i+\varepsilon w.
    \end{equation}
    Since $d_K\leq0$ and $\varepsilon<\delta/4$, we have
    $$I_-:=\{i\in I~|~d_i<0\}\neq\emptyset,\qquad
    d_-:=\sum_{i\in I_-}|d_i|>0.$$

    In case~(II), take $r$ sufficiently large and $\epsilon_0>0$ sufficiently small as in Step~1 such that, with $C$ as in \eqref{ineq:loss theta},
    $$r>\max\{4CL_*+1,\max_{i\in I}|d_i|\},\qquad \sqrt{\epsilon_0}(d_-+4CL_*)<1,\qquad
    \epsilon_i=\begin{cases}
        \epsilon_0,&i\in I_-,\\
        \sqrt{\epsilon_0},&i\in I\setminus I_-.
    \end{cases}$$
    By Lemma~\ref{lemma:loss orbifold}~(2) and Proposition~\ref{disc:index}~(2),
    $$0\geq\varlimsup_{\ell\rightarrow+\infty}\int_\Delta F_\ell^*\xi_c\geq K_{\mathcal{Z}}\cdot\widehat{\Gamma}+d_A L_A.$$
    Hence $J\in\mathbb{Z}_{>0}$.

    As in Step~2, for $0<\delta'\ll1$, we cut off and rescale $\pi_{\mathrm{orb}}^*\left(v_{B_0,\delta'}+v_{I_{0,1},\delta'}+\sum_{i\in I}v_{B_i,\delta'}\right)$.
    By \eqref{eq:loss where} and simple normal crossings, we know that $a\geq1$, and $a\geq2$ if $y\in B_i$ for some $i\in I$.
    Thus \eqref{eq:index} yields that
    \begin{equation}\label{loss:one}
        J=1,\quad\text{and}\quad y\notin\bigcup_{i\in I}B_i.
    \end{equation}

    Let $i\in I$.
    If $\varrho_i(y)\neq o_i$, then $\varrho_i\circ\widehat{F}_\ell\rightarrow\varrho_i(y)$ uniformly on $\mathbb{P}^1$ by Step~1 and the construction of $\widehat{F}_\ell$.
    Thus $B_i\cdot\widehat{\Gamma}=0$ and $R_i'=d_i$.
    If $\varrho_i(y)=o_i$, then $\varrho(y)\notin D_i$ by \eqref{loss:one} and
    $$\varrho^{-1}(D_i)\cap\varrho_i^{-1}(o_i)=B_i.$$
    By counting zeros for $\varrho^*D_i$ and $R_i$ as in Step~2 of the proof of Proposition~\ref{disc:index}, we have $d_i,R_i'\geq0$.
    Hence $R_i'=d_i$ for $i\in I_-$ and $R_i'\geq0$ for $i\in I\setminus I_-$.

    Since $\sum_i\epsilon_iR_i'=L_A-L_*\leq0$ by \eqref{eq:loss area},
    $$0\leq\sum_{i\in I\setminus I_-}R_i'\leq\sqrt{\epsilon_0}(d_--R_0')\leq\sqrt{\epsilon_0}(d_-+4CL_*)<1.$$
    By integrality and \eqref{eq:loss div}, for $i\in I$ and $1\leq k\leq N_i$,
    $$R_i'=\min\{d_i,0\},\qquad B_i\cdot\widehat{\Gamma}=-I_{i,k}\cdot\widehat{\Gamma}=\max\{d_i,0\}.$$
    Since $R_i',R_i'-d_i\in(-r,0]$, by \eqref{eq:disc age} and \eqref{loss:canonical}, the contribution of the $i$-th factor to $J$ is
    $$-\gamma_i(d_i-R_i')-\left(1-\frac1r\right)R_i'-\frac{R_i'}r+\frac{N_i}{r}(d_i-R_i')=-R_i'.$$
    Hence,
    $$1=J=d_K+\left\lceil R_0'/r\right\rceil+d_-\geq d_K+d_-.$$

    \medskip
    \textbf{Step 4. Rounding.}

    By \eqref{eq:loss prime}, \eqref{eq:loss round} and \eqref{eq:loss num}, we have
    $$\frac{1}{m}\sum_{j=0}^{m-1}\left(d_K+(P^{(j)}-\pi^*L_j)\cdot\Gamma_{\widetilde{X}}^{(0)}\right)=-\{\theta'\}\cdot\Gamma_{\widetilde{X}}^{(0)}>\frac{\delta}{4}w.$$
    Choose $j$ such that
    $$b:=d_K+(P^{(j)}-\pi^*L_j)\cdot\Gamma_{\widetilde{X}}^{(0)}>\frac{\delta}{4}w.$$
    Put
    $$z_i:=\begin{cases}
        \lceil x_{ji}-a_{ji}\rceil,&d_i\geq0,\\
        \lfloor x_{ji}-a_{ji}\rfloor,&d_i<0,
    \end{cases}\qquad
    b':=d_K+\left(\sum_{i=1}^l z_iD_i-\pi^*L_j\right)\cdot\Gamma_{\widetilde{X}}^{(0)}.$$
    Then $b'\in\mathbb{Z}$ and $b'-b=\sum_{i=1}^l(z_i-x_{ji}+a_{ji})d_i\geq0$.
    By \eqref{eq:loss round}, it is easy to see that
    $$0\leq C_{\tau}(x_{ji}-z_i)+a_{ji}\leq C_{\tau}.$$

    Thus by Step~3 and \eqref{ineq:loss epsilon},
    \begin{align*}
        C_{\tau}b'+b&\leq(1+C_{\tau})\left(d_K+(D^{(j)}-\pi^*L_j)\cdot\Gamma_{\widetilde{X}}^{(0)}\right)+C_{\tau}d_-             \\
        &\leq C_{\tau}(d_K+d_-)+d_K+(1+C_{\tau})\varepsilon w            \\
        &\leq C_{\tau}+\frac{\delta}{4}w<C_{\tau}+b.
    \end{align*}
    Hence $0<b\leq b'<1$, a contradiction.
\end{proof}
Now we prove  Proposition~\ref{prop:loss}.
\begin{proof}[Proof of Proposition~\ref{prop:loss}]
    Choose $\tau,C_{\tau},\varepsilon$ as in Lemma~\ref{lemma:loss local} and \eqref{ineq:loss epsilon}.
    Take $\pi$ and $P$ as in \eqref{eq:loss res} and \eqref{eq:loss round}.
    Let $F_{\mathrm{exc}}$ be an effective $\pi$-exceptional divisor such that $-F_{\mathrm{exc}}$ is $\pi$-ample.
    Let $h_{F_{\mathrm{exc}}}^\sm$ be a smooth Hermitian metric on $\mathcal{O}_{\widetilde{X}}(F_{\mathrm{exc}})$ such that for $C>0$ sufficiently large,
    $$\omega_{\widetilde{X}}:=C\pi^*\omega-\frac{\sqrt{-1}}{2\pi}\Theta_{F_{\mathrm{exc}},h_{F_{\mathrm{exc}}}^\sm}$$
    is a K\"ahler form and $u_{F_{\mathrm{exc}}}=\log|s_{F_{\mathrm{exc}}}|_{h_{F_{\mathrm{exc}}}^\sm}^2\leq0$ on a neighborhood of $\pi^{-1}(\overline{X(b_1)})$.
    Since $S\not\subset\supp F_{\mathrm{exc}}$, we may choose $\eta>0$ satisfying
    $$C\eta<\frac{\delta}{4},\qquad \eta\int_S(-u_{F_{\mathrm{exc}}}|_S)(\pi|_S)^*\omega_0^n\leq\delta.$$

    On $\pi^{-1}(X(b_1))$, Lemmas~\ref{lemma:poletsky} and~\ref{lemma:loss global} give
    $$u_{\widetilde{X}}:=P_{\theta'+\frac{\delta}{4}\pi^*\omega+\eta\omega_{\widetilde{X}}}(0),\qquad u_{\widetilde{X}}|_S\geq\chi'-C_\delta.$$
    In particular, $u_{\widetilde{X}}\not\equiv-\infty$ since $\chi'\not\equiv-\infty$.
    Put $Z_\pi:=\pi(\operatorname{Exc}(\pi))\cap X(b_1)$.
    On $X(b_1)\setminus Z_\pi$ and
    $X_0\setminus Z_\pi$, respectively, define
    \begin{align*}
        w_\delta\circ\pi=u_{\widetilde{X}}-u_E+u_{P/m}+\eta u_{F_{\mathrm{exc}}},\qquad
        \zeta_\delta\circ(\pi|_S)&=\chi\circ(\pi|_S)+\eta u_{F_{\mathrm{exc}}}|_S.
    \end{align*}
    Since $E$ and $F_{\mathrm{exc}}$ are $\pi$-exceptional, on $\pi^{-1}(X(b_1)\setminus Z_\pi)$ we have
    \begin{align*}
        \pi^*(\alpha^-+dd^cw_\delta)=\theta'+\frac{\delta}{4}\pi^*\omega+\eta\omega_{\widetilde{X}}+dd^cu_{\widetilde{X}}+\left(\frac{\delta}{4}-C\eta\right)\pi^*\omega+[P/m]\geq0.
    \end{align*}
    Since $\codim_{X(b_1)}Z_\pi\geq2$, $w_\delta$ extends to an $\alpha^-$-psh function on $X(b_1)$.
    In particular, we have $\sup_{X(b_0)}w_\delta<+\infty$.

    By \eqref{eq:integrability}, on $S$, we have
    \begin{align*}
        &(\pi|_S)^*\alpha^-_0+dd^c\left(\chi\circ(\pi|_S)+\eta u_{F_{\mathrm{exc}}}|_S\right)   \\
        &=\frac1m[(\pi|_S)^*\divisor(s)]+(\frac{\delta}{2}-C\eta)(\pi|_S)^*\omega_0+\eta\omega_{\widetilde X}|_S+\eta[F_{\mathrm{exc}}|_S]\geq0.
    \end{align*}
    Since $\zeta_\delta\leq\chi$ on $X_0\setminus Z_\pi$,
    $\zeta_\delta$ extends across $Z_\pi\cap X_0$
    as an $\alpha^-_0$-psh function.

    By \eqref{eq:loss prime} and $u_{\widetilde{X}}|_S\geq\chi'-C_\delta$, we have
    $$w_\delta|_{X_0}\geq\zeta_\delta-C_\delta,\qquad \zeta_\delta\leq\chi,\qquad \zeta_\delta\circ(\pi|_S)=\chi\circ(\pi|_S)+\eta u_{F_{\mathrm{exc}}}|_S.$$
    Thus for $D_\delta:=\frac{1}{m}(\pi|_S)^*\divisor(s)+\eta F_{\mathrm{exc}}|_S$, we have
    $$\zeta_\delta\circ(\pi|_S)=u_{D_\delta}+\widetilde{\zeta}_{\delta,\sm}, \qquad \widetilde{\zeta}_{\delta,\sm}\in C^\infty(S).$$
    Finally,
    $$\int_{X_0}|\zeta_\delta-\chi|\omega_0^n=\eta\int_S(-u_{F_{\mathrm{exc}}}|_S)(\pi|_S)^*\omega_0^n\leq\delta.$$
    This completes the proof of Proposition~\ref{prop:loss}.
\end{proof}

\bigskip

\bigskip

\section{Comparison of the Monge-Amp\`ere masses on the fibers}
\label{Section:Comparison of the Monge-Ampere masses}

Let the notations be as in \eqref{eq:mass}. Set $\alpha=\theta+\delta\omega$
$(0<\delta\leq1)$, $\alpha_t=\alpha|_{X_t}$. The aim of this section is to prove the following result.

\begin{proposition}\label{prop:mass}
Let $a_0,a\in(0,1)$, $a_0<a$, and $u,w\in\PSH( X(a),\alpha)$.
Assume that $u$ and $w$ are well defined on $ X_0$. If $\alpha+dd^cw\geq c_0\omega$ for some $c_0>0$, then for almost every $t\in\Delta_a$,
\begin{equation}\label{eq:generic}
M_t(\alpha,u)\leq M_0(\alpha,V_{\alpha,a_0}).
\end{equation}
\end{proposition}

We will follow the arguments in \cite{WN24}.

\subsection{Reduction to analytic singularities}

Fix $a_1\in(a_0,a)$ and $\sigma\in(0,1)$. Let
$$u_\sigma:=(1-\sigma)u+\sigma w,
\qquad\varepsilon:=\frac{\sigma c_0}{2},
\qquad\gamma:=\alpha-\varepsilon\omega.$$
Since $\alpha+dd^cu_\sigma\geq2\varepsilon\omega$, we apply
Lemma \ref{lemma:Demailly's regularization} to $u_\sigma$ and then obtain a $\gamma$-psh function $\psi$ defined on a neighborhood of $\overline{ X(a_1)}$ with analytic
singularities satisfying $u_\sigma\leq\psi+O(1)$.
In particular, $ X_0$ is not contained in $$Z_\psi:=\{\psi=-\infty\}.$$
Moreover, on a log resolution $\pi_\psi$ as in Lemma \ref{lemma:Demailly's regularization}, write
$$\psi\circ\pi_\psi=u_{E_\psi}+\widetilde{\psi}_\sm\qquad\text{and}\qquad
\pi_\psi^*(\gamma+dd^c\psi)=[E_\psi]+\beta,$$
where $E_\psi$ is an effective $\mathbb{Q}$-divisor,
$\widetilde{\psi}_\sm$ is a smooth function and $\beta$ is a smooth closed semi-positive $(1,1)$-form.

Since $\gamma+dd^cu_\sigma\geq(1-\sigma)(\alpha+dd^cu)$, it follows from Proposition \ref{prop:non-pluripolar products} and
Lemma \ref{lemma:mass comparison} (1) that, for almost every
$t\in\Delta_{a_1}$,
\begin{equation}\label{eq:regularmass}
(1-\sigma)^nM_t(\alpha,u)\leq M_t(\gamma,u_\sigma)\leq M,
\end{equation}
where $M:=M_t(\gamma,\psi)$ is independent of $t$ almost everywhere.
Indeed, since $(p\circ\pi_\psi)_*\beta^n$ is a closed current of degree zero and the fiber $(p\circ\pi_\psi)^{-1}(t)$ is smooth for almost every $t$, it follows from Fubini's theorem and
Proposition \ref{prop:non-pluripolar products} that
$$M_t(\gamma,\psi)=\int_{(p\circ\pi_\psi)^{-1}(t)}\beta^n$$
is constant for almost every $t$.

\subsection{The change of the Monge-Amp\`ere mass}

Let
$$q:=p/a_1:X(a_1)\rightarrow\Delta,\qquad\gamma_v:=\gamma+dd^cv.$$
We will use the same notation for a function or a form on $\Delta$ and its pullback by $q$. Take $d\in(a_0/a_1,1)$ and assume that $\psi\leq0$
on $ X(a_1)$. Let
$$V_d:=\Big(\sup\big\{\varphi\in\PSH( X(a_1),\gamma)
~\big|~\varphi\leq\psi\text{ on the set }\{d<|q|<1\}\big\}\Big)^*.$$
Then $V_d\geq\psi$ on $ X(a_1)$ and the equality holds on $\{d<|q|<1\}$.

Let $\varrho$ be a function in $C_c^\infty(-1,1)$ satisfying
$$\varrho\geq 0,\qquad\varrho(-x)=\varrho(x),
\qquad\int_{-\infty}^{+\infty}\varrho(x)\,dx=1.$$
Let $H$ be the convolution of $\max\{x,0\}$ with $\varrho$. Let
$$g:=\log|q|^2\quad\text{ and }\quad g_r:=H(g+r)-r\quad(r>1).$$
Then $g_r$ are smooth psh functions decreasing to $g$ as $r\rightarrow+\infty$, and $dd^cg_r$
has mass 1 on $\Delta$ with support contained in $\{|g+r|\leq1\}$.

Let $C>\sup_{ X(a_1)}V_d$ and $\ell>0$ be fixed. For $r$ which is large enough, let
$$P_r:=\Big(\sup\big\{\varphi\in\PSH( X(a_1),\gamma)~\big|~\varphi\leq C+\ell g_r~\text{ on }~ X(a_1),~\varphi\leq\psi+\ell g~\text{ on }~\{d<|q|<1\}\big\}\Big)^*.$$
Then we get
\begin{equation}\label{eq:sandwich}
V_d+\ell g_r\leq P_r\leq V_d,\qquad P_r=\psi+\ell g~\text{ on }~\{d<|q|<1\},\qquad P_r\downarrow V_d+\ell g\quad(r\rightarrow +\infty).
\end{equation}

\begin{lemma}\label{lem:change}
Let $\eta\leq 1$ be a smooth nonnegative function with compact support contained in $\Delta_d$ and $\eta=1$ near $0$. Then
$$\lim_{r\rightarrow+\infty}\int_{ X(a_1)}\eta
\big(\langle\gamma_{P_r}^{n+1}\rangle-\langle\gamma_{V_d}^{n+1}\rangle\big)
=(n+1)\ell M.$$
\end{lemma}

\begin{proof}
At first, we show that all the mixed products of $\gamma_{P_r}$ and $\gamma_{V_d}$ on $ X(a_1)\setminus Z_\psi$ have locally finite mass across $Z_\psi$.

Let $A$ be a positive number such that $A\omega-\gamma\geq\omega$. Set
$$\phi=(P_r+V_d)/2\quad\text{ and }\quad \phi_j=H(\phi+j)-j.$$
Then we have $\phi_j$ is bounded and $A\omega$-psh. For $d'\in (d,1)$, take $\eta_{d'}\in C_c^\infty(\Delta)$ such that $\eta_{d'}\geq0$ and $\rho=1$ on a neighborhood of $\overline{\Delta_{d'}}$. It follows from  Stokes' formula that
$$\int_{X(a_1)}\eta_{d'} \big((A\omega+dd^c\phi_j)^{n+1}-(A\omega)^{n+1}\big)=-\int_{X(a_1)} d\eta_{d'}\wedge d^c\phi_j\wedge \sum^{n}_{i=0}(A\omega+dd^c\phi_j)^i\wedge (A\omega)^{n-i}.$$
We have
$$\phi\circ\pi_\psi=u_{E_\psi}+\widetilde{\psi}_\sm
+\frac{\ell\, g\circ\pi_\psi}{2}\quad\text{on}\quad \pi_\psi^{-1}(\supp d\eta_{d'}).$$

Off $\supp E_\psi$, the coefficients of $dd^c(\phi\circ\pi_\psi)$ are
bounded, and the coefficients of $d^c(\phi\circ\pi_\psi)$ are
$O(1+\sum_i|z_i|^{-1})$ in divisor coordinates.
Since the term $H''(\phi+j)d\phi\wedge d^c\phi$ in $dd^c\phi_j$
vanishes when wedged with $d^c\phi_j=H'(\phi+j)d^c\phi$,
the pullback of the integrand on the right is bounded in
absolute value by $C'(1+\sum_i|z_i|^{-1})$ times a smooth
volume form (independent of $j$). Hence we get
$$\int_{\{|q|<d'\}}(A\omega+dd^c\phi_j)^{n+1}\leq C_{d'},$$
where $C_{d'}$ is a constant independent of $j$.
Since $\phi_j=\phi$ on compact subsets off $Z_\psi$ when $j$ is sufficiently large. Hence
$$\int_{\{|q|<d'\}\setminus Z_\psi}(A\omega+dd^c\phi)^{n+1}\leq C_{d'}.$$
Then the desired local finiteness
of all the mixed products across $Z_\psi$ follows from $A\omega+dd^c\phi=(\gamma_{P_r}+\gamma_{V_d})/2+A\omega$
and the arbitrariness of $d'$.
By \cite{EM84}, these mixed products extend by zero across
$Z_\psi$ as closed positive currents.

Let $S_r:=\sum_{i=0}^n\langle\gamma_{P_r}^i\wedge\gamma_{V_d}^{n-i}\rangle$.
We will prove that
\begin{equation}\label{eq:difference}
\langle\gamma_{P_r}^{n+1}\rangle-\langle\gamma_{V_d}^{n+1}\rangle
=dd^c\big((P_r-V_d)S_r\big).
\end{equation}

Off $Z_\psi$, \eqref{eq:difference} follows from \cite{BT82}. To extend \eqref{eq:difference} across $Z_\psi$, we write locally $$Z_\psi=\{f_1=\cdots=f_l=0\}$$
and we can assume that $\rho_{Z_\psi}:=\log\sum_i|f_i|^2\leq0$.
Let $\rho_{Z_\psi,j}:=H(1+\rho_{Z_\psi}/j)-1$. Then we have $-1\leq \rho_{Z_\psi,j}\leq0$, $\rho_{Z_\psi,j}=-1$ near $Z_\psi$ and $\rho_{Z_\psi,j}\rightarrow0$ off $Z_\psi$.
By $dd^c\rho_{Z_\psi,j}\geq0$, we have weakly
$$dd^c\rho_{Z_\psi,j}\wedge S_r=dd^c(\rho_{Z_\psi,j}S_r)\longrightarrow0,$$
$$2d\rho_{Z_\psi,j}\wedge d^c\rho_{Z_\psi,j}\wedge S_r
=dd^c(\rho_{Z_\psi,j}^2S_r)-2\rho_{Z_\psi,j}dd^c\rho_{Z_\psi,j}\wedge S_r\longrightarrow0.$$
By using $|P_r-V_d|\leq\ell r$ and the Cauchy-Schwarz inequality, and applying the identity off $Z_\psi$
to a test function multiplied by $1+\rho_{Z_\psi,j}$,
we get \eqref{eq:difference}.

By the closedness of $S_r$ and $\langle\gamma_{V_d}^n\rangle$,
their pushforwards by $q$ are closed currents of degree zero
on $\Delta$ and thus are constant.
it follows from \eqref{eq:sandwich} and the pluriharmonicity of $g$ that $\gamma_{P_r}=\gamma_{V_d}=\gamma_\psi$ on $\{d<|q|<1\}$.
Since $M_t(\gamma,\psi)=M$ for almost every $t\in\Delta_{a_1}$ as proved above, we get
$$q_*S_r=(n+1)M\quad\text{ and }\quad q_*\langle\gamma_{V_d}^n\rangle=M.$$

By using the monotone convergence theorem
\cite[Theorem~2.4]{BT82}, we obtain that
for any nonnegative smooth $(1,1)$-form $\xi$ which is compactly supported in $\Delta\setminus\{0\}$,
$$(V_d-P_r)S_r\wedge\xi\longrightarrow-(n+1)\ell g\langle\gamma_{V_d}^n\rangle\wedge\xi\quad\text{locally off}\quad Z_\psi\cup X_0.$$

$0\leq V_d-P_r\leq-\ell g$ implies that the total mass on the left is bounded above by $-(n+1)\ell M\int_\Delta g\,\xi$, which is
exactly the total mass of the limit off $Z_\psi\cup X_0$.
Hence the total masses converge by lower semi-continuity.

Since $dd^c\eta$ can be written as a difference of two such forms, we have
$$\lim_{r\rightarrow +\infty} \int_{X(a_1)}(P_r-V_d)S_r\wedge dd^c\eta=(n+1)\ell  M\int_\Delta g\,dd^c\eta=(n+1)\ell M.$$
Then \eqref{eq:difference} implies the conclusion.
\end{proof}

\subsection{The contact sets}

We will denote $\one_{\{\rho\geq0\}}\beta^k$ simply by $\rho_+^k$ for a smooth real $(1,1)$-form $\rho$ on a $k$-dimensional complex manifold.
Let $F_r:=\{P_r=C+\ell g_r\}$ on $\{|q|<d\}$.
Then we have
\begin{equation}\label{eq:contact}
\langle\gamma_{P_r}^{n+1}\rangle\leq\one_{F_r}\big(\gamma_+^{n+1}+
(n+1)\ell\,dd^c g_r\wedge(\gamma_t)_+^n\big),
\end{equation}
where $\gamma_t:=\gamma|_{X_t}$ and $t=p(x)=a_1q(x)$ at $x$.

Indeed, off $Z_\psi$, locally we can find a smooth function $h$ such that $\gamma=dd^c\rho$. Let
$$b:=P_r+\rho,\qquad B:=C+\ell g_r+\rho.$$
Then $b$ is psh and locally bounded, $B$ is smooth, and we have $b\leq B$ (see the definition of $P_r$ before Lemma \ref{lem:change}). At a point where $b<B$, we take a
small ball $\mathbb{B}\Subset\{|q|<d\}\setminus Z_\psi$ such that $\sup_{\overline{\mathbb{B}}} b<\inf_{\overline{\mathbb{B}}} B$.

By using \cite[Proposition~9.1]{BT82}, we obtain a locally
bounded psh function $\widetilde{b}\geq b$ satisfying
$(dd^c\widetilde{b})^{n+1}=0$ on $\mathbb{B}$ and $\widetilde{b}=b$ outside $\mathbb{B}$. Hence $\widetilde{b}\leq B$ on $\mathbb{B}$ by the maximum principle. Then replacing $P_r$ by $\widetilde{b}-\rho$ on $\mathbb{B}$ preserves both inequalities in the definition of $P_r$. Hence we get $\widetilde{b}=b$ by the definition of $P_r$. Therefore $(dd^cb)^{n+1}=0$ on $\mathbb{B}$.

At every point $x\in\{b=B\}$, we have $dd^cB(x)\geq0$
by applying the submean inequality to $b$ on complex lines. Furthermore, we have
$$\one_{\{b=B\}}(dd^cb)^{n+1} \leq \one_{\{b=B\}}(dd^cB)^{n+1}.$$
Indeed, if $B$ is psh, let
$b_j:=\max\{b,B-1/j\}$.
By plurifine locality, $\{b=B\}\subseteq\{b>B-1/j\}$ implies that
$$\one_{\{b=B\}}(dd^cb)^{n+1}
=\one_{\{b=B\}}(dd^cb_j)^{n+1}\leq(dd^cb_j)^{n+1}.$$
Since $b_j\to B$ uniformly, passing to the limit and restricting to $\{b=B\}$ gives
the desired inequality. if $B$ is not psh, apply the preceding argument to $b+\kappa|z|^2$ and $B+\kappa|z|^2$ ($\kappa>0$) on the open set
where $B+\kappa|z|^2$ is strictly psh, which contains
$\{b=B\}$, and then let $\kappa\downarrow0$.

Since $g_r$ is pulled back from the base, we get
$\gamma_t\geq0$ on $F_r$. This implies that $\gamma$ has at most one negative eigenvalue there, and hence $\gamma^{n+1}\leq\gamma_+^{n+1}$.
By $(dd^cg_r)^2=0$, expanding $(\gamma+\ell dd^cg_r)^{n+1}$, we get \eqref{eq:contact}.

Put $W_0=P_{\alpha_0}[V_{\alpha,a_0}|_{X_0}]$ (see Section \ref{Section:Preliminary} for the definitions).
$V_{\alpha,a_0}$ dominates a translate of $w$ implies that $V_{\alpha,a_0}|_{X_0}$ is well defined. Furthermore, $\alpha_0+dd^c(w|_{X_0})\geq c_0\omega_0$ implies that $\{\alpha_0\}$ is big.
If $\varphi\in\PSH(X(a_0),\alpha)$ is bounded from above
and $\varphi|_{X_0}\leq0$, then we have $\varphi|_{X_0}\leq W_0$.
Indeed, we have $\varphi|_{X_0}\preccurlyeq V_{\alpha,a_0}|_{X_0}$ by subtracting $\sup_{X(a_0)}v$.

\begin{lemma}\label{lemma:contact}
Let $U_i$ be finitely many product charts with coordinates
$(x,q)$ along $X_0$. Let $U_i'\Subset U_i$ be smaller
product charts satisfying $X_0\subset\bigcup_i U_i'$.
For every compact subset $K\subset X_0\setminus Z_\psi$ and
every $\eta'>0$, there exist $\ell>0$ and $r_0>0$ such
that for every $r\geq r_0$ and every $i$, if $(x,q)\in F_r\cap U_i'$ satisfies
$$|g(x,q)+r|\leq1\quad\text{ and }\quad (x,0)\in K,$$
then $W_0(x,0)\geq-\eta'$.
\end{lemma}

\begin{proof}
Take $U_i'\Subset \widetilde{U}_i$ with $U_i'$ the smaller
charts. Complete the covering of $\overline{ X(a_0)}$
by adding charts which are disjoint from $ X_0$. Write $\gamma=dd^c\rho_i$ on $U_i$. Let $\widetilde{P}_r:=P_r+\ell r-C$. Then $$\widetilde{P}_r\leq\ell H(g+r),\qquad \widetilde{P}_r|_{ X_0}\geq V_d|_{ X_0}-C.$$
For $c>0$ and $A_1>1$ which will be chosen later, set
$R_r=A_1e^{-r/2}$. For sufficiently large $r$, on $\widetilde{U}_i$, we  define
$$v_{i,r}(z)=\inf_{0<b<1}\left\{\sup_{|\xi|\leq bR_r}(\widetilde{P}_r+\rho_i)(z+\xi)-c\log b\right\}-\rho_i(z).$$
Then we have $v_{i,r}\geq \widetilde{P}_r$ and $v_{i,r}$ is $\gamma$-psh. Indeed, the function $\sup_{|\xi|\leq R_r}(\widetilde{P}_r+\rho_i)(z+e^\zeta\xi)-c\Re\zeta$
is psh in $(z,\zeta)$ for $\Re\zeta<0$ and it is independent of
$\operatorname{Im}\zeta$. Then $v_{i,r}+\rho_i$ is psh by Kiselman's minimum principle \cite{Kis78}.

On $\widetilde{U}_i\cap\widetilde{U}_j'$, comparing the balls of radii $bR_r/C_0$
and $bR_r$ in the respective charts and using the smoothness
of $\rho_i$ and $\rho_j$, we get that for some uniform $C_0>1$,
$$v_{i,r}\leq v_{j,r}+c\log C_0+O(R_r).$$
Take smooth functions $0\leq b_i\leq1$ on $\widetilde{U}_i$ which is equal to zero on $U_i'$ and equal to 1 near $\partial \widetilde{U}_i$.
For a constant $C_2>0$ which is sufficiently large, let
$$v_r(z)=\max_{\{i:\,z\in \widetilde{U}_i\}} \{v_{i,r}(z)-C_2(c+R_r)b_i(z)\}.$$
The preceding estimate implies that near $\partial \widetilde{U}_i$ the $i$-th term is dominated by $v_j$ for some $j$ with $z\in U_j'$. Hence $v_r$ is well defined and bounded from above on $X(a_0)$, and there exists a uniform constant $C_3>0$ satisfying
$$\gamma + dd^cv_r \geq -C_3(c+R_r) \omega.$$

For $|\xi|\leq bR_r$ and $z=(x,0)\in\widetilde{U}_i$, we have
$$g(z+\xi)+r\leq \log R_r^2+r =2\log A_1.$$
By $\widetilde{P}_r\leq\ell H(g+r)$, letting $b\uparrow1$ in the
definition of $v_{i,r}$, we get
$$v_r|_{X_0}\leq \ell H(2\log A_1)+O(R_r).$$

Choose $c>0$ satisfying $C_3c<\varepsilon/2$, and $C_1>0$
satisfying $V_d-C\geq-C_1$ on $K$.
Fix $A_1>\exp(1+C_1/c)$ and choose $\ell>0$ such that $\ell H(2\log A_1)<\eta'/2$. Let $(x,q)\in F_r\cap U_i'$ satisfy the assumptions in Lemma~\ref{lemma:contact}. Then we have
$$|q|\leq e^{(1-r)/2}\quad\text{and}\quad \widetilde{P}_r(x,q)=\ell H(g+r)\geq0.$$
Then we estimate $v_{i,r}(x,0)$ by considering two cases.

When $b\geq e^{-C_1/c}$, we have
$$ bR_r\geq e^{-C_1/c}A_1 e^{-r/2}>|q|.$$
Then the ball centered at $(x,0)$ of radius $bR_r$ contains
$(x,q)$. Evaluating the supremum at $(x,q)$ and using the
smoothness of $\rho_i$ yield that
$$\sup_{|\xi|\leq bR_r} (\widetilde{P}_r+\rho_i)((x,0)+\xi) -c\log b-\rho_i(x,0)\geq-O(R_r).$$
When $b<e^{-C_1/c}$, taking $\xi=0$ yields
$$\widetilde{P}_r(x,0)-c\log b\geq -C_1-c\log b>0.$$
Taking the infimum over $b$ and using $b_i(x,0)=0$ yield that
$$v_r(x,0)\geq v_{i,r}(x,0)\geq -O(R_r).$$

Since $\gamma=\alpha-\varepsilon\omega$ and $R_r\to0$,
for all $r$ which is sufficiently large, we have
$$\alpha+dd^cv_r\geq(\varepsilon-C_3(c+R_r))\omega\geq0.$$
Applying the defining property of $W_0$ to $v_r-\sup_{X_0}v_r$, for all sufficiently large $r$, we get
$$W_0(x,0)\geq v_r(x,0)-\sup_{X_0}v_r \geq-\ell H(2\log A_1)-O(R_r)\geq-\eta'.$$
\end{proof}

\begin{proof}[Proof of Proposition \ref{prop:mass}]
Fix a compact set $K\subset X_0\setminus Z_\psi$ and $\eta'>0$,
and choose $\ell>0$ as in Lemma \ref{lemma:contact}.
Let us take a smooth partition of unity $\{\chi_i\}$ on a neighborhood of $X_0$ subordinate to smaller product charts $U_i'$. Since $\supp dd^cg_r\subset\{|g+r|\leq1\}$, by Lemma \ref{lemma:contact}, we know that for all sufficiently large $r$, the projections of $F_r\cap\supp dd^cg_r$ onto $X_0$ in these charts are contained in
$$E_{K,\eta'}:=(X_0\setminus K)\cup \{W_0\geq-\eta'\}.$$

In every product chart, the density $\chi_i(\gamma_t)_+^n$
converges uniformly to $\chi_i|_{X_0}(\gamma_0)_+^n$ as $t=a_1q\rightarrow 0$. The property that $dd^cg_r$ is the pullback of a probability measure on $\Delta$ whose support shrinks to the origin implies that
$$\varlimsup_{r\to+\infty}\int_{F_r}dd^cg_r\wedge(\gamma_t)_+^n
\leq \int_{E_{K,\eta'}}(\gamma_0)_+^n.$$
Therefore, Lemma \ref{lem:change} and \eqref{eq:contact} imply that
$$(n+1)\ell M\leq \int_{X(a_1)}\eta\,\gamma_+^{n+1} +(n+1)\ell \int_{E_{K,\eta'}}(\gamma_0)_+^n.$$
Shrinking the support of $\eta$ to the origin and dividing
by $(n+1)\ell N$ yield that
$$M\leq \int_{E_{K,\eta'}}(\gamma_0)_+^n.$$

Since $W_0\leq0$ and $X_0\cap Z_\psi$ has measure zero, exhausting $X_0\setminus Z_\psi$ by compact subsets $K$ and letting
$\eta'\downarrow0$ yield that
$$M\leq \int_{\{W_0=0\}}(\gamma_0)_+^n.$$

As $\gamma_0\leq\alpha_0$ and $\alpha_0\geq0$ on $\{W_0=0\}$,
Lemma~\ref{lemma:mass comparison} (2) implies that
$$M\leq\int_{\{W_0=0\}}(\gamma_0)_+^n\leq
\int_{\{W_0=0\}}\alpha_0^n=\int_{X_0}
\langle(\alpha_0+dd^cW_0)^n\rangle=M_0(\alpha,V_{\alpha,a_0}).$$
Finally, we get \eqref{eq:generic} by letting $\sigma\downarrow0$ and $a_1\uparrow a$ along sequences in \eqref{eq:regularmass}.
\end{proof}

\bigskip

\bigskip

\section{A uniform estimate for the extension}
\label{Section:A uniform estimate for the extension}

We use the notation in Proposition~\ref{prop:loss} and choose $b_0$ so that $v\leq0$ on $X(b_0)$.
Fix $0<R<b_0$ and put
$$\alpha:=\theta+\delta\omega,\quad \alpha_t:=\alpha|_{X_t},\quad d\sigma:=\frac{1}{\pi}d\lambda_t=\frac{i}{2\pi}dt\wedge d\bar{t} \quad\text{and}\quad d\nu:=(n+1)\omega^n\wedge p^*d\sigma.$$

\begin{proposition}\label{prop:det}
    Let $\Phi$ be an $\alpha$-psh function on a neighborhood of $\overline{X(R)}$ such that $\Phi|_{X_0}$ has analytic singularities and $\zeta_\delta\preccurlyeq\Phi|_{X_0}$.
    Then there exists $U\in\PSH(X(R),\alpha)$ such that
    \begin{equation}\label{ineq:det conclusion}
        U|_{X_0}\geq\zeta_\delta-C\quad\text{and}\quad (T_{\mathrm{ac}})^{n+1}\geq M_0(\alpha,\Phi)e^U d\nu\quad\text{a.e.},
    \end{equation}
    where $T:=\alpha_U=\alpha+dd^cU$ and $C>0$ is independent of $\delta$, $R$ and $\Phi$.

    Moreover, if $0<a<b<R$ and
    \begin{equation}\label{ineq:det vertical}
        \int_{p^{-1}(\{a<|t|<b\})}(T_{\mathrm{ac}})^n\wedge p^*d\sigma \leq C_*M_0(\alpha,\Phi),
    \end{equation}
    then $\sup_{X(b')}U\leq C_{b'}$ for every $0<b'<b$, where $C_{b'}$ depends only on $a$, $b$, $b'$, $C_*$.
\end{proposition}

\subsection{A uniform estimate on the central fiber}

With the notation of Proposition~\ref{prop:det}, put
$$P:=P_{\alpha_0}[\Phi|_{X_0}]\quad\text{and}\quad
\mathcal{M}(u):=\langle(\alpha_0+dd^cu)^n\rangle \quad\text{for }u\in\PSH(X_0,\alpha_0).$$
Since $\alpha_0+dd^c\zeta_\delta\geq\frac{\delta}{2}\omega_0$, the class $\{\alpha_0\}$ is big.
By Lemma~\ref{lemma:mass comparison}~(3), we have
$P=\Phi|_{X_0}+O(1)$ and $P_{\alpha_0}[P]=P$.
By Lemma~\ref{lemma:mass comparison}~(1) and Proposition~\ref{prop:non-pluripolar products}~(1) and~(2), we obtain
$$\int_{X_0}\mathcal{M}(P)=M_0(\alpha,\Phi)\geq\int_{X_0}\mathcal{M}(\zeta_\delta)\geq\left(\frac{\delta}{2}\right)^n>0.$$
Moreover, $\zeta_\delta\leq P$ since $\zeta_\delta\leq0$ and $\zeta_\delta\preccurlyeq\Phi|_{X_0}$.

\begin{lemma}\label{lemma:det kol}
    Let $d\nu_0=F\omega_0^n$ be a probability measure on $X_0$, where $0\leq F\in L^r(X_0,\omega_0^n)$ for some $r>1$.
    Then there exists $\psi\in\PSH(X_0,\alpha_0)$ such that
    $$\mathcal{M}(\psi)=M_0(\alpha,\Phi)d\nu_0,\qquad \sup_{X_0}\psi=0 \quad\text{and}\quad P-C\leq\psi\leq P,$$
    where $C$ depends only on $\omega_0$, an upper bound $\alpha_0\leq A\omega_0$, $r$ and $\|F\|_{L^r}$.
\end{lemma}
\begin{proof}
    By \cite[Theorem~1.1(i)]{DDL25}, there exists $\psi=P+O(1)$ such that $\mathcal{M}(\psi)=M_0(\alpha,\Phi)d\nu_0$ and $\sup_{X_0}\psi=0$.
    By the definition of $P$, we have $\psi\leq P$.
    Since $\alpha_0\leq A\omega_0$, by Lemma~\ref{lemma:skoda integrability}, there exists a uniform constant $C_0>0$ such that for all $u\in\PSH(X_0,\alpha_0)$ with $\sup_{X_0}u=0$,
    \begin{equation}\label{ineq:det skoda}
        \int_{X_0}|u|^{2n}d\nu_0\leq C_0.
    \end{equation}
    For $\ell>0$, put $E_\ell:=\{\psi<P-\ell\}$.
    Since $P\leq0$, we have $\nu_0(E_\ell)\leq\nu_0\{\psi<-\ell\}\leq C_0\ell^{-2n}$.
    Assume that $0<\nu_0(E_\ell)\leq1/2$.
    By \cite[Theorem~1.1(i)]{DDL25} again, we obtain $\psi_\ell=P+O(1)$ such that
    $$\sup_{X_0}\psi_\ell=0\quad\text{and}\quad
    \mathcal{M}(\psi_\ell)=\frac{M_0(\alpha,\Phi)}{\nu_0(E_\ell)}\one_{E_\ell}d\nu_0.$$
    Put
    $\varepsilon_\ell:=(2\nu_0(E_\ell))^{1/n}$ and $w_\ell:=(1-\varepsilon_\ell)P+\varepsilon_\ell\psi_\ell-\ell$.
    Since $\psi_\ell\leq P$, we have $\{\psi<w_\ell\}\subset E_\ell$.
    By Proposition~\ref{prop:non-pluripolar products}~(1) and~(2),
    $$\mathcal{M}(w_\ell)\geq\varepsilon_\ell^n\mathcal{M}(\psi_\ell)=2\one_{E_\ell}\mathcal{M}(\psi).$$
    Since $\psi$ and $w_\ell$ have the same singularity type as $P$, the comparison principle \cite[Corollary~3.2]{DDL25} implies that
    $$2\int_{\{\psi<w_\ell\}}\mathcal{M}(\psi)\leq\int_{\{\psi<w_\ell\}}\mathcal{M}(w_\ell)\leq\int_{\{\psi<w_\ell\}}\mathcal{M}(\psi).$$
    Thus $\psi\geq w_\ell$ almost everywhere with respect to $\nu_0$.
    For $t>0$, it follows that
    $$t<\varepsilon_\ell(P-\psi_\ell)\leq-\varepsilon_\ell\psi_\ell\quad \nu_0\text{-a.e. on }E_{\ell+t}.$$
    By Chebyshev's inequality and \eqref{ineq:det skoda}, we obtain
    \begin{align*}
        \nu_0(E_{\ell+t})\leq\nu_0\{-\varepsilon_\ell\psi_\ell>t\}\leq t^{-2n}\varepsilon_\ell^{2n}\int_{X_0}|\psi_\ell|^{2n}d\nu_0\leq 4C_0t^{-2n}\nu_0(E_\ell)^2.
    \end{align*}

    Set $\ell_0:=(2C_0)^{1/(2n)}$ and $\ell_{j+1}:=\ell_j+(4C_0\,2^{-j})^{1/(2n)}$ for $j\geq0$.
    Since $\nu_0(E_{\ell_0})\leq1/2$, by induction, we have
    $$\nu_0(E_{\ell_{j+1}})\leq 2^j\nu_0(E_{\ell_j})^2\leq 2^{-j-2}.$$
    Hence, for
    $$C:=\lim_{j\to+\infty}\ell_j=\ell_0+\frac{(4C_0)^{1/(2n)}}{1-2^{-1/(2n)}},$$
    we have $\nu_0(E_C)=0$, and thus $\int_{\{\psi<P-C\}}\mathcal{M}(\psi)=0$.
    By the domination principle \cite[Theorem~3.4]{DDL25}, we obtain that $\psi\geq P-C$ on $X_0$.
\end{proof}

\begin{lemma}\label{lemma:det test}
    There exists $u_0\in\PSH(X_0,\alpha_0)$ such that $\zeta_\delta-C\leq u_0\leq P$, where $C>0$ is independent of $\delta$, $R$ and $\Phi$.
    If $u_0(x)>-\infty$, then $u_0$ is locally bounded near $x$, and for every $0<b<M_0(\alpha,\Phi)e^{u_0(x)-v_0(x)}$, we have
    \begin{equation}\label{ineq:det touch}
        (\alpha_0+dd^cu_0)^n\geq b\omega_0^n \quad\text{on a neighborhood of }x.
    \end{equation}
\end{lemma}
\begin{proof}
    Fix $0<\tau<\tau_0$ and put $c:=\tau/(1+\tau)$.
    By \eqref{eq:integrability 2} and H\"older's inequality, we have
    $$F_\tau:=e^{(1-c)\chi-v_0}=\left(\prod_{j=0}^{m-1}F_{j,\tau}\right)^{1/(m(1+\tau))}\in L^{p_1(1+\tau)}(X_0,\omega_0^n),$$
    where we set $F_\tau=0$ on $\{s=0\}$.
    Let $\psi$ be the quasi-psh function given by Lemma~\ref{lemma:det kol} with $d\nu_0:=\frac{F_\tau\omega_0^n}{\int_{X_0}F_\tau\omega_0^n}$.
    Choose $C_1>0$ such that $e^{-C_1}\int_{X_0}F_\tau\omega_0^n\leq c^n$ and define $u_0:=(1-c)\zeta_\delta+c\psi-C_1$.
    Since $\zeta_\delta\leq P$ and $P-C\leq\psi\leq P$, we obtain
    $$\zeta_\delta-cC-C_1\leq u_0\leq P.$$

    For $x\in X_0$ with $u_0(x)>-\infty$, $\zeta_\delta(x)>-\infty$ and hence $\mu^{-1}(x)\cap\supp D_\delta=\emptyset$ by Proposition~\ref{prop:loss}.
    Since $\mu$ is proper and $\zeta_\delta\circ\mu$ is smooth on $S\setminus\supp D_\delta$, $\zeta_\delta$ is locally bounded near $x$.
    By the above bounds, $\psi$ and $u_0$ are also uniformly bounded near $x$.
    Hence, near $x$, we have
    \begin{align*}
        (\alpha_0+dd^cu_0)^n\geq c^n\mathcal{M}(\psi)=\frac{c^nM_0(\alpha,\Phi)}{\int_{X_0}F_\tau\omega_0^n}F_\tau\omega_0^n\geq M_0(\alpha,\Phi)e^{-C_1}F_\tau\omega_0^n.
    \end{align*}
    Fix $0<b<M_0(\alpha,\Phi)e^{u_0(x)-v_0(x)}$.
    By $\zeta_\delta\leq\chi$ and $\psi\leq0$, we have
    $$b<M_0(\alpha,\Phi)e^{u_0(x)-v_0(x)}\leq M_0(\alpha,\Phi)e^{-C_1}F_\tau(x).$$
    Moreover, $\chi(x)\geq\zeta_\delta(x)>-\infty$.
    Therefore $\chi$ is smooth near $x$ and $F_\tau$ is lower semi-continuous there.
    Hence $M_0(\alpha,\Phi)e^{-C_1}F_\tau>b$ on a neighborhood of $x$.
    This proves \eqref{ineq:det touch}.
\end{proof}

\subsection{A family of uniformly elliptic equations}

We use the notation $h^\rho$ of Section~\ref{Section:Analytic discs and disc functionals} for any real $(1,1)$-form $\rho$.
For a positive $(1,1)$-form $\eta$, denote by $\eta^{-1}\rho$ the endomorphism determined by $h^\eta((\eta^{-1}\rho)\xi,\zeta)=h^\rho(\xi,\zeta)$.

On $X(R)$, put
$\Lambda_R:=2\log\frac{R^2}{R^2-|p|^2}$ and $\widehat{\omega}:=\omega+dd^c\Lambda_R.$
Then $\widehat{\omega}$ is complete, $dd^c\Lambda_R=\frac{2}{R^2}e^{\Lambda_R}p^*d\sigma$, and $\widehat{\omega}^{n+1}=\omega^{n+1}+\frac{2}{R^2}e^{\Lambda_R}d\nu$.
As in the proof of Lemma~\ref{lemma:loss orbifold}, for each
$x=(y_0,t_0)\in X(R)$, take local coordinates
$z=(y-y_0,\tau)$, where $\tau:=\frac{t-t_0}{1-\bar{t}_0t/R^2}.$
By the invariance of the Poincar\'e metric, we have
$$dd^c\Lambda_R=\frac{2}{R^2}\frac{1}{(1-|\tau|^2/R^2)^2}\frac{i}{2\pi}d\tau\wedge d\bar\tau.$$
Since $\omega$ and $\alpha$ are smooth on a neighborhood of $\overline{X(R)}$ and
$$\log\frac{e^{\Lambda_R}d\nu}{\widehat{\omega}^{n+1}}=-\log\left(e^{-\Lambda_R}\frac{\omega^{n+1}}{d\nu}+\frac{2}{R^2}\right),$$
there exist $r_0,C>0$ independent of $x$ such that $C^{-1}dd^c|z|^2\leq\widehat{\omega}\leq Cdd^c|z|^2$ on $B_{2r_0}(0).$
Moreover, the above logarithmic function and the coefficients of $\widehat{\omega}$, $\alpha$, $dd^c\Lambda_R$ are bounded in $C^\ell(B_{2r_0}(0))$ uniformly in $x$ for every $\ell\geq0$.

\begin{lemma}\label{lemma:det smooth}
    There exist smooth real functions $u_k$ and smooth positive $(1,1)$-forms $\widehat{\alpha}_k$ on $X(R)$, $k\geq2$, such that
    \begin{equation}\label{ineq:det major}
        u_{k+1}\leq u_k,\qquad \alpha+dd^cu_k\leq\widehat{\alpha}_k,\qquad \widehat{\alpha}_k^{n+1}=M_0(\alpha,\Phi)e^{u_k}d\nu.
    \end{equation}
    For each fixed $k$ and every integer $\ell\geq0$, the $C^\ell(B_{r_0}(0))$ norms of $u_k-\Lambda_R$ and the coefficients of $h^{\widehat{\alpha}_k}$ and $(h^{\widehat{\alpha}_k})^{-1}$ are bounded independently of $x\in X(R)$.
    Moreover, in any frame which is unitary with respect to $h^{\widehat{\omega}}$, for every Hermitian matrix $k^{-1}I_{n+1}\leq H\leq kI_{n+1}$, we have
    \begin{equation}\label{ineq:det linear}
        \operatorname{tr}(H\widehat{\omega}^{-1}(\alpha+dd^cu_k))\geq u_k+\log\frac{M_0(\alpha,\Phi)d\nu}{\widehat{\omega}^{n+1}}+\log\det H+n+1.
    \end{equation}
\end{lemma}
\begin{proof}
    Following the idea of \cite[Section~3]{Wan12}, let $0\leq\vartheta\in C_c^\infty((1,2))$ with $\int_1^2\vartheta(r)\,dr=1$.
    For $x\in\mathbb{R}$ and Hermitian matrices $M$ of order $n+1$, define
    $$f_k(x):=\int_1^2\vartheta(r)\min_{(kr)^{-1}\leq b\leq kr}(bx-\log b-1)\,dr,\qquad F_k(M):=\operatorname{tr}f_k(M).$$
    Note that by a direct computation,
    $$\min_{(kr)^{-1}\leq b\leq kr}(bx-\log b-1)
    =\begin{cases}
        krx-\log(kr)-1, & x<(kr)^{-1},\\
        \log x, & (kr)^{-1}\leq x\leq kr,\\
        (kr)^{-1}x+\log(kr)-1, & x>kr.
    \end{cases}$$
    Therefore $f_k$ is affine on $(-\infty,(2k)^{-1})$ and $f_k''(x)=-\frac{1}{x^2}\int_{\max\{x,x^{-1}\}/k}^{+\infty}\vartheta(r)\,dr$ for $x>0$.
    Then $f_k\in C^\infty(\mathbb{R})$ since the integral is $1$ near $x=1$.
    Moreover, we have $e^{f_k(x)}\geq x$ and $f_{k+1}\leq f_k$.

    Note that the following minimum can be attained by a diagonal matrix.
    Thus
    $$F_k(M)=\int_1^2\vartheta(r)\min_{(kr)^{-1}I_{n+1}\leq H\leq krI_{n+1}}\{\operatorname{tr}(HM)-\log\det H-n-1\}\,dr.$$
    Hence $F_k$ is concave and uniformly elliptic.
    For every positive definite matrix $B$,
    $$\frac{1}{2k}\operatorname{tr}B\leq F_k(M+B)-F_k(M)\leq2k\operatorname{tr}B.$$
    Set $M(w):=\widehat{\omega}^{-1}(\alpha+dd^c(\Lambda_R+w))$.
    For fixed $k$ and $\kappa\in[0,1]$, consider the following equations on $X(R)$
    \begin{equation}\label{eq:det equation Fk}
        F_k(M(w))=w+(1-\kappa)F_k(M(0))+\kappa\log\frac{M_0(\alpha,\Phi)e^{\Lambda_R}d\nu}{\widehat{\omega}^{n+1}}.
    \end{equation}
    Fix $0<\beta<1$ and put $I:=\{\kappa\in[0,1]~|~\eqref{eq:det equation Fk}\text{ admits a solution }w\in C^{2,\beta}(X(R))\}.$
    Obviously $0\in I$ by taking $w=0$.

    The map $w\mapsto F_k(M(w))-w$ from $C^{2,\beta}(X(R))$ to $C^{0,\beta}(X(R))$ is of class $C^1$ with linearization $L_w\varphi=\operatorname{tr}(f_k'(M(w))\widehat{\omega}^{-1}dd^c\varphi)-\varphi$.
    Since $(2k)^{-1}\leq f_k'\leq2k$, $L_w$ is uniformly elliptic with $C^{0,\beta}$ coefficients.
    For $g\in C^{0,\beta}(X(R))$, let $\varphi_r$ be the solution of
    $$L_w\varphi_r=g\quad\text{on }X(r),\qquad \varphi_r|_{\partial X(r)}=0,\qquad 0<r<R.$$
    By the maximum principle, we have
    $\|\varphi_r\|_{L^\infty}\leq\|g\|_{L^\infty}$.
    Letting $r\rightarrow R$, by the interior Schauder estimates and a diagonal argument, we obtain a bounded solution $\varphi$ of $L_w\varphi=g$ on $X(R)$.
    By the interior estimates of $\varphi$ on the above coordinate balls, we have $\|\varphi\|_{C^{2,\beta}}\leq C_w\|g\|_{C^{0,\beta}}$.
    By applying the maximum principle to $\pm\varphi-\varepsilon\Lambda_R$ for $g=0$ and letting $\varepsilon\rightarrow0$, we obtain $\varphi=0$.
    Thus $I$ is open in $[0,1]$ by the implicit function theorem.

    We now prove that $I$ is closed.
    At a maximum of $w-\varepsilon\Lambda_R$, we have $dd^cw\leq\varepsilon\widehat{\omega}$ and
    $$F_k(M(w))\leq F_k(M(0)+\varepsilon I_{n+1})\leq F_k(M(0))+2k(n+1)\varepsilon.$$
    By the  similar argument at a minimum of $w+\varepsilon\Lambda_R$ and letting $\varepsilon\rightarrow0$, by \eqref{eq:det equation Fk}, we obtain
    $$\|w\|_{L^\infty}\leq\left\|F_k(M(0))-\log\frac{M_0(\alpha,\Phi)e^{\Lambda_R}d\nu}{\widehat{\omega}^{n+1}}\right\|_{L^\infty}.$$
    By integrating the linearization along $tw$, $0\leq t\leq1$, we have
    $$\int_0^1\operatorname{tr}(f_k'(M(tw))\widehat{\omega}^{-1}dd^cw)\,dt=F_k(M(w))-F_k(M(0)).$$
    This is a uniformly elliptic linear equation with uniformly bounded right hand side by \eqref{eq:det equation Fk} and the above estimate.
    Thus by \cite[Corollary~9.24]{GT83}, $\|w\|_{C^{0,\gamma}}\leq C_k$ for some $0<\gamma<1$.

    To apply \cite[Theorem~3.4]{TWWY15}, write $F_k(M(w))=\mathcal{F}_k(D^2w,x)$ in real coordinates.
    If $D^2w\geq0$, we have $dd^cw\geq0$.
    Note that $\sum_{j=1}^{n+1}h^{dd^cw}_{j\bar{j}}=\frac{1}{4\pi}\operatorname{tr}D^2w$.
    Then $\mathcal{F}_k$ is concave and uniformly elliptic since $\widehat{\omega}$ is uniformly equivalent to the Euclidean metric.
    Moreover, since $|f_k'|\leq2k$ and the coefficients of $h^{\widehat{\omega}}$, $(h^{\widehat{\omega}})^{-1}$, $h^\alpha$ and $h^{dd^c\Lambda_R}$ are uniformly bounded in $C^1(B_{2r_0}(0))$, we have
    $$|\mathcal{F}_k(B,x)-\mathcal{F}_k(B,y)|\leq C_k(1+\|B\|)|x-y|.$$
    Then by \cite[Theorem~3.4]{TWWY15} and the interior Schauder estimates, there is $\beta'>0$ independent of $\kappa$, such that
    $$\|w\|_{C^{2,\beta'}}\leq C_k \quad\text{and}\quad \|w\|_{C^\ell}\leq C_{k,\ell},\qquad \ell\geq3.$$
    Thus $I$ is closed by a diagonal argument.
    Hence $I=[0,1]$.

    Let $w_k$ be a solution of \eqref{eq:det equation Fk} for $\kappa=1$.
    Since $F_{k+1}\leq F_k$, at a maximum of $w_{k+1}-w_k-\varepsilon\Lambda_R$, we have
    \begin{align*}
        w_{k+1}-w_k=F_{k+1}(M(w_{k+1}))-F_k(M(w_k))\leq F_k(M(w_k)+\varepsilon I_{n+1})-F_k(M(w_k))\leq2k(n+1)\varepsilon.
    \end{align*}
    This implies that $w_{k+1}\leq w_k$.
    Put $u_k:=\Lambda_R+w_k$ and $\widehat{\omega}^{-1}\widehat{\alpha}_k:=\exp(f_k(M(w_k)))$.
    Then by $e^{f_k(x)}\geq x$ and \eqref{eq:det equation Fk}, \eqref{ineq:det major} holds.
    Since $u_k-\Lambda_R=w_k$ and
    $(\widehat{\omega}^{-1}\widehat{\alpha}_k)^{\pm1}=\exp(\pm f_k(M(w_k)))$, the desired $C^\ell$ estimates follow from the $C^{\ell+2}$ estimates for $w_k$.
    Finally, \eqref{ineq:det linear} follows from
    $$F_k(M)\leq\operatorname{tr}(HM)-\log\det H-n-1\quad\text{for }k^{-1}I_{n+1}\leq H\leq kI_{n+1}.$$
\end{proof}

\subsection{The estimate on the total space}

\begin{proof}[Proof of Proposition~\ref{prop:det}]
    Let $u_0$, $u_k$ and $\widehat{\alpha}_k$ be as in Lemmas~\ref{lemma:det test} and~\ref{lemma:det smooth}.

    \medskip
    \textbf{Step 1. An estimate for the disc functional.}

    Fix $k\geq2$.
    We use the notation of Section~\ref{Section:Variations of analytic discs} with
    $$(X,\omega,\varpi,H)=(X(R),\widehat{\omega},p,X_0)\quad\text{and}\quad (u,\varphi,c)=(u_0,-u_k,0).$$
    Following \cite[proof of Proposition~7.1]{OAI26}, we show that for every $f\in\mathcal A_{X_0}$,
    \begin{equation}\label{eq:det disc}
        q_1(f)=u_0(f(0))-Q_\alpha(f)-M_{u_k}(f)+|a(f)|^2\leq R^2.
    \end{equation}
    Since $u_0\leq P=\Phi|_{X_0}+O(1)$ and $u_k=\Lambda_R+O(1)$, the submean inequality and Schwarz's lemma imply that
    $$\sup_{\mathcal{A}_{X_0}}q_1\leq\sup_{X(R)}(\Phi-u_k)+R^2+O(1)<+\infty.$$
    By Lemma~\ref{lemma sec 3:disc min}~(2), let $f=f_\varepsilon$ be a minimizer of $J_\varepsilon:=\varepsilon A-\varepsilon^2\Psi-q_1$ on $\mathcal{B}_{X_0}$.
    Then as $\varepsilon\rightarrow0$,
    $$q_1(f_\varepsilon)\longrightarrow\sup_{\mathcal{A}_{X_0}}q_1 \quad\text{and}\quad \varepsilon A(f_\varepsilon)\longrightarrow0.$$

    For $x:=f(0)$ and $\widehat{h}:=\pi h^{\widehat{\alpha}_k}$, by Lemma~\ref{lemma:det smooth}, $\widehat{h}$ satisfies the assumptions of Lemma~\ref{lemma sec 3:disc var} with respect to $\widehat{\omega}$.
    By Lemma~\ref{lemma:disc unitary} and a constant unitary change of frame, we can take a boundary-unitary frame $e=(e_1,\ldots,e_{n+1})$ of $f^*T\mathcal{X}$ with respect to $\widehat h$ such that $e_1(0),\ldots,e_n(0)$ span $T_xX_0$.
    By Lemma~\ref{lemma sec 3:disc frame}, there exists a holomorphic variation $g_\tau$ of $f$ such that
    $$g_0=f,\qquad g_\tau(0)\in X_0,\qquad
    (\partial_{\tau_1}g_\tau,\ldots,\partial_{\tau_{n+1}}g_\tau)|_{\tau=0}=(e_1,\ldots,e_n,ze_{n+1}).$$
    Put $F(\tau):=(g_\tau(0),a(g_\tau))\in X_0\times\CC$.
    In submersion coordinates $(y,t)$, we have
    $$\det dF_0=\det(dy(e_1(0)),\ldots,dy(e_n(0))) dp(e_{n+1}(0))=\det e(0)\neq0.$$

    Since $J_\varepsilon(f)<+\infty$, we have $u_0(x)>-\infty$.
    Write $\alpha_0=dd^ch$ near $x$.
    By Lemma~\ref{lemma: disc variations}, the function
    $$Q(\tau):=h(g_\tau(0))+(Q_\alpha+M_{u_k}+\varepsilon A-\varepsilon^2\Psi)(g_\tau)-J_\varepsilon(f)$$
    is of class $C^2$.
    Since $f$ is a minimizer of $J_\varepsilon$, we have
    $$Q(\tau)-(u_0+h+|w|^2)\circ F(\tau)=J_\varepsilon(g_\tau)-J_\varepsilon(f)\geq0,$$
    with equality at $\tau=0$, where $w$ is the coordinate on $\mathbb{C}$.
    Put $H_Q:=(\partial_{\tau_j}\partial_{\bar\tau_l}Q(0))_{l,j}$.
    Since $dd^ch=\alpha_0$ and $(e_1,\ldots,e_n,ze_{n+1})$ is $\widehat{h}$-unitary on $\partial\Delta$, by \eqref{eq:disk order 2}, \eqref{ineq:disc trace} and \eqref{ineq:det major}, we obtain
    \begin{equation}\label{ineq:det trace}
        \operatorname{tr}H_Q\leq\int_{\partial\Delta}(\operatorname{tr}_{\widehat\alpha_k}(\alpha+dd^cu_k))\circ f\,\frac{ds}{2\pi}+C_k\varepsilon(1+A(f))\leq n+1+o(1).
    \end{equation}

    Let $G_e$ be the Gram matrix of $e$ with respect to $\widehat{h}$ (see Lemma~\ref{lemma:disc unitary}).
    By \eqref{ineq:det major}, in submersion coordinates, we have
    $$\det G_e=M_0(\alpha,\Phi)e^{u_k\circ f}\pi^n\big((\det h^{\omega_t})\circ f\big)|\det e|^2.$$
    For every $0<b<M_0(\alpha,\Phi)e^{u_0(x)-v_0(x)}$, by \eqref{ineq:det touch}, near $F(0)$, we have
    \begin{align*}
        \big(dd^c(u_0+h+|w|^2)\big)^{n+1}
        &=(n+1)(\alpha_0+dd^cu_0)^n\wedge dd^c|w|^2            \\
        &\geq(n+1)b\omega_0^n\wedge dd^c|w|^2.
    \end{align*}
    By pulling back by the local biholomorphism $F$ and \cite[Proposition~1.5]{EGZ11}, we obtain
    $$H_Q>0 \quad\text{and}\quad \det H_Q\geq\frac{b\det G_e(0)}{M_0(\alpha,\Phi)e^{u_k(x)}}.$$
    Since this is true for every such $b$, we have $v_0(x)>-\infty$ and
    $$\log\det H_Q\geq u_0(x)-v_0(x)-u_k(x)+\log\det G_e(0).$$

    By the definition of $h_K$ and \eqref{ineq:det major}, we have
    $$dd^c\log\det G_e=f^*(\theta-\lambda+dd^cu_k).$$
    Since $G_e|_{\partial\Delta}=I_{n+1}$, Green's formula implies that
    $$\log\det G_e(0)=u_k(x)-M_{u_k}(f)-Q_{\theta-\lambda}(f).$$
    Moreover, since $v\leq0$ and $\lambda+dd^cv\geq0$,
    by Lemmas~\ref{lemma:poletsky} and~\ref{lemma:disc scaling}, as $r\rightarrow1$, we have
    $$v_0(x)\leq Q_\lambda(f_r)\longrightarrow Q_\lambda(f).$$
    Hence by Schwarz's lemma and \eqref{ineq:det trace},
    \begin{align*}
        q_1(f)-R^2
        &\leq q_1(f)-|a(f)|^2+Q_\lambda(f)-v_0(x)
        +\delta Q_\omega(f)\\
        &\leq\log\det H_Q
        \leq\operatorname{tr}H_Q-(n+1)\leq o(1).
    \end{align*}
    Letting $\varepsilon\rightarrow0$, we obtain \eqref{eq:det disc}.

    \medskip
    \textbf{Step 2. Passage to the limit.}

    By Lemma~\ref{lemma:poletsky} and \eqref{eq:det disc}, we have $P_\alpha(u_k)|_{X_0}\geq u_0-R^2$.
    Thus $P_\alpha(u_k)$ decrease to an $\alpha$-psh function on $X(R)$.
    Since $P_\alpha(u_k)\leq u_k\leq u_2$, $u_k$ decrease to a function $U$ in $L^1_\loc(X(R))$.

    Put $T:=\alpha+dd^cU$.
    In a smooth local $\widehat\omega$-unitary frame, for every constant Hermitian matrix $H>0$, letting $k\rightarrow+\infty$ in \eqref{ineq:det linear}, we obtain the following inequality in the sense of distributions
    \begin{equation}\label{ineq:det limit}
        \operatorname{tr}(H\widehat{\omega}^{-1}T)\geq U+\log\frac{M_0(\alpha,\Phi)d\nu}{\widehat{\omega}^{n+1}}+\log\det H+n+1.
    \end{equation}
    By replacing $H$ by $\ell H$, dividing by $\ell$ and letting $\ell\rightarrow+\infty$, we get $\operatorname{tr}(H\widehat{\omega}^{-1}T)\geq0$.
    Hence $T\geq0$.
    By taking absolutely continuous parts in \eqref{ineq:det limit} for a countable dense set of positive definite Hermitian matrices, we obtain almost everywhere
    \begin{align*}
        U+\log\frac{M_0(\alpha,\Phi)d\nu}{\widehat{\omega}^{n+1}}
        &\leq\inf_{H>0}\{\operatorname{tr}(H\widehat{\omega}^{-1}T_{\mathrm{ac}})
        -\log\det H-n-1\}    \\
        &=\log\det(\widehat{\omega}^{-1}T_{\mathrm{ac}}).
    \end{align*}
    By considering the $\alpha$-psh representative of $U$, we have $\lim_{k\rightarrow+\infty}P_\alpha(u_k)\leq U$ everywhere.
    Hence
    $$U|_{X_0}\geq u_0-R^2\geq\zeta_\delta-C.$$
    This proves \eqref{ineq:det conclusion}.

    \medskip
    \textbf{Step 3. The uniform upper bound.}

    Assume \eqref{ineq:det vertical} holds and put $d\mu:=\omega^n\wedge p^*d\sigma$.
    In an $\omega$-unitary frame, by \eqref{ineq:det conclusion}, we have
    $$M_0(\alpha,\Phi)e^U\leq\frac{(T_{\mathrm{ac}})^{n+1}}{d\nu}\leq\frac{T_{\mathrm{ac}}\wedge\omega^n}{d\mu}\frac{(T_{\mathrm{ac}})^n\wedge p^*d\sigma}{d\mu}.$$
    Choose $A>0$ such that $\alpha\leq A\omega$ on $X(b)$ for all $0<\delta\leq1$ and put $U_+:=\max\{U,0\}$.
    On $X(b)$, we have
    $$A\omega+dd^cU_+\geq\one_{\{U>0\}}(A\omega+dd^cU)\geq\one_{\{U>0\}}T_{\mathrm{ac}}.$$

    Fix $\max\{a,b'\}<b''<b$ and let $0\leq\eta\in C_c^\infty(\{a<|t|<b\})$ with $\eta=1$ near $\{|t|=b''\}$.
    Put
    $$I:=\int_{X(b)}(\eta\circ p)^2U_+\,d\mu.$$
    Since $U_+^2\leq\one_{\{U>0\}}e^U$ and $dd^c(\eta^4)\leq C_\eta\eta^2d\sigma$, the Cauchy-Schwarz inequality, \eqref{ineq:det vertical} and integration by parts imply that
    \begin{align*}
        I^2&\leq C_*\int_{\{U>0\}}(\eta\circ p)^4T_{\mathrm{ac}}\wedge\omega^n    \\
        &\leq C_*\int_{X(b)}(\eta\circ p)^4(A\omega+dd^cU_+)\wedge\omega^n     \\
        &\leq C(1+I).
    \end{align*}
    Thus $I$ is uniformly bounded.
    Since $U_+\in\PSH(X(b),A\omega)$, the submean inequality implies that $U$ is uniformly bounded from above on $\partial X(b'')$.
    Since $\inf_{\overline{X(b)}}|dp|_\omega>0$, $U+C'|p|^2$ is $\omega$-subharmonic on $X(b)$ for some fixed $C'>0$.
    Then the maximum principle on $X(b'')$ yields the assertion.
\end{proof}

\bigskip

\bigskip

\section{Proof of Theorem~\ref{MainThm}} \label{Section:Proof of Theorem 1.1}

\subsection{Extension over a disc}

We first prove the assertion for $\mathcal{S}=\Delta$ and $o=0$.
As in Section~\ref{sec:metric reduction}, we may thus assume that $\mathcal{X}$ is K\"ahler, the fibers are connected, $n\geq1$, and $m\geq2$.
Fix $0<b'<a<b<b_0<b_1<1$ such that $v\leq0$ on $X(b_0)$.
For $0<\delta\leq1$, put $\alpha:=\theta+\delta\omega$
and take $w_\delta$ and $\zeta_\delta$ as in
Proposition~\ref{prop:loss}.

\medskip
\textbf{Step 1. Comparison of the masses on $X_0$.}

For $b<r<b_0$, by \eqref{eq:mass}, we have $V_{\alpha,r}\geq w_\delta-\sup_{X(b_0)}w_\delta$ on $X(r)$.
Since $\alpha+dd^cw_\delta\geq\delta\omega/2$, by Lemma~\ref{lemma:mass comparison}~(1),
$$M_0(\alpha,V_{\alpha,r})\geq M_0(\alpha,w_\delta)\geq(\delta/2)^n.$$
Hence we may choose $b<r_-<R<r_+<b_0$ such that
$$M_0(\alpha,V_{\alpha,r_-})\leq2\inf_{b<r<b_0}M_0(\alpha,V_{\alpha,r})\leq2M_0(\alpha,V_{\alpha,r_+}).$$
Since $\frac{1}{2}(V_{\alpha,r_+}+w_\delta)\in\PSH\big(X(r_+),\alpha-\frac{\delta}{4}\omega\big)$,
by Lemma~\ref{lemma:Demailly's regularization}, there exists an $\alpha$-psh function $\Phi$ with analytic singularities on a neighborhood of $\overline{X(R)}$ such that
$$\Phi\geq\frac{1}{2}(V_{\alpha,r_+}+w_\delta)-O(1).$$
In particular, $\Phi|_{X_0}\geq\zeta_\delta-O_\delta(1)$.
By Lemma~\ref{lemma:mass comparison}~(1) and Proposition~\ref{prop:non-pluripolar products}, we have
$$M_0(\alpha,\Phi)\geq M_0\big(\alpha,\frac12(V_{\alpha,r_+}+w_\delta)\big)\geq2^{-n}M_0(\alpha,V_{\alpha,r_+})>0.$$

\medskip
\textbf{Step 2. Uniform estimates.}

Let $U_\delta\in\PSH(X(R),\alpha)$ be given by Proposition~\ref{prop:det} and put $T_\delta:=\alpha+dd^cU_\delta$.
By applying Proposition~\ref{prop:mass} to $U_\delta$ and $w_\delta$ on $X(R)$ with $a_0=r_-$, we obtain
$$M_t(\alpha,U_\delta)\leq M_0(\alpha,V_{\alpha,r_-})\leq2^{n+1}M_0(\alpha,\Phi)\quad\text{for almost every }t\in\Delta_R.$$
By \eqref{ineq:mass ac} and Fubini's theorem, we have
$$\int_{p^{-1}(\{a<|t|<b\})}\big((T_\delta)_{\mathrm{ac}}\big)^n\wedge p^*d\sigma\leq\int_{\{a<|t|<b\}} M_t(\alpha,U_\delta)\,d\sigma(t)\leq2^{n+1}M_0(\alpha,\Phi)\int_{\{a<|t|<b\}}d\sigma.$$
Thus \eqref{ineq:det vertical} holds with $C_*=2^{n+1}\int_{\{a<|t|<b\}}d\sigma$.
By Proposition~\ref{prop:det}, there exists $C>0$ independent of $\delta$ such that
\begin{equation}\label{eq:uniform}
    \sup_{X(b')}U_\delta\leq C \quad\text{and}\quad U_\delta|_{X_0}\geq\zeta_\delta-C.
\end{equation}

\medskip
\textbf{Step 3. Passage to the limit.}

For $\delta_j\downarrow0$, consider $U^{(j)}:=\left(\sup_{k\geq j}U_{\delta_k}\right)^*$ on $X(b')$.
By \eqref{eq:uniform}, we have
$$U^{(j)}\in\PSH(X(b'),\theta+\delta_j\omega) \quad\text{and}\quad U^{(j)}|_{X_0}\geq\zeta_{\delta_k}-C\quad(k\geq j).$$
By Proposition~\ref{prop:loss}, $\zeta_{\delta_k}\rightarrow\chi$ in $L^1(X_0,\omega_0^n)$.
Thus for every $j$ we have $U^{(j)}|_{X_0}\geq\chi-C$ almost everywhere and hence everywhere.
Define $U:=\lim_{j\rightarrow+\infty}U^{(j)}$.
We have $U|_{X_0}\geq\chi-C$.
For every $j$, the functions $U^{(k)}$, $k\geq j$, are $(\theta+\delta_j\omega)$-psh and decrease to $U\not\equiv-\infty$.
Thus $\theta+\delta_j\omega+dd^cU\geq0$ for every $j$.
Letting $j\rightarrow+\infty$, we obtain \eqref{eq:target} on $X(b')$.
The reduction in Section~\ref{sec:metric reduction} yields the desired local extension.

\subsection{Extension over the base}

\begin{proof}[Proof of Theorem~\ref{MainThm}]
    Put $\mathcal{L}:=mK_{\mathcal{X}/\mathcal{S}}+L$ and $h:=\prod_{j=0}^{m-1}h_j$.
    Let $B\Subset\mathcal{S}_{\reg}$ be a small coordinate ball centered at $o=0$ such that $p^{-1}(B)$ is K\"ahler.
    We may assume that $\dim_o\mathcal{S}\geq2$.

    For $t\in B$ such that $h|_{X_t}$ is well defined and $\sigma\in H^0(X_t,\mathcal{L}|_{X_t})$, put
    $$N_t(\sigma):=\int_{X_t}|\sigma|_{h|_{X_t}}^{2/m},$$
    where $|\sigma|_{h|_{X_t}}^{2/m}$ is the positive measure on $X_t$ locally defined by $|f|^{2/m}|e|_{h|_{X_t}}^{2/m}d\lambda_z$
    if $\sigma=f(dz_1\wedge\cdots\wedge dz_n)^{\otimes m}\otimes e$ in local coordinates $(z_1,\ldots,z_n)$ and a local holomorphic frame $e$ of $L|_{X_t}$.
    By H\"older's inequality and the assumptions on multiplier ideal sheaves in Theorem~\ref{MainThm}, $N_o(s)<+\infty$.

    By Grauert's theorem on cohomology and base change, there exists a proper analytic subset $Z\subset B$ such that for every $t\in B\setminus Z$, each section of $\mathcal{L}|_{X_t}$ extends to a neighborhood of $X_t$ in $p^{-1}(B)$.
    Let $\iota:\Delta\rightarrow B$ be a linear embedding  such that $\iota(0)=o$ and $\iota(\Delta\setminus\{0\})\cap Z=\emptyset$.
    Since $K_{p^{-1}(\iota(\Delta))/\iota(\Delta)}\simeq K_{\mathcal{X}/\mathcal{S}}|_{p^{-1}(\iota(\Delta))}$,
    by applying the disc case proved above to the family
    $$p|_{p^{-1}(\iota(\Delta))}:p^{-1}(\iota(\Delta))\longrightarrow\iota(\Delta),$$
    we obtain, for some $0<r_0<1$,
    $$s\in\operatorname{Im}(H^0(p^{-1}(\iota(\Delta_{r_0})),\mathcal{L})\longrightarrow H^0(X_o,\mathcal{L}|_{X_o})).$$

    By applying \cite[Theorem~1.4, (1.12)]{ZZ20} to $\iota^{-1}\circ p:p^{-1}(\iota(\Delta))\rightarrow\Delta$
    with $R(x)=e^{-x}$, $M=\one_\Delta$ and $P=1$, and identifying $K_\Delta$ with $\mathcal{O}_\Delta$ via $d\tau$, we obtain $F\in H^0(p^{-1}(\iota(\Delta)),\mathcal{L})$ with $F|_{X_o}=s$ and
    $$\lim_{r\rightarrow0}\frac1{\pi r^2}\int_{|\tau|<r}N_{\iota(\tau)}(F|_{X_{\iota(\tau)}})\,d\lambda_\tau=N_o(s).$$
    By Fubini's theorem, $h|_{X_{\iota(\tau)}}$ is well defined for almost every $\tau\in\Delta$.
    Hence we may choose $\tau_\nu\neq0$ tending to zero such that, for $t_\nu:=\iota(\tau_\nu)$, $N_{t_\nu}(F|_{X_{t_\nu}})\leq N_o(s)+1$.

    Since $t_\nu\notin Z$, each $F|_{X_{t_\nu}}$ extends to a neighborhood of $X_{t_\nu}$ in $p^{-1}(B)$.
    Since $B-t_\nu$ is contained in the unit ball, we may apply \cite[Theorem~1.4, (1.11)]{ZZ20} to $p-t_\nu$ with $R(x)=e^{-x}$.
    Identifying $K_B$ with $\mathcal{O}_B$ via $dt_1\wedge\cdots\wedge dt_{\dim_o\mathcal{S}}$, we obtain $G_\nu\in H^0(p^{-1}(B),\mathcal{L})$ satisfying
    \begin{align*}
        G_\nu|_{X_{t_\nu}}=F|_{X_{t_\nu}},\quad \int_B N_t(G_\nu|_{X_t})\,d\lambda_t\leq C N_{t_\nu}(F|_{X_{t_\nu}})\leq C(N_o(s)+1),
    \end{align*}
    for some constant $C$ independent of $\nu$.
    Since the local weights of $h$ are locally bounded above, the local coefficients of $G_\nu$ are uniformly bounded in $L^{2/m}$ on relatively compact coordinate charts.
    By the submean inequality and Montel's theorem, a subsequence converges locally uniformly to $G\in H^0(p^{-1}(B),\mathcal{L})$.
    Then we have that $G|_{X_o}=F|_{X_o}=s$.

    Finally, assume that $\mathcal{S}$ is Stein.
    As in \cite[Remark~4.3]{Dem22}, put $\mathcal{F}:=p_*\mathcal{O}_{\mathcal{X}}(\mathcal{L})$ and let $\mathfrak{m}_o$ be the maximal ideal of $\mathcal{O}_{\mathcal{S},o}$.
    Since $\mathcal{F}$ is coherent, by Cartan's Theorem~B, there is a surjection
    $$H^0(\mathcal{S},\mathcal{F})\longrightarrow\mathcal{F}_o/\mathfrak{m}_o\mathcal{F}_o.$$
    Let $\sigma\in\mathcal{F}_o$ be the germ of a local extension of $s$.
    Then there exists $\widetilde{s}\in H^0(\mathcal{S},\mathcal{F})=H^0(\mathcal{X},\mathcal{L})$ such that $\widetilde{s}_o-\sigma\in\mathfrak{m}_o\mathcal{F}_o.$
    Hence $\widetilde{s}|_{X_o}=\sigma|_{X_o}=s$.
\end{proof}

\bigskip

\bigskip

\noindent \textbf{Acknowledgment}.
We would like to thank Professor Mihai P\u{a}un for his interesting lectures and reports.

\end{document}